\documentclass[11pt,reqno]{amsart}
\usepackage[T1]{fontenc}
\usepackage{lmodern,amsmath,amssymb,mathtools,microtype,booktabs,array}
\usepackage[letterpaper,textwidth=6.16in,textheight=8.88in,centering]{geometry}
\usepackage{xcolor}
\usepackage[colorlinks=true,linkcolor=blue!45!black,citecolor=blue!45!black,urlcolor=blue!45!black,bookmarksnumbered=true,pdflang={en},pdfsubject={Version 7.2},pdftitle={The Landsberg--Berwald problem at finite regularity},pdfkeywords={Finsler geometry, Landsberg metric, Berwald metric, indicatrix, finite differentiability}]{hyperref}
\newtheorem{theorem}{Theorem}

\newtheorem{lemma}{Lemma}[section]
\newtheorem{proposition}[lemma]{Proposition}
\newtheorem{corollary}[lemma]{Corollary}
\newtheorem{componentlemma}{Lemma}[lemma]

\theoremstyle{remark}
\newtheorem*{remark}{Remark}
\newcommand\R{\mathbb R}
\newcommand\C{\mathbb C}
\newcommand\id{\mathrm{Id}}
\newcommand\Sym{\operatorname{Sym}}
\newcommand\Hom{\operatorname{Hom}}
\newcommand\im{\operatorname{im}}
\newcommand\tr{\operatorname{tr}}
\newcommand\radic{\operatorname{rad}}
\newcommand\rank{\operatorname{rank}}

\newcommand\Isom{\operatorname{Isom}}
\newcommand\Ann{\operatorname{Ann}}
\newcommand\B{\mathcal B}
\newcommand\HH{\nabla^{\mathrm H}}
\newcommand\cc{\nabla^{\mathrm c}}
\newcommand\nh{\nabla^h}
\newcommand\rc{\mathcal C}
\newcommand\Gm{\mathsf H}
\newcommand\dd{\mathrm d}
\newcommand\arx[1]{\href{https://arxiv.org/abs/#1}{arXiv:#1}}
\numberwithin{equation}{section}
\newcommand\Oset{\mathcal O}
\newcommand\Tz{T^\circ M}

\title[The Landsberg--Berwald problem at finite regularity]
      {The Landsberg--Berwald problem at finite regularity}
\author{Ming Li}
\author{Kefeng Liu}
\address{Mathematical Science Research Center, Chongqing University of Technology}
\email[Ming Li]{mingli@cqut.edu.cn}
\email[Kefeng Liu]{kefengliu@cqut.edu.cn}
\hypersetup{pdfauthor={Ming Li and Kefeng Liu}}
\begin{document}

\begin{abstract}
We give finite differentiability conditions under which a strongly convex
Landsberg energy is Berwald. Write \(\rc^{a,r}\) for continuous derivatives
through total order \(r\), with at most \(a\) base derivatives.
On an arbitrary \(n\)-manifold, \(n\ge4\), the class
\(\rc^{3,5}\cap\rc^{1,n+1}\) suffices. In dimension four this is
\(\rc^{3,5}\), which also suffices in higher dimensions if the horizontal
curvature vanishes over every base point with nonquadratic spray.
On a closed base, \(\rc^{2,4}\) suffices in dimension
three and, in dimension four, for reversible metrics or nontransitive
indicatrices. A weak geodesic
transport identity also allows measure-valued second base derivatives.
For transitive indicatrices on any base, a volume-product bound
(\(n\ge3\)) or a quadratic hyperplane restriction (\(n\ge4\)) on
a dense set of fibres suffices at order \(\rc^{1,4}\).
At this order in dimension \(n\ge4\), analyticity on a dense set of
fibres suffices. On a connected base one nonquadratic analytic fibre
suffices.
\end{abstract}

\maketitle

\begingroup
\fontsize{9.5}{10.7}\selectfont
\tableofcontents
\endgroup

\section{Introduction}\label{sec:intro}
Parallel translation for a Landsberg metric preserves the Riemannian
metric on each unit indicatrix. The Berwald condition asks that this
translation be linear in the tangent spaces. How many derivatives of
the energy does it take to pass from one condition to the other?

Let \(M\) be a smooth \(n\)-manifold without boundary. Write
\(V^\circ=V\setminus\{0\}\) and \(\Tz=TM\setminus0\). Throughout the
paper the energy \(E=F^2/2\) is positive on \(\Tz\) and satisfies
\[
       E(x,ty)=t^2E(x,y)\quad(t>0),\qquad
       (g_{ij})=(D_iD_jE)>0.
\]
Here \(D_i=\partial_{y^i}\) and \(\partial_i=\partial_{x^i}\) in
tangent coordinates. To count the derivatives in the two variables,
we put, for \(0\le a\le r\),
\begin{equation}\label{eq:class}
 E\in\rc^{a,r}
 \quad\Longleftrightarrow\quad
 \partial_x^\alpha\partial_y^\beta E\in C^0
 \quad\text{for }|\alpha|\le a,\quad |\alpha|+|\beta|\le r .
\end{equation}
The chain rule for \((x,y)\mapsto(f(x),df_xy)\) makes this definition
independent of the tangent chart. We use \(C^{k,1}\) in its usual sense
of locally Lipschitz derivatives of order \(k\).

The geodesic equation is \(\ddot x^a+2G^a(x,\dot x)=0\), with
\begin{equation}\label{eq:spray}
 2g_{ia}G^a=y^jD_i\partial_jE-\partial_iE,\qquad
 N_i^a=D_iG^a,\qquad \Gamma^a_{ij}=D_jN_i^a .
\end{equation}
For \(N_i=N_i^aD_a\) the horizontal fields are
\(\delta_i=\partial_i-N_i\), and \(R_{ij}=[\delta_i,\delta_j]\).
The Landsberg equation reads
\begin{equation}\label{eq:metric}
                         \partial_i g=\mathcal L_{N_i}g ,
\end{equation}
where the Lie derivative acts on the slit fibre. The metric is Berwald
if its spray has the form
\begin{equation}\label{eq:quadintro}
           2G^a(x,y)=A^a_{ij}(x)y^iy^j,\qquad A^a_{ij}=A^a_{ji}.
\end{equation}
The \(A^a_{ij}\) are then the coefficients of a torsion-free connection.
Let \(\Oset=\{x\in M:D_y^3G(x,\cdot)\not\equiv0\}\), the set of base
points where the spray is nonquadratic. Write \(\Tz|_{\Oset}\) for the
union of the entire slit fibres over this set.

\begin{theorem}[Arbitrary base]\label{th:open}
Let \(E\in\rc^{3,5}\) be Landsberg on an \(n\)-manifold, \(n\ge4\).
Then \(E\) is Berwald in each of the following cases.
\begin{enumerate}
\item[\textup{(i)}] \(n=4\).
\item[\textup{(ii)}] \(n\ge5\) and \(E\in\rc^{1,n+1}\).
\item[\textup{(iii)}] \(R=0\) on \(\Tz|_{\Oset}\).
\end{enumerate}
\end{theorem}

The common sufficient condition in \textup{(i)} and \textup{(ii)} is
\(\rc^{3,5}\cap\rc^{1,n+1}\). For \(n\ge5\) the extra orders are
\(n+1\) fibre derivatives of \(E\) and \(n\) of each \(\partial_iE\).
They enter only in the proof that \(R=0\) over \(\Oset\).
Whether lower orders suffice on an arbitrary base remains open.

We next allow the second base derivatives of \(E\) to be measures.
Write \(E_x=E(x,\cdot)\), and choose a Euclidean unit sphere \(S_x\)
in \(T_xM\). On a compact manifold \(S\), a function belongs to
\(\mathrm{BV}_k(S)\) if it lies in \(W^{k-1,1}(S)\) and its derivatives
of order \(k\) are locally finite Radon measures in coordinates.
In particular \(W^{k,1}(S)\subset\mathrm{BV}_k(S)\).

In each tangent chart over \(U\), take a locally finite positive
measure \(\mu\ge\dd x\) and measurable \(H_{ij}\) with
\(H_{ij}(x,\cdot)\in C^4\) for \(\mu\)-almost every \(x\). The local
bounds for Theorem~\ref{th:measure} are
\begin{equation*}
\tag{M}\label{hyp:measure}
\begin{aligned}
 &D_y^j E\in C^0 &&(0\le j\le6),\\
 &D_y^j\partial_i E\in C^0 &&(0\le j\le5),\\
 &\partial_i\partial_jE(\cdot,y)=H_{ij}(\cdot,y)\,\mu
       &&(y\ne0),\\
 &x\longmapsto\|H_{ij}(x,\cdot)\|_{C^4(K)}\ \in L^1_{\mathrm{loc}}(U,\mu)
       &&\text{for each }K .
\end{aligned}
\end{equation*}
Here \(K\) runs over compact fibre annuli, \(C^0\) means joint
continuity in \((x,y)\), and the third line is an equality of
distributions on \(U\), as in \eqref{eq:measuredef}. Let \(\widehat R_{ij}\) be the
curvature densities relative to \(\mu\). Their span as vector fields
on the whole slit fibre has dimension
\(\widehat q_x=\dim\operatorname{span}\{\widehat R_{ij}(x,\cdot)\}\).

\begin{theorem}[Measure-valued base derivatives]\label{th:measure}\label{vthree:measure}
Let \(n\ge3\) and let \(E\) be a Landsberg energy with local
measure data satisfying \eqref{hyp:measure}. For \(n\ge4\) assume also that
\[
 E_x|_{S_x}\in\mathrm{BV}_{n+1}(S_x)\quad\text{or}\quad
 \widehat q_x\le n-2
 \qquad\text{for \(\mu\)-almost every }x\in\Oset .
\]
Then \(E\) is Berwald on a closed base, or on any base admitting
cutoffs with vanishing flux as in \eqref{vthree:flux}.
\end{theorem}

Here the cutoffs are \(0\le\chi_j\le1\) in \(C_c^\infty(M)\) with
\(\chi_j\to1\) pointwise. For some \(0\le\eta\in C_c^\infty((0,\infty))\)
positive near \(1/2\), their flux must satisfy
\[
  \int_{\Tz}|\dd\chi_j(x)(y)|\,\eta(E)\det(g_{ij})\,|\dd x\,\dd y|
       \longrightarrow 0 .
\]
On a closed base one takes \(\chi_j=1\). For \(n=4,5\), six continuous
fibre derivatives already give \(E_x|_{S_x}\in\mathrm{BV}_{n+1}(S_x)\).

When the curvature is continuous, its rank on a fibre means
\[
 q_x=\rank\mathcal R_x,\qquad
 \mathcal R_x(u\wedge v)=u^iv^jR_{ij}(x,\cdot).
\]
Write \(\Sigma_x=\{F(x,\cdot)=1\}\), \(h_x=g_x|_{T\Sigma_x}\), and
\(K_x=\Isom(\Sigma_x,h_x)^0\). Parallel translation is an isometry of
indicatrices, so transitivity of \(K_x\) is constant on each connected
component of \(M\). Let \(D_x=\{F(x,\cdot)\le1\}\) and let \(D_x^\circ\)
be its polar about the origin. Volumes in the two spaces use dual
Lebesgue measures. We write \(\omega_n\) for the Euclidean unit ball volume.

\begin{theorem}[Closed bases and transitive indicatrices]\label{th:closed}
Let \(M_0\) be a connected component of an \(n\)-manifold with
Landsberg energy \(E\). If \(M_0\) is closed and \(E\in\rc^{2,4}\)
there, then \(E\) is Berwald on \(M_0\) in either of the following cases.
\begin{enumerate}
\item[\textup{(i)}] \(n=3\), or \(n=4\) and either \(E\) is
reversible on \(M_0\) or \(K_x\) is nontransitive there.
\item[\textup{(ii)}] \(n\ge4\) and, with closure in \(M_0\),
\begin{equation}\label{eq:angularMain}
 \overline{\{x\in M_0:E_x|_{S_x}\in\mathrm{BV}_{n+1}(S_x)\}
 \ \cup\ \{x\in M_0:q_x\le n-2\}}=M_0 .
\end{equation}
\end{enumerate}
On an arbitrary component \(M_0\), suppose \(E\in\rc^{1,4}\) and
\(K_x\) acts transitively on the indicatrix. Then \(E\) is Berwald
on \(M_0\) in either of the following cases.
\begin{enumerate}
\item[\textup{(iii)}] \(n\ge3\) and \(|D_x|\,|D_x^\circ|\le\omega_n^2\)
on a dense set of fibres of \(M_0\).
\item[\textup{(iv)}] \(n\ge4\) and on a dense set of fibres of \(M_0\)
the energy \(E_x\) is quadratic on some
linear hyperplane in \(T_xM\).
\end{enumerate}
\end{theorem}

\begin{remark}[Forward geodesic completeness]
Parts \textup{(i)} and \textup{(ii)} also hold on a forward
geodesically complete component \(M_0\) if some \(o\in M_0\) satisfies
\[
  \liminf_{r\to\infty}
  \frac{\operatorname{Vol}_{\mathrm{HT}}(B_F^+(o,r))}{r}=0 .
\]
Here \(B_F^+(o,r)=\{x\in M_0:d_F(o,x)<r\}\) is the forward ball
and \(\operatorname{Vol}_{\mathrm{HT}}\) is Holmes--Thompson volume.
Finite Holmes--Thompson volume suffices. Li and Liu proved the smooth
volume criterion \cite[Theorem~1.1]{LLv}. The
\hyperlink{forward-volume-proof}{argument at order \(\rc^{2,4}\)}
is given after the proof of Theorem~\ref{th:closed}.
\end{remark}

For a reversible energy \(D_x\) is centrally symmetric, so the
Blaschke--Santal\'o inequality gives the bound in \textup{(iii)}.
For \(n=4\), a joint \(C^{4,1}\) energy has
\(E_x|_{S_x}\in\mathrm{BV}_5(S_x)\) on every fibre. At order
\(\rc^{2,4}\) the general closed four-dimensional case remains open.
A component with nonquadratic spray would have to be nonreversible,
have transitive \(K_x\), and fail the remaining fibre criteria.

\begin{theorem}[Analytic tangent norms]\label{th:analytic}
Let \(n\ge4\) and let \(E\in\rc^{1,4}\) be Landsberg.
If \(E_x\) is real analytic on a dense set of fibres, then \(E\) is
Berwald. On a connected base, one nonquadratic real-analytic \(E_x\)
suffices. In that case all tangent energies are real analytic.
\end{theorem}

For smooth metrics the single-fibre and dense-fibre statements were
proved by Li and Liu \cite[Theorem~1.3 and Corollary~7.2]{LLv}.
At order \(\rc^{1,4}\), the Landsberg equation still supplies the
continuous tensor \(B=D_y^3G\) needed in the argument
(Lemma~\ref{lem:gain}). The proof is in Section~\ref{sec:analytic}.

\smallskip
\noindent\emph{Outline of the proofs.}
To prove Theorem~\ref{th:open}, suppose that \(\Oset\ne\varnothing\).
In cases \textup{(i)} and \textup{(ii)} we must first show that \(R\)
vanishes there. In affine fibre coordinates each output component of \(R\) is a closed two-form on
the fibre. Its Fourier support, together with the geometry of the
indicatrix, forces its coefficients to be linear in \(y\)
(Sections~\ref{sec:symbol} and~\ref{sec:fibres}). The orbit comparison
in Proposition~\ref{prop:flat} then gives \(R=0\) over \(\Oset\).
For the orbit comparison and the angular structure equations we use the
work of Li, Mao and Zhou \cite{closed,open}. Appendix~\ref{app:orders} records the derivative counts.

Once \(R=0\), the horizontal fields commute. They identify nearby
indicatrices over \(\Oset\) with one compact Riemannian manifold.
On it the Berwald quartic has a component of full rank and constant
angular curvature \(\kappa\)
(Lemma~\ref{lem:flat-full} and Proposition~\ref{prop:product}).
If \(\kappa=1\), the axes of the Cartan cubic extend to a maximum of
\(\log\det g\), where its trace must vanish
(Proposition~\ref{prop:unit}). If \(\kappa\ne1\), two differential
identities determine the derivatives of the spectral parameters up to
order two. Their continuation gives a function of the spectral gaps
which has an interior maximum and a strictly positive directional
derivative there (Propositions~\ref{prop:nonunit} and~\ref{ep:negative}).

The closed-base cases of Theorem~\ref{th:closed} and the measure
case of Theorem~\ref{th:measure} use geodesic transport.
Let \(C=\tfrac12 D_y g\) and let \(\B\) be \(D_y^3G\) with its output
index lowered. When \(R\) is linear in \(y\), a parallel frame along a
unit geodesic gives
\[
            (D_y C)(t)=(D_y C)(0)-t\,\B(0).
\]
Compactness of the unit bundle bounds \(D_yC\), so \(\B(0)=0\).
Under forward completeness, a nonzero \(\B(0)\) instead yields
disjoint geodesic translates of an open set of positive contact
measure, forcing at least linear growth of the volumes of forward
balls. For measure-valued \(R\), the factors in the derivative of
\(P=|\B|_g^2\B\) annihilate the singular contribution on
\(\partial\Oset\). The bounded function
\(\arctan\langle D_y C,P\rangle_g\) then controls the boundary flux
(Section~\ref{sec:closedproof}).
For smooth metrics see Mao and Zhou \cite{MZ} and
Li, Mao and Zhou \cite{closed} on closed bases, and Li and Liu
\cite[Theorem~1.1]{LLv} for the volume-growth criterion under forward
completeness.

\section{One derivative from the Landsberg equation}\label{sec:gain}
Use lower-case \(\gamma^a_{jk}\) for the Levi--Civita symbols of the
Riemannian metric \(g_x\) on the slit vector space, and upper-case
\(\Gamma^a_{jk}\) for the Berwald coefficients in \eqref{eq:spray}.
Set \(p_i=D_iE\). Euler's identity gives \(p_i=g_{ij}y^j\).
Contract \eqref{eq:spray} with \(y^i\) and differentiate the result in \(y^j\) to obtain
\[
 2p_aG^a=y^i\partial_iE,\qquad
 2g_{ja}G^a+2p_aN_j^a=\partial_j E+y^iD_j\partial_iE .
\]
Subtracting the spray formula gives \(p_aN_j^a=\partial_jE\). Differentiating twice gives, in
distributions if necessary,
\begin{equation}\label{eq:weakclassical}
  \partial_i g_{jk}-(\mathcal L_{N_i}g)_{jk}
       =D_aE\,D_jD_k N_i^a .
\end{equation}
Thus \eqref{eq:metric} agrees with the usual Landsberg condition.

\begin{lemma}\label{lem:gain}
If \(E\in\rc^{1,4}\) satisfies \eqref{eq:metric}, then
\(B^a{}_{ijk}=D_jD_kN_i^a=D_iD_jD_kG^a\) exists and is jointly
continuous on \(\Tz\). In particular \(G(x,\cdot)\in C^3\).
If \(E\in\rc^{3,r}\) for \(r\ge6\), then
\[
                  B\in\rc^{2,r-4},\qquad N\in\rc^{2,r-2}.
\]
\end{lemma}
\begin{proof}
Initially \(N_i\) has one continuous fibre derivative. Varying the
Levi--Civita connection in the direction \(\partial_i g=\mathcal L_{N_i}g\)
gives
\begin{align}
 D_jD_kN_i^a={}&\partial_i\gamma^a_{jk}-N_i^bD_b\gamma^a_{jk}
 +\gamma^b_{jk}D_bN_i^a
 -\gamma^a_{bk}D_jN_i^b-\gamma^a_{jb}D_kN_i^b. \label{eq:gain}
\end{align}
To obtain the identity with only one classical fibre derivative of \(N_i\),
use the variation formula for the Levi--Civita connection,
\[
 2g_{ab}\dot\gamma^b_{jk}
 =\nabla_jH_{ka}+\nabla_kH_{ja}-\nabla_aH_{jk},
 \qquad H=\partial_i g=\mathcal L_{N_i}g.
\]
This formula holds with weak derivatives in \(y\), as one sees by
smoothing \(N_i\) on a fibre chart. Each term on the right of
\eqref{eq:gain} is continuous. Even \(\partial_i\gamma\) uses only
one base and three fibre derivatives of \(E\). Thus \(D_kN_i\) has
continuous weak first derivatives in \(y\). Mollification and integration
on line segments give classical derivatives with these same values.

For the higher-order assertion the spray formula first gives
\[
 N\in\rc^{2,r-3},\qquad D_yN\in\rc^{2,r-4},\qquad
 \gamma\in\rc^{3,r-3}.
\]
Substitution in \eqref{eq:gain} gives \(D_y^2N=B\in\rc^{2,r-4}\).
This accounts for every derivative of \(N\) with at least two fibre
indices. Those with at most one fibre index already follow from the
initial bounds, since there are at most two base indices.
\end{proof}

On a fixed fibre put \(p=D_yE\), \(C=\tfrac12D_yg\),
\(\B_{aijk}=g_{ab}B^b{}_{ijk}\). For a Landsberg energy, \eqref{eq:weakclassical}
gives \(p_a B^a{}_{ijk}=0\). On a single fibre this identity can be assumed
directly. Differentiating it in distributions gives
\begin{equation}\label{eq:sym}
    \B_{lijk}=-p_aD_lD_iD_jD_kG^a.
\end{equation}
The right side is symmetric. Thus \(\B\) is a continuous symmetric quartic
annihilating the radial direction in every slot. Let
\(\Sigma=\{2E=1\}\), \(h=g|_{T\Sigma}\), and \(Q=\B|_{T\Sigma}\).
We also denote the restriction of \(C\) by \(C\), and write
\(h(C_XY,Z)=C(X,Y,Z)\). With \(R_0(X,Y)Z=h(Y,Z)X-h(X,Z)Y\) one has
\begin{align}
 R^h(X,Y)&=R_0(X,Y)-[C_X,C_Y], \qquad
                     \nh C\in\Sym^4 T^*\Sigma,\label{eq:gauss}\\
 (\nh_X Q)(Y,Z,U,W)-(\nh_Y Q)(X,Z,U,W)
  &=Q(X,C_YZ,U,W)-Q(Y,C_XZ,U,W). \label{eq:twist}
\end{align}
For \eqref{eq:gauss}, the ambient Levi--Civita connection in affine fibre
coordinates is \(D+C^\sharp\), and \(g=\dd r^2+r^2h\), \(r=F\).
These give the two identities by expansion of the curvature and symmetry
of \(D^4E\). For \eqref{eq:twist}, write
\(\B_{aijk}=g_{ib}D_aD_jD_kG^b\).
In \(D_e\B_{aijk}-D_a\B_{eijk}\) the fourth derivatives cancel as
distributions. The result is twice
\(U_i=C_{ei}{}^b\B_{abjk}-C_{ai}{}^b\B_{ebjk}\).
Permuting \(i,j,k\) gives \(U_i=U_j=U_k\), with the slots permuted
accordingly. Passing to the metric connection subtracts their sum, giving
\(-U_i\). Radial terms drop out on \(\Sigma\). This last calculation can
equally be made in coordinates \((r,\theta)\) on a cone chart and tested
against a radial cutoff. Homogeneity gives the identity on \(r=1\)
without taking the trace of a general distribution on a hypersurface.
Interchanging \(Z,U\) in \eqref{eq:twist} gives the pointwise identity
\begin{equation}\label{eq:compat}
 Q(Y,C_X Z,U,W)-Q(X,C_Y Z,U,W)
 =Q(Y,C_X U,Z,W)-Q(X,C_Y U,Z,W).
\end{equation}
All coefficients multiplying first distributional derivatives here are
at least \(C^1\).

Write \(\HH_l\) for Berwald horizontal covariant differentiation, with
direction \(\delta_l\) and coefficients \(\Gamma^a_{li}\) from
\eqref{eq:spray}. The Landsberg equation \eqref{eq:metric} reads
\(\HH_l g=0\). Differentiating it in \(y^i\), using
\([D_i,\delta_l]=-\Gamma^a_{li}D_a\) and the symmetry in \eqref{eq:sym},
gives
\begin{equation}\label{eq:DC}
 2(\HH_l C)_{ijk}
   =g_{ak}B^a{}_{lji}+g_{ja}B^a{}_{lki}=2\B_{lijk}.
\end{equation}

\subsection{The curvature fields}\label{sec:transport}
In this subsection suppose \(E\in\rc^{2,4}\). Define
\[
 \delta_i=\partial_i-N_i^aD_a,\quad
 R^a{}_{ij}=\delta_jN_i^a-\delta_iN_j^a,\quad
 R(u,v)=u^iv^jR^a{}_{ij}D_a .
\]
Here \(u,v\in T_xM\) are fixed labels, independent of the fibre variable.
The coefficients of \(R\) are jointly continuous by \eqref{eq:spray}.

\begin{lemma}\label{lem:killing}
On each slit fibre, \(R(u,v)\) is a \(C^2\), one-homogeneous Killing
field of \(g\), tangent to the energy levels. Its coefficients satisfy
\[
                 D_kR^a{}_{ij}+D_iR^a{}_{jk}+D_jR^a{}_{ki}=0 .
\]
\end{lemma}
\begin{proof}
Homogeneity follows from \eqref{eq:spray}.
The bracket \([\delta_i,\delta_j]=R^a{}_{ij}D_a\) kills \(E\) and
preserves the vertical metric by \eqref{eq:metric}. At the stated order
this follows by commuting the two base derivatives of \(E\) and \(g\)
in their transport equations. The resulting derivatives of \(R\) are only
vertical. Testing against a smooth fibre function gives a continuous
function of \(x\), so the distributional identities hold on every fibre.
Similarly, differentiation in \(y\) gives
\begin{equation}\label{eq:dR}
 D_kR^a{}_{ij}=\delta_j\Gamma^a_{ik}-\delta_i\Gamma^a_{jk}
 -\Gamma^b_{jk}\Gamma^a_{ib}+\Gamma^b_{ik}\Gamma^a_{jb}.
\end{equation}
Symmetry of \(\Gamma\) gives the cyclic identity. Testing its left side
in the same way makes it a fibrewise identity at every \(x\).

It remains to recover two fibre derivatives. For a continuous weak
Killing field \(Z\) of a \(C^2\) metric, lower its index and put
\(f_{ij}=\gamma^a_{ij}Z_a\). The equation \(D_iZ_j+D_jZ_i=2f_{ij}\)
gives, in distributions,
\[
 \begin{aligned}
      \Delta Z_j &= 2D_i f_{ij}-D_j f_{ii},\\
      D_iD_j Z_k &= D_i f_{jk}+D_j f_{ik}-D_k f_{ij}.
 \end{aligned}
\]
Here \(\Delta\) is the Euclidean coordinate Laplacian. The first line
gives \(Z\in W^{1,p}_{\mathrm{loc}}\) for \(1<p<\infty\) by interior
\(L^p\) estimates. Equivalently, apply \(D_lD_i\Delta^{-1}\) to a
cutoff of \(f\) and use interior harmonic regularity. Now
\(f\in W^{1,p}_{\mathrm{loc}}\), so the second line gives
\(Z\in W^{2,p}_{\mathrm{loc}}\). Take \(p>n\). Then \(Z\in C^1\), the
right side of the second line is continuous, and \(Z\in C^2\).
\end{proof}

\section{Rank of the angular Berwald quartic}\label{sec:rank}
In this section \(V\) is a single tangent space. Let
\(E\in C^4(V^\circ)\) be a positive, strongly convex, two-homogeneous
energy, and let \(G\in C^3(V^\circ;V)\) be two-homogeneous with
\(D_aE\,D_iD_jD_kG^a=0\). Homogeneity refers to positive dilations.
The identities of Section~\ref{sec:gain} for \(C\) and \(Q\) therefore
hold on \(\Sigma\). Put \(m=\dim\Sigma=n-1\). At \(y\in\Sigma\), the
\emph{insertion rank} and the \emph{radical} of \(Q\) are the rank
and the kernel of
\[
 T_y\Sigma\longrightarrow\Sym^3 T_y^*\Sigma,\qquad
 v\longmapsto Q_y(v,\cdot,\cdot,\cdot).
\]
The level sets of \(D_y^2G\) describe this kernel.

\begin{lemma}\label{lem:leaves}
On an open cone of constant insertion rank, the angular radical of \(Q\)
is a \(C^1\) bundle. Its leaves are open pieces of intersections of
\(\Sigma\) with linear subspaces of \(V\).
\end{lemma}
\begin{proof}
In fixed affine coordinates set \(\Gm(y)=D_y^2G\), with values in
\(A=\Hom(\Sym^2V,V)\).
Its derivative is continuous. Its kernel is the full radical of \(\B\),
since \(g\) is nonsingular and \(\B\) is symmetric. On a small
constant-rank chart its image is a \(C^1\) submanifold \(Z\subset A\).
For \(z=\Gm(y)\), symmetry of \(D^3G\) gives
\begin{equation}\label{eq:kern}
 \ker D\Gm_y
 =\{v\in V: H(v,w)=0\ \text{for every }H\in T_z Z,\ w\in V\}.
\end{equation}
Indeed each \(H\) is \(D\Gm_y(u)\), and \(D^3G(u,v,w)=D^3G(v,u,w)\).
Thus the tangent plane to a local level set is the same at all its points.
Projection to the quotient by this tangent space is constant along every
path in a plaque. Thus a connected plaque lies in the corresponding affine plane. The plaque is open
in this plane by the inverse function theorem. Since \(\Gm\) has degree zero,
\(y\in\ker D\Gm_y\), so the plane also passes through zero.

To determine the regularity of the radical, choose a \(C^1\) constant-rank chart
\(y=\psi(z,t)\), with \(t\) along a plaque of dimension \(k\).
For fixed small \(t_0,\ldots,t_k\) the secants
\(\psi(z,t_j)-\psi(z,t_0)\), \(1\le j\le k\), can be chosen independent
at the central plaque. They remain independent nearby and span its tangent
plane for each \(z\). They depend \(C^1\) on \(z\).
Intersecting this bundle with \(\ker p_y\) gives the angular radical.
The intersection has constant codimension one in the bundle since
\(p_y(y)=2E(y)>0\).
\end{proof}
On a constant-rank set write \(N=\radic Q,\ P=N^{\perp_h}\) and
\(\cc=\nh-C^\sharp\). For \(v\in N\), extend \(v\) locally as a
section of \(N\) and set \(S_vX=-(\cc_Xv)_P\) for \(X\in P\).
The projection makes \(S_v\) independent of the extension.

\begin{proposition}\label{prop:rank}
Let \(m\ge3\), \(Q\not\equiv0\), and let \(q\) be its maximum insertion
rank. If \(q<m\), then at every point of rank \(q\), \(C=0\) and
\(S_v\) has no real eigenvalue for \(0\ne v\in N\). At each point of
rank \(m\), all sectional curvatures of \(h\) are equal.
\end{proposition}
\begin{proof}
\emph{A nonzero radical.}
First suppose \(q<m\). On the maximum-rank set write
\(N=\radic Q\), \(P=N^{\perp_h}\), \(b=Q|_{P^4}\).
An operator \(L\) belongs to the centroid of \(b\) if
\(b(LX,Y,Z,W)=b(X,LY,Z,W)\). Symmetry permits the same interchange in
any pair of slots. For two such operators,
\[
 b(LHX,Y,Z,W)=b(X,LY,HZ,W)=b(HLX,Y,Z,W).
\]
The radical of \(b\) is zero, so \(LH=HL\).
Formula \eqref{eq:compat} with two radical arguments gives
\[
 C(N,N,P)=0,\qquad A_v=C_v|_P\text{ is self-adjoint and belongs to the
 centroid}\quad(v\in N).
\]
For the first assertion put \(X,U\in N\) and \(Y,Z,W\in P\).
For the second put \(X=v\) and take all other arguments in \(P\).

The centroaffine connection \(\cc=\nh-C^\sharp\) satisfies
\(D_XY=\cc_XY-h(X,Y)y\). Lemma~\ref{lem:leaves} gives
\(\cc_NN\subset N\). The preceding cubic identities and metricity give
\(\nh_NN\subset N\), \(\nh_NP\subset P\).
For a \(C^1\) radical field \(v\) let
\[
 T_vX=-(\nh_Xv)_P,\qquad S_v=T_v+A_v=-(\cc_Xv)_P .
\]
Insert \(v\) and four active arguments in \eqref{eq:twist}. Differentiating
the identically zero insertion of \(v\) in direction \(X\) gives
\[
 (\nabla^{h,P}_v b)(X,Y,Z,W)=b((T_v-A_v)X,Y,Z,W)
\]
as distributions. The left side is symmetric in the four slots, so the
continuous right side is symmetric at every point. Hence \(S_v,T_v,A_v\)
all lie in the commutative centroid. This calculation differentiates only
a zero component and a \(C^1\) radical field.

Fix \(y_0\) and \(0\ne v_0\in N_{y_0}\). The centroaffine geodesic
in the oriented plane of \(y_0,v_0\) may be parametrized as
\(y(\theta)=r(\theta)(\cos\theta,\sin\theta)\) with
\(r=1/F(\cos\theta,\sin\theta)\).
The affine parameter satisfies \(\dd t/\dd\theta=r^2/\det(y_0,v_0)\).
Consequently
\begin{equation}\label{eq:geo}
 y''=-a(t)y,\qquad a(t)=h(y',y')\ge a_0>0 ,
\end{equation}
with periodic position and velocity. Indeed \(\det(y,y')\) is constant
and differentiating \(F(y)=1\) twice gives the coefficient of \(y\).
As long as the curve stays on the maximum-rank set, each small arc is in
its initial plaque by Lemma~\ref{lem:leaves} and uniqueness. The full radical
\(L=\ker D\Gm_{y(t)}\subset V\) is fixed along the arc.

Vary the initial point over a transversal in \(\Sigma\), with tangent
space \(P_{y_0}\), and vary the initial velocity by a \(C^1\) radical
section. The geodesics and their velocities are \(C^1\) in this parameter.
For each variational field \(J\), equation \eqref{eq:geo} in \(V/L\)
gives \([J]''=-a[J]\), with
\([J'(0)]=-S_{v_0}[J(0)]\). Identify \(P_{y_0}\) with \(V/L\). If
\(f,k\) solve \(u''+au=0\) with initial pairs \((1,0),(0,1)\), put
\[
            Y(t)=f(t)\id-k(t)S_{v_0}.
\]
Then \([J(t)]=Y(t)[J(0)]\). On every compact subarc in the maximum-rank
set the nearby geodesics also stay in this set. The value of \(\Gm\)
is constant on each of them. Differentiation in the transverse parameter
gives the identity of maps from \(V/L\) to \(A\)
\begin{equation}\label{eq:denom}
          \overline{D\Gm}_{y(t)}\,Y(t)=\overline{D\Gm}_{y_0}.
\end{equation}
The right side is injective. If the arc reaches a finite endpoint
with \(Y\) invertible, \eqref{eq:denom} still holds there by continuity.
It gives rank at least \(q\), so the arc continues in the open
maximum-rank set.

Now suppose \(S_{v_0}\) has a real eigenvalue \(\lambda\). Set
\(b=f-\lambda k\). While \(b>0\),
\[
       w=b'/b,\qquad w'=-a-w^2\le -a_0-w^2,\qquad b(0)=1 .
\]
Comparison with \(w'=-a_0-w^2\) gives a finite positive zero of \(b\).
Thus \(Y\) has a first singular time. The arc continues up to that
time, where \eqref{eq:denom} contradicts injectivity. This excludes
real eigenvalues. Since the Wronskian of \(f,k\) is one, they never
vanish together, and \(Y(t)\) is invertible for all \(t\). The rank
therefore stays \(q\) along the entire periodic geodesic.

The commuting family \(S_v\) has a common complex eigenvector. The
imaginary part of the corresponding eigenvalue is a real linear functional
of \(v\) with trivial kernel. Thus \(N\) is a line, and \(q\) is even.
Choose an \(h\)-unit section \(v\) of this line, and put \(c=C(v,v,v)\),
\(A=A_v\), \(T=T_v\). Then \(\nh_vv=0\) and \(\nh_Xv=-TX\) for
\(X\in P\). In an \(h\)-parallel active frame, Codazzi for \(C\) gives
\[
 h(A'X,Y)=(\nh_X C)(v,v,Y)=h((2A-c\id)TX,Y).
\]
Both \(A\) and \(A'\) are self-adjoint, and \(A\) commutes with \(T\).
If \(2\alpha\ne c\) on an eigenspace of \(A\), the restriction of \(T\)
would be self-adjoint there, giving a real eigenvalue for \(S_v=T+A\).
Hence \(A=(c/2)\id\), \(A'=0\), and \(v(c)=0\).
For the affine velocity \(y'=u v\), \(u>0\), the equation
\(\nh_{y'}y'=C_{y'}y'\) gives \(\dd(\log u)/\dd s=c\) in arc length
\(s\). Integration over a period gives \(c=0\). Thus \(C(v,\cdot,\cdot)=0\).

Write \(\eta=C|_{P^3}\). Codazzi now gives
\((\nabla^{h,P}_v\eta)(X,Y,Z)=\eta(TX,Y,Z)\). Hence \(T=S_v\) moves
between slots of both \(\eta\) and \(b\). Over \(\C\), split \(P=P_+\oplus P_-\)
into the generalized eigenspaces in the upper and lower half planes.
The two projections are polynomials in \(T\), so mixed components of
both tensors vanish. In \eqref{eq:compat} take \(X,Z\in P_+\) and
\(Y,U,W\in P_-\). It follows that
\(b(Y,\eta^\sharp(X,Z),U,W)=0\).
The restriction to \(P_-^4\) has trivial radical, so for
\(\alpha=\eta(X,Z,\cdot)\) one has \(h^{-1}\alpha\in P_+\).
Since \(\alpha\) kills \(P_-\), its conjugate kills \(P_+\). Hence
\[
 0=\overline\alpha(h^{-1}\alpha)
   =|\operatorname{Re}\alpha|_{h^{-1}}^2+|\operatorname{Im}\alpha|_{h^{-1}}^2 .
\]
Thus \(\alpha=0\) for every \(X,Z\in P_+\). Conjugation gives the same
conclusion on \(P_-\), so \(\eta=0\). This proves the deficient-rank assertion.

\emph{Full rank.}
Set \(K(X,Y)=[C_X,C_Y]\). At a single point decompose
\(T\Sigma=\bigoplus_\alpha H_\alpha\) into orthogonal irreducible blocks
for the self-adjoint contractions \(Q_{uv}\), where
\(h(Q_{uv}z,w)=Q(u,v,z,w)\). Orthogonality and symmetry make every mixed
quartic coefficient zero. Each block has trivial radical. Equation
\eqref{eq:compat} then makes \(C\) split in the same blocks. In detail, for
two complementary sums \(H,H'\) take \(X,U\in H'\), \(Y,Z,W\in H\).
Only \(Q(Y,C_XU,Z,W)\) survives. Hence \(C(H',H',H)=0\), and interchange
of the sums gives \(C(H,H,H')=0\). On each block of dimension at least
two the pointwise algebraic theorem \cite[Appendix C, Theorem C.13]{closed}
applied to the restricted tensors now gives
\begin{equation}\label{eq:block}
 K(X,Y)|_{H_\alpha}=s_\alpha (X_\alpha\wedge Y_\alpha),\qquad
 (u\wedge v)w=h(v,w)u-h(u,w)v .
\end{equation}
Indeed an irreducible self-adjoint family has scalar self-adjoint commutant,
and contractions with labels outside a block act there by zero.
For a one-dimensional block take \(s_\alpha=0\).
This use of the algebraic theorem involves the values of the tensors only.

Suppose a full-rank point \(p\) is anisotropic. Formula \eqref{eq:block}
gives a proper block \(H\) with \(s_H\ne0\) and \(\dim H\ge2\).
Extend a unit vector of \(H\) at \(p\) to a \(C^1\) field \(u\), and take
a local orthonormal frame \((e_i)\). The field
\begin{equation}\label{eq:detect}
                 J=-\sum_i K(u,e_i)^2
\end{equation}
is \(C^1\), since \(E\in C^4\). At any full-rank point, choose blocks at
that point only. On a block of dimension \(b\ge2\), its restriction is
\[
 J|_{H_\alpha}=s_\alpha^2
   \bigl(|u_\alpha|^2\id+(b-2)u_\alpha\otimes u_\alpha^\flat\bigr).
\]
This follows by summing the squares in an orthonormal basis adapted to the
blocks. On a nonzero block the ratio of largest to smallest eigenvalue
is at most \(m-1\). At \(p\), \(J\) is positive on \(H\) and zero on
\(H^\perp\). Choose \(a,b_0>0\) with \((m-1)a<b_0\) so that, on a smaller
full-rank neighborhood, the spectrum is in
\([0,a]\cup[b_0,\infty)\), with both clusters present.
The projector \(\Pi\) onto the upper cluster is \(C^1\) by the resolvent
formula. At each point it selects whole blocks by the eigenvalue ratio.
Thus \(Q\) and \(C\) split along the \(C^1\) summands
\(P=\im\Pi\) and \(P'=\ker\Pi\).

Take \(Y,Z\in P'\), \(X_1,X_2,X_3\in P\) in \eqref{eq:twist},
with differentiating directions \(Y,X_1\). Both terms on the right
vanish. On the left the derivative with two slots in each block
vanishes, including its connection terms. The other derivative gives
\[
 Q(X_1,X_2,X_3,(\nh_YZ)_P)=0,\qquad
 \text{hence}\quad \nh_{P'}P'\subset P'.
\]
The product rule here uses \(C^1\) sections, and the surviving term is
continuous. Interchanging \(P,P'\) and using metricity gives
\(\nh\Pi=0\). Its coordinate equation gives \(\Pi\in C^2\), so a
mixed plane has curvature zero. The Gauss equation \eqref{eq:gauss}
and the block formula \eqref{eq:block} give curvature one on that
plane. This contradiction proves pointwise isotropy.
\end{proof}

\begin{lemma}\label{lem:split}
If \(Q\) is \(C^1\) on an open set of full insertion rank, there is an
open dense subset on which the self-adjoint commutant of its contractions
\(Q_{uv}\) consists of the scalars.
\end{lemma}
\begin{proof}
In a local orthonormal frame put
\[
       \mathcal L(A)=([A,Q_{e_i e_j}])_{i\le j},\qquad A=A^* .
\]
Where the kernel is one-dimensional a nonzero minor shows that this
remains true nearby. If the complement contained an open set, choose
within it a smaller set on which \(\rank \mathcal L\) is constant.
A nonzero minor gives a \(C^1\) kernel frame and hence a nonscalar
self-adjoint section there. A separated cluster of its eigenvalues gives
a \(C^1\) orthogonal projection commuting with every \(Q_{uv}\).
Thus the quartic splits across its image and kernel. The mixed-slot
calculation at the end of Proposition~\ref{prop:rank} makes the projection
parallel and gives curvatures zero and one on the same mixed plane.
\end{proof}

We shall use the following normalization whenever the angular metric
has constant curvature on an entire indicatrix. For smooth energies
it is proved in \cite[Proposition~2.20]{LL}.

\begin{proposition}\label{lem:normal}
Let \(E\in C^4(V^\circ)\) be positive, strongly convex and
two-homogeneous, with \(\dim V=m+1\ge3\). If its whole indicatrix has
constant sectional curvature \(\kappa\), then \(\kappa=1\).
\end{proposition}
\begin{proof}
In fixed linear coordinates put \(\phi=\log\det D^2E|_\Sigma\) and
\(\tau=\tr_h C\). Radial insertion into \(C\) vanishes, so
\(\tau=\tfrac12\dd\phi\). Taking the double trace of \eqref{eq:gauss}
in an \(h\)-orthonormal frame gives
\begin{equation}\label{eq:normalize}
 m(m-1)(1-\kappa)
   =\sum_{i,j}h([C_{e_i},C_{e_j}]e_j,e_i)=|\tau|_h^2-|C|_h^2 .
\end{equation}
At a maximum of \(\phi\) we have \(\tau=0\), so \(\kappa\ge1\).

Suppose \(\kappa>1\). The symmetry of \(C\) makes
\(\nabla^t=\nh+tC^\sharp\) torsion-free. The symmetry of \(\nh C\)
cancels the terms linear in \(t\) in its curvature. Hence
\[
 R^{\nabla^t}=R^h+t^2[C,C]
       =\bigl(\kappa+t^2(1-\kappa)\bigr)R_0 ,
\]
where \([C,C](X,Y)=[C_X,C_Y]\). For
\(t^2=\kappa/(\kappa-1)\) this connection is flat. Its coefficients
are \(C^1\), and \(\Sigma\simeq S^m\) is simply connected.
Parallel transport of a nonzero covector therefore gives a global
nowhere vanishing parallel one-form. Torsion-freeness makes it closed,
so it is \(\dd f\) for some \(f\) on \(\Sigma\). At a maximum of \(f\)
it vanishes, a contradiction.
\end{proof}

\section{The characteristic cone}\label{sec:symbol}
Fix a tangent space \(V=T_xM\). Each output component of the nonlinear
curvature in a linear frame defines a two-form
\[
                 u^a=\tfrac12 R^a{}_{ij}(y)\,\dd y^i\wedge\dd y^j .
\]
The cyclic identity in Lemma~\ref{lem:killing} is \(\dd u^a=0\).
At every \(y\) its coefficient array annihilates the kernel of
\(\Lambda^2 V\ni v\wedge w\mapsto R_x(v,w)\), where the image consists
of vector fields on the whole slit space. Thus the values of \(u^a\)
belong to a single subspace of \(\Lambda^2 V^*\). We determine the
angular regularity under which the exterior equation alone gives linear
coefficients.

On the sphere let \(b^s\) be the closure of smooth functions in the
Besov space \(B^s_{2,\infty}\). For a smooth dyadic decomposition
\(\Delta_j\) in the frequency \(\sqrt{-\Delta_{S^{n-1}}}\), membership
in \(b^s\) is equivalent to
\begin{equation}\label{eq:little}
               2^{js}\|\Delta_j f\|_2\longrightarrow0 .
\end{equation}
In particular \(H^s\subset b^s\) by square summability. Equivalently
one may use smooth charts and Euclidean dyadic cutoffs. Indeed real
interpolation between \(H^{s-1}\) and \(H^{s+1}\) gives equivalent
spectral and local \(B^s_{2,\infty}\) norms, and taking the smooth
closure gives the assertion for \(b^s\). We apply these norms to the
affine coefficients of a form restricted to the sphere.
For a subspace \(\mathcal W\subset\Lambda^2(\R^n)^*\), write
\[
 L_\xi w=\xi\wedge w,\qquad
 \mathfrak C=\{\xi\ne0:\ker(L_\xi|_{\mathcal W})\ne0\}.
\]
This is the real characteristic cone of the exterior equation on
\(\mathcal W\).

\begin{proposition}\label{th:fourier}
Assume \(L_\xi|_{\mathcal W}\) is injective for some \(\xi\).
Let \(u\) be a closed two-form on \(\R^n\setminus0\) taking
values in \(\mathcal W\), with positively one-homogeneous coefficients. If \(\mathfrak C\) is
nonempty of codimension \(d\), its coefficients are linear whenever
their angular restrictions lie in \(b^{1+(n-d)/2}\).
Here codimension is that of the largest stratum. In particular,
\(H^{(n+1)/2}\) suffices. If \(\mathfrak C\) is empty, every
one-homogeneous tempered solution closed across the origin has linear
coefficients.
\end{proposition}

\begin{lemma}\label{lem:support}
A distribution of class \(b^{-d/2}_{\rm loc}\) supported on a smooth
submanifold of codimension \(k\ge d\ge1\) is zero. The assertion holds
also on a real algebraic set with all strata of codimension at least \(d\).
\end{lemma}
\begin{proof}
Localize and straighten the submanifold to \(\{z''=0\}\).
By the structure theorem for distributions supported on a submanifold
\cite[Chapter II]{Horm}, the localized distribution \(v\) has the form
\[
 v=\sum_{|\alpha|\le l}v_\alpha(z')\,\partial_{z''}^\alpha\delta_0,
 \qquad
 \widehat v(\xi',\xi'')=
       \sum_{|\alpha|\le l}\widehat v_\alpha(\xi')(\mathrm i\xi'')^\alpha .
\]
The \(v_\alpha\) have compact support. If this polynomial in the \(k\)
normal frequencies is nonzero, let \(l\) be its degree. Its leading
part is bounded away from zero on a bounded open set of tangential
frequencies and a cap of unit normal directions. On a normal annulus
of radius \(2^j\) where the dyadic cutoff is bounded below, this gives
\[
  2^{-jd/2}\|\Delta_j v\|_2\ \ge\ c\,2^{j(l+(k-d)/2)} .
\]
Since \(k\ge d\), this contradicts \eqref{eq:little}.
For an algebraic set use a finite smooth semialgebraic stratification with
the frontier property. Remove the highest-dimensional strata first, in
neighborhoods missing the lower ones, and descend through the dimensions.
\end{proof}

\begin{proof}[Proof of Proposition~\ref{th:fourier}]
Write a coefficient as \(r a(\theta)\). For \(a\in L^1\) its
locally integrable extension is tempered. A radial cutoff at radius
\(\epsilon\) contributes \(O(\epsilon^n\|a\|_1)\) to the weak exterior
equation. Passing to the limit gives
\[
       \dd u=0\quad\text{on }\R^n,\qquad
       \xi\wedge\widehat u=0 .
\]
Where \(L_\xi|_{\mathcal W}\) is injective, a nonzero maximal minor
gives a smooth local left inverse. Thus
\begin{equation}\label{eq:curvature-support}
                    \operatorname{supp}\widehat u\subset\{0\}\cup\mathfrak C .
\end{equation}
For an empty cone the same inclusion holds for any tempered solution
closed across the origin. When the cone is nonempty, put
\(t=1+(n-d)/2\). An angular coefficient in \(b^t\) belongs to \(L^2\),
so its homogeneous extension satisfies \eqref{eq:curvature-support}.

For a spherical harmonic \(Y_l\) of degree \(l\), the Fourier transform
with phase \(e^{-i x\cdot\xi}\), away from zero, is
\begin{equation}\label{eq:four}
 \widehat{rY_l}(\rho\omega)=
 i^{-l}2^{n+1}\pi^{n/2}
 \frac{\Gamma((n+l+1)/2)}{\Gamma((l-1)/2)}
 \rho^{-n-1}Y_l(\omega).
\end{equation}
For \(l\ge2\) put \(P_l=r^lY_l\). The Mellin integral for \(r^{1-l}\) has
integrand \(e^{-tr^2}\) times
\(t^{(l-1)/2-1}/\Gamma((l-1)/2)\). The transform of
\(P_l e^{-tr^2}\) is
\((-i)^l(2t)^{-l}(\pi/t)^{n/2}P_l(\xi)e^{-|\xi|^2/(4t)}\),
by harmonicity. Substitution \(v=|\xi|^2/(4t)\) gives \eqref{eq:four}.
For \(l=0\) use the same Mellin integral with \(e^{-tr^2}-1\) and weight
\(t^{-3/2}/\Gamma(-1/2)\). For \(l=1\) the input is linear, so its transform
vanishes off zero.

Let \(A\) be the angular factor of \(\widehat u\) away from zero.
The gamma ratio in \eqref{eq:four} is \(O((1+l)^{1+n/2})\). Since the
multiplier preserves each harmonic degree, on a dyadic block it gives
\[
  2^{-jd/2}\|\Delta_j A\|_2
     \le C\,2^{jt}\|\Delta_j a\|_2\longrightarrow0,\qquad
  t=1+(n-d)/2 .
\]
The formula extends from finite harmonic sums by smooth spectral
truncation. The inputs converge in angular \(L^2\), their homogeneous
extensions converge as tempered distributions, and the transformed
series converges distributionally on each annulus.

Thus \(A\in b^{-d/2}\). By \eqref{eq:curvature-support} its support on
the dual sphere has codimension at least \(d\). Lemma~\ref{lem:support}
gives \(A=0\). In the empty-cone case \eqref{eq:curvature-support}
already gives the same conclusion off zero. A distribution supported
at the origin has polynomial inverse Fourier transform. Homogeneity of
degree one leaves just the linear terms.
\end{proof}

\section{Linearity on the indicatrix}\label{sec:fibres}
Let \(E\in\rc^{1,4}\) be a Landsberg energy in dimension \(n\ge3\). Put
\(K_x=\Isom(\Sigma_x,h_x)^0\) and
\(\phi_x=(\log\det g_x)|_{\Sigma_x}\) in any linear fibre coordinates.
A linear change of fibre coordinates adds only a constant to \(\phi_x\).
Along a base path, a horizontal lift \(y\) and its variation \(v\) satisfy
\[
 \dot y^a=-N_i^a\dot x^i,\qquad
 \dot v^a=-\Gamma^a_{ij}\dot x^i v^j .
\]
Conservativity preserves \(E\), and \eqref{eq:metric} preserves
\(g(v,w)\). The unit levels stay in a compact annulus on each compact
coordinate segment. By Lemma~\ref{lem:gain}, \(N_i\) has two continuous
fibre derivatives. Horizontal translation and its inverse along the
reversed path are therefore \(C^2\) isometries of the whole indicatrices.
Since \(h_x\) is \(C^2\), its Christoffel symbols are \(C^1\), and
the connection transformation law makes these isometries \(C^3\).
In particular they preserve angular curvature and conjugate the groups
\(K_x\).

For the curvature-field tests in this section assume \(E\in\rc^{2,4}\).
Let \(\mathcal W_x=\Ann(\ker\mathcal R_x)\), and let
\(\mathfrak C_x\) be its real characteristic cone.

\begin{proposition}\label{prop:tests}
On each connected component suppose that a dense set of fibres
satisfies the applicable condition below.
\begin{enumerate}
\item If \(K_x\) is nontransitive and \(\mathfrak C_x\ne\varnothing\),
the affine coefficients of every curvature form \(u^a\), restricted to
an auxiliary unit sphere, belong to \(b^{1+(n-d_x)/2}\), where
\(d_x=\operatorname{codim}\mathfrak C_x\).
\item If \(K_x\) is transitive, \(h_x\) has curvature one and
\(\phi_x\) is nonconstant, then \(\phi_x\) has a nonempty regular level.
\end{enumerate}
Then on each component either \(B\equiv0\) or all curvature fields
are linear in the affine fibre coordinates.
\end{proposition}
\begin{proof}
\emph{A proper orbit.}
We use the normal-label identity of \cite[Theorem 4.3]{closed} and
the incidence argument of \cite[Lemma 5.2]{closed}. The compact isometry
group has \(C^2\) orbits for a \(C^2\) metric. One can use flows of its
Killing fields as local group parameters and the finite regularity isometry
theorem \cite{MT}. At a point \(y\) of a proper positive-dimensional orbit
\(Y\), write \(T_y\Sigma=T\oplus N\), where \(T=T_yY\) and \(N=T^\perp\).
Every curvature field is tangent to \(Y\). The radial component of the
cyclic identity of Lemma~\ref{lem:killing} gives
\[
 h(Mu,v)=h(u,Mv),\qquad Mu=R(y,u)(y).
\]
Thus \(\im M\subset T\) and \(M|_N=0\). For \(\nu\in N\), the field
\(Z_\nu=R(y,\nu)\) vanishes at \(y\). Its linearization
\(A_\nu=(\nabla^hZ_\nu)_y\) is skew and preserves \(T,N\). The normal
component of the cyclic identity gives \(A_\nu\nu'=A_{\nu'}\nu\).
Hence \(h(A_\nu\nu',\nu'')\) is symmetric in its first two arguments
and skew in its last two. It vanishes, so \(A_\nu|_N=0\).

Put \(A=A_\nu|_T\) and let \(S_\nu\) be the shape operator of \(Y\),
with \(h(S_\nu u,v)=h(\nu,\nabla^h_u v)\) for fields tangent to \(Y\).
Write \(C_\nu^T\) for the tangential part of \(C_\nu|_T\).
Taking the tangential component of the cyclic identity on
\((\nu,y,u)\), then its skew part in \(T\), gives the first formula below.
Taking the normal component on \((u,y,v)\) and pairing it with \(\nu\)
gives the second.
\[
 2A=-[S_\nu+C_\nu^T,M|_T],\qquad [S_\nu-C_\nu^T,M|_T]=0 .
\]
Thus \(A=-[S_\nu,M|_T]\). The flow of \(Z_\nu\) preserves the second
fundamental form and fixes every normal vector at \(y\), so
\([A,S_\nu]=0\). Cyclicity of the trace gives
\[
  |A|^2=-\tr(A^2)=\tr([A,S_\nu]M|_T)=0 .
\]
Both initial data for the Killing field \(Z_\nu\) vanish at \(y\).
The Jacobi equation gives \(Z_\nu=0\) on \(\Sigma\), and homogeneity
gives \(R(y,\nu)=0\) on the slit fibre.

Here is the resulting incidence argument. Put \(V=T_xM\), \(P=\operatorname{span}Y\)
and \(b=\dim Y\). For \(\omega\in\mathcal W_x\) set
\[
       X_\omega(y)=g_y^{-1}\omega(y,\cdot).
\]
This vector is angular by alternation. It is tangent to \(Y\), since
\(\omega(y,\nu)=0\) for each angular normal \(\nu\).
It suffices to find \(\xi\) with
\(\mathcal W_x\cap(\xi\wedge V^*)=0\).

If \(\dim P=b+1\), the inclusion \(Y\subset\Sigma\cap P\) is open
by the inverse function theorem and closed by compactness. This section
is connected, so \(Y=\Sigma\cap P\).
Choose \(\xi\) close to a nonzero covector annihilating \(P\), with
\(\xi|_P\ne0\), so that the angular-normal projection of \(g_y^{-1}\xi\)
is nonzero throughout \(Y\). Take \(\omega=\xi\wedge\eta\) in \(\mathcal W_x\).
At \(y\in Y\cap\ker\xi\), tangency of
\(X_\omega(y)=-\eta(y)g_y^{-1}\xi\) gives \(\eta(y)=0\).
Such \(y\) span \(P\cap\ker\xi\) by radial rescaling. After subtracting
a multiple of \(\xi\) we have \(\eta|_P=0\). At a point where
\(\xi(y)\ne0\), the vector \(X_\omega=\xi(y)g_y^{-1}\eta\) is both
angular-normal and tangent, so \(\eta=0\).

If \(\dim P>b+1\), fix \(y_0\in Y\) and choose \(\xi\) annihilating
\(\R y_0+T_{y_0}Y\) with \(\xi|_P\ne0\). If
\(0\ne\xi\wedge\eta\in\mathcal W_x\), tangency gives
\(\eta(y_0)=0\). At any zero of the corresponding field,
\[
 D_vX_\omega=g_y^{-1}\bigl(\xi(v)\eta-\eta(v)\xi\bigr),\qquad
 L_y=\im DX_\omega=\operatorname{span}(g_y^{-1}\xi,g_y^{-1}\eta).
\]
The rank-two skew-adjoint derivative at \(y_0\) preserves \(T_{y_0}Y\).
Its square is a nonzero multiple of the projection onto \(L_{y_0}\).
The action on that plane is a rotation, and the plane contains the
normal vector \(g^{-1}\xi\). Hence \(T_{y_0}Y\perp L_{y_0}\).
Project \(p=\dd E\) to \(V^*/\operatorname{span}(\xi,\eta)\) and call
the resulting map \(f\). Then \(\ker Df_y=L_y\) and \(Df(X_\omega)=0\).
Thus \(f|_Y\) is locally injective at \(y_0\), and integral curves of
\(X_\omega\) in this neighborhood are constant. At any boundary point
of the set of stationary neighborhoods in \(Y\), both \(X_\omega\) and
\(DX_\omega|_{TY}\) vanish. Once more \(TY\perp L_y\) and \(f|_Y\)
is locally injective. Connectedness gives \(X_\omega=0\) throughout \(Y\).
Independence of \(\xi,\eta\) now forces \(\xi|_P=0\), a contradiction.

If all orbits are points the curvature fields vanish. Otherwise the preceding
argument supplies the injective symbol. Lemma~\ref{lem:killing} and
Proposition~\ref{th:fourier} apply to each curvature form \(u^a\).

\emph{A transitive action.}
Suppose some fibre has \(B\ne0\).
For \(n\ge4\), Proposition~\ref{prop:rank} gives an isotropic point of
its indicatrix. When \(n=3\), each point of the indicatrix is isotropic
because its tangent plane has dimension two. Transitivity gives constant
curvature. Proposition~\ref{lem:normal} makes it one, and horizontal
transport carries this fact throughout the component. We next give the differentiability details of round-fibre
linearity \cite[Section 7]{closed}.

Develop the simply connected flat cone by the radial extension of a round
isometry, \(z=\Phi(y)\), with \(P=D_y\Phi\). In Euclidean coordinates
on the developed space \(W\) one has \(\dd P=A P\), with
\(A\) the transported \(C^\sharp\), a \(C^1\) matrix-valued one-form.
Indeed \(D\Phi\) solves \(D_uP=P C^\sharp_u\) in affine coordinates.
The insertions of \(A\) commute by flatness, \(\dd A=0\),
and \(\widehat C(\xi,\eta,\zeta)=\langle A(\xi)\eta,\zeta\rangle\)
and \(\partial\widehat C\) are symmetric. Simultaneous diagonalization gives
\[
 \widehat C=\sum\lambda_i(e_i^*)^3,\qquad
 \varphi=\log|\det P|,\qquad \nabla\varphi=\sum\lambda_i e_i .
\]
Here \(P,\varphi\) are viewed in \(z\) coordinates as needed. The coefficients
are nonzero on the active axes, which are tangent to the unit sphere.
Since \(2\varphi=\phi_x\circ\Phi^{-1}\) there, the regular-level condition
is the one in the statement. A constant \(\varphi\) gives \(\widehat C=0\)
and \(P\) constant, whence linearity of the homogeneous Killing fields.

Take a nonempty compact regular level and let \(q\) be the smallest
insertion rank on it. At a rank-\(q\) point choose its signed axes.
A single insertion \(A(w)\) has distinct simple eigenvalues on those axes
if \(w=\sum_i i e_i/\lambda_i\) at the chosen point. Its spectral projectors
continue the axes as \(C^1\) fields. The residual cubic
\(H=\widehat C-\sum\lambda_i(e_i^*)^3\) has all slots perpendicular to
the selected axes. Differentiating this projection identity and using
symmetry of \(\partial\widehat C\) gives
\( |\partial_{e_i}H|\le c|H|\).
In fact on three perpendicular arguments the only term is
\(-H(\partial_Xe_i,Y,Z)\), and differentiating the three projections
gives the bound on arbitrary arguments.

If \(q\ge2\), the field \(e_i/\lambda_i-e_j/\lambda_j\) is tangent to the
level and preserves \(H=0\) by Gronwall's inequality. The space of ordered
orthonormal axes representing the whole cubic in rank \(q\) on the level
is compact because it is closed in the product of the level with \(q\) spheres,
and a zero coefficient in its closure would violate minimality of \(q\).
Local continuation of the signed axes is unique by their simple eigenlines.
Thus the lifted curve is complete and \(|e_j'|\le b\) there.
For \(t>2b\) the flat connection \(\dd+tA\) has a global parallel frame
on the simply connected slit space, bounded on the unit sphere.
Along the curve choose the parallel section \(w\) with initial
value \(e_j\). With \(P_i\) the axis projectors, it satisfies
\(w'=t(P_j-P_i)w\). Put \(H_0=2\langle w,e_j\rangle^2-|w|^2\).
Where \(H_0\ge0\), write \(w=\langle w,e_j\rangle e_j+w^\perp\).
Then \(|w^\perp|\le|\langle w,e_j\rangle|\), and differentiation gives
\[
         H_0'\ge(2t-4b)H_0,\qquad H_0(0)=1.
\]
Thus \(H_0\) grows at least exponentially along the complete curve,
contradicting boundedness of \(w\). It follows that \(q=1\).

From a rank-one point follow \(z'=\nabla\varphi/|\nabla\varphi|^2\).
The same residual estimate preserves rank one. Indeed the remaining
direction \(\tr H\) is \(O(|H|)\), and \(D H\) is bounded locally.
The forward endpoint time is finite since \(\varphi'=1\), and cluster
points there are critical by local ODE continuation. At a critical point
\(\widehat C=0\). Along the arc put \(e=\nabla\varphi/|\nabla\varphi|\).
Then \(P'=P_eP\), where \(P_e\) projects onto \(\R e\).
A homogeneous Euclidean Killing field is linear and
skew. Hence some fixed alternating \(\beta:V\times V\to\mathfrak{so}(W)\)
satisfies \(R(u,v)=P^{-1}\beta(u,v)z\). The cyclic identity reads
\[
 D:=\sum_{\rm cyc}\beta(u,v)Pw
    =\sum_{\rm cyc}A(Pw)\beta(u,v)z .
\]
On the arc \(D\) is parallel to \(e\), while
\(D'=\sum\beta(u,v)P_ePw\perp e\). Thus \(|D|\) is constant and is zero
by passage to a critical cluster point. The resulting algebraic Bianchi
identity makes the relative curvature operator
\(L(u\wedge v)=\beta(P^{-1}u,P^{-1}v)\) self-adjoint on \(\Lambda^2 W\)
under the usual identification with \(\mathfrak{so}(W)\). If \(\Pi\) projects
onto \(e\wedge W\), differentiation gives
\begin{equation}\label{eq:proj}
                    L'=-L\Pi,\qquad [L,\Pi]=0 .
\end{equation}

The image \(I=\im L\) is fixed by the ODE \eqref{eq:proj}.
On an interval where the number of distinct eigenvalues of \(L\) is
constant, choose a contour \(\gamma\) enclosing one eigenvalue. Since
\([L,L']=0\), its spectral projection satisfies
\[
 \frac{\dd}{\dd t}\,\frac{1}{2\pi\mathrm i}
       \int_\gamma(z-L)^{-1}\,\dd z
 =\frac{1}{2\pi\mathrm i}\int_\gamma L'(z-L)^{-2}\,\dd z=0 .
\]
On a nonzero eigenblock, \(L=\lambda\id\) gives
\(\Pi=-(\lambda'/\lambda)\id\). This projection is constant since its
scalar value is zero or one. Such intervals form a dense open set, since every interval has a subinterval where the maximum number of distinct
eigenvalues persists. Since \(\Pi\in C^1\), it follows that
\((\Pi|_I)'=0\) everywhere.
Choose two nonparallel axes along the arc (a nonconstant spherical arc
cannot lie in a straight line). Let their span be \(W_1\) and
\(W_2=W_1^\perp\). The fixed image and kernel of \(\Pi|_I\) lie respectively
in \(\Lambda^2W_1\) and \(\Lambda^2W_2\). Thus \(L(0)(W_1\wedge W_2)=0\).
Setting \(V_i=P(0)^{-1}W_i\) gives \(R(V_1,V_2)=0\) identically.
For labels in \(V_1\) the cyclic identity gives \(D_w R=0\) for \(w\in V_2\).
The induced one-homogeneous function on \(V_1\) extends differentiably
over its origin by evaluating it at \(v+w_*\) with \(0\ne w_*\in V_2\).
It equals its derivative at zero. The same reasoning applies to \(V_2\).
Continuity gives the values on the exceptional axes. This proves linearity
in the original coordinates.

If \(e_1,\ldots,e_n\) is a fixed basis, linearity on the dense fibres says
\[
                 R^a{}_{ij}(x,y)=\sum_p y^p R^a{}_{ij}(x,e_p).
\]
Both sides are continuous in \(x\). This proves the identity throughout
the chart without any uniform angular norm on the dense fibres.
\end{proof}

\subsection{The dimension of the space of curvature fields}
A small space of curvature fields puts a restriction on Fourier
support. The next two lemmas explain why the bound \(q_x\le n-2\)
is enough when the coefficients have one continuous fibre derivative.

\begin{lemma}\label{vthree:planes}
Let \(V\) be a real vector space of dimension at least two, and suppose
that \(f\in C^1(V\setminus0)\) is positively one-homogeneous. If the
Fourier transform of its locally integrable extension is supported in
a finite union of linear hyperplanes, then \(f\) is linear.
\end{lemma}
\begin{proof}
Each coordinate derivative \(g=\partial_j f\) is bounded, continuous on
the slit space and homogeneous of degree zero. Its locally integrable
extension is the distributional derivative of \(f\), by integration by
parts outside a shrinking ball using \(f=O(|y|)\). Thus \(\widehat g\)
is supported in the same union of hyperplanes, say
\(\ell_i(\xi)=\xi(v_i)=0\), \(1\le i\le k\). Put \(P=\prod_i\ell_i\).
The tempered distribution \(\widehat g\) has finite order \(m\). We
claim \(P^{m+1}\widehat g=0\). In pairing with a compactly supported
test function, multiply \(P^{m+1}\) times that test function by a cutoff
equal to one near the union and supported where some
\(|\ell_i|\le2\epsilon\). One can use
\(1-\prod_i(1-\theta(\ell_i/\epsilon))\) with a fixed smooth cutoff
\(\theta\) equal to one near zero. On that support the derivatives of
order \(l\le m\) of \(P^{m+1}\) are \(O(\epsilon^{m+1-l})\) on each
compact set. The derivatives of order \(j\) of the cutoff are
\(O(\epsilon^{-j})\), so the full test tends to zero in \(C^m\).

Set \(N=m+1\). On taking inverse transforms we obtain
\(\partial_{v_1}^N\cdots\partial_{v_k}^N g=0\). Let \(h\) be the
result of applying the first \(k-1\) factors to \(g\). The pairing of
\(h(\cdot+t v_k)\) with any test function is a polynomial of degree
less than \(N\) in \(t\). Since \(g(y+t v_k)=g(v_k+y/t)\) for \(t>0\),
these translates of \(g\) converge locally uniformly to the constant
\(g(v_k)\). The translates of \(h\) therefore converge in distributions
to zero if \(k>1\). Each polynomial is identically zero, and \(h=0\).
Removing factors in this way leaves \(\partial_{v_1}^N g=0\). The
same polynomial argument now gives \(g=g(v_1)\). All first derivatives
of \(f\) are constant, and homogeneity gives the assertion.
\end{proof}

\begin{lemma}\label{vthree:span}
If \(W\subset\Lambda^2V^*\) has dimension \(q\ge1\), its real
characteristic cone lies in a finite union of linear subspaces of
dimension at most \(q+1\).
\end{lemma}
\begin{proof}
At \(\xi\ne0\) the equation \(\xi\wedge\omega=0\) for
\(0\ne\omega\in W\) means that \(\omega=\xi\wedge\eta\). Thus each
such \(\xi\) belongs to the two-plane of a decomposable member of \(W\).
In \(\mathbb P(W_{\mathbb C})\) the locus
\(\omega\wedge\omega=0\) has finitely many irreducible components.
Fix a component \(Z\), let \(K=\mathbb C(Z)\), and normalize a
nonvanishing Pl\"ucker coordinate to one on an affine chart. The
generic form is \(a\wedge b\), with \(a,b\in V_{\mathbb C}^*\otimes K\).
For instance, when \(p_{12}=1\) the Pl\"ucker relations give
\(a_i=p_{i2},\, b_i=p_{1i}\).

Let \(H\subset K^2\) be the image of the \(\mathbb C\)-linear map
\(v\mapsto(a(v),b(v))\) from \(V_{\mathbb C}\), and write \(d=\dim_{\mathbb C}H\).
The annihilator of its kernel in \(V_{\mathbb C}^*\) is a fixed
\(d\)-plane. For every vector in the kernel, contraction with the
generic two-form vanishes. This polynomial identity extends across
\(Z\), so the fixed \(d\)-plane contains every two-plane represented in
\(Z\).

The determinants of two vectors from \(H\) span a complex vector space
of dimension at most \(q\). Indeed, writing the generic form in a fixed
complex basis of \(W_{\mathbb C}\) expresses each evaluation as a
complex linear combination of its \(q\) coefficient functions in \(K\). For the lower bound fix \(0\ne h\in H\) and put
\[
 A=\{c\in K:ch\in H\},\qquad D=\{\det(h,h'):h'\in H\}.
\]
Both spaces are nonzero since \(H\) spans \(K^2\) over \(K\), and
\(\dim_{\mathbb C} A+\dim_{\mathbb C}D=d\). All products from \(A D\)
are determinants. Choose a smooth point of \(Z\) where bases of \(A,D\)
are regular. Taylor expansion there is injective on each space. Order
the monomials in local coordinates by degree and then lexicographically.
Elimination gives bases \(a_1,\ldots,a_s\) and \(b_1,\ldots,b_t\)
with strictly increasing leading monomials in each list. Hence
\[
             a_1b_1,\ldots,a_sb_1,\ a_sb_2,\ldots,a_sb_t
\]
have distinct leading monomials and are linearly independent. For a
point component \(K=\C\) the same bound is immediate. The dimension of
the space of determinants is therefore at least \(s+t-1=d-1\) and at
most \(q\). Intersecting the finitely many complex \(d\)-planes with
\(V^*\) gives real spaces of dimension at most \(d\le q+1\).
\end{proof}

\begin{proposition}\label{vthree:rank}
Let \(n\ge4\) and \(E\in\rc^{2,4}\) be Landsberg. The curvature
fields on a fibre are linear if the characteristic cone of
\(\Ann(\ker\mathcal R_x)\) lies in finitely many proper linear
subspaces. In particular, \(q_x\le n-2\) suffices.
\end{proposition}
\begin{proof}
Put \(W=\Ann(\ker\mathcal R_x)\). The curvature forms \(u^a\) are
closed with values in \(W\), and their coefficients are \(C^2\) and
one-homogeneous by Lemma~\ref{lem:killing}. By
\eqref{eq:curvature-support} the Fourier supports lie in the prescribed
union together with the origin. Lemma~\ref{vthree:planes} gives
linearity. If \(q_x=0\) the fields vanish. Otherwise
Lemma~\ref{vthree:span} bounds the dimensions of the covering spaces by
\(\dim W+1=q_x+1\le n-1\) under the stated rank bound.
\end{proof}

\subsection{The four-dimensional symbol and nontransitive indicatrices}\label{sec:four-nontrans}
In dimension four the curvature fields of Lemma~\ref{lem:killing} already
have sufficient fibre regularity on a nontransitive indicatrix. The
following scalar lemma applies to each affine coefficient of the closed
two-form associated with such a field.

\begin{lemma}\label{lem:four-support}
Let \(u\in C^2(\R^4\setminus\{0\})\) be positively one-homogeneous,
extended across the origin as a locally integrable function. Suppose
\(\operatorname{supp}\widehat u\setminus\{0\}\) lies in a proper real
algebraic cone in \(\R^4\). Then \(u\) is linear.
\end{lemma}
\begin{proof}
Fix a Euclidean structure and put \(h=\Delta u\) on the slit space.
Then \(h\) is continuous and homogeneous of degree \(-1\). Its locally
integrable extension is the distributional Laplacian of \(u\). Indeed,
in two integrations by parts on \(|y|>\varepsilon\), the boundary terms
are \(O(\varepsilon^3)\), since \(u=O(|y|)\) and \(Du=O(1)\). Thus
\(\widehat h=-|\xi|^2\widehat u\) has the same support restriction off
the origin.

First consider a frequency neighbourhood in which the support of
\(\widehat h\) is contained in a smooth conic hypersurface. After rotation
and restriction to a smaller neighbourhood, write the hypersurface as
\(\xi_4=p(\xi')\) on an open cone in \(\R^3\setminus\{0\}\), with \(p\)
smooth and positively one-homogeneous. Such graph coordinates exist since
the radial direction is tangent and a local normal may be chosen as the
fourth axis. For a smooth cutoff \(\psi(\xi')\) compactly supported in
an annular subpatch, let \(A_t=(\psi e^{itp})^\vee\), where \(\vee\)
denotes the inverse Fourier transform in three variables. We claim
\begin{equation}\label{eq:four-cap}
              \|A_t\|_{L^1(\R^3)}\le C_\psi(1+|t|).
\end{equation}
For bounded \(t\) this follows by integration by parts. For \(|t|>1\),
put \(\delta=|t|^{-1/2}\) and use a bounded-overlap partition of the
angular patch on \(S^2\) into \(O(\delta^{-2})\) caps of radius
\(\delta\), with derivatives of order \(k\) bounded by \(C_k\delta^{-k}\).
On a cap with centre \(e\) write \(\xi'=ae+\delta w\), \(w\perp e\).
Here \(a\) stays in a compact subinterval of \((0,\infty)\) and \(w\)
is bounded. Taylor's formula and homogeneity give
\[
 p(ae+\delta w)-Dp(e)(ae+\delta w)
 =\frac{\delta^2}{a}\int_0^1(1-v)
       D^2p(e+v\delta w/a)[w,w]\,\dd v .
\]
After multiplication by \(t\), the right side has uniformly bounded
derivatives of each fixed order in \((a,w)\). The rescaled cap cutoffs
have the same bounds, for instance by constructing them in smooth
angular charts at scale \(\delta\). Removing the linear phase leaves
a multiplier supported in a fixed compact set, with uniformly bounded
derivatives in these variables. Its inverse transform has uniformly
bounded \(L^1\) norm by integration by parts. Translation and the linear
rescaling of frequency coordinates preserve that norm. Summing over
the caps proves \eqref{eq:four-cap}.

Write \(s=\xi_4-p(\xi')\), take \(\eta\in C^\infty_c(\R)\) equal to one
near zero, and for \(j\ge0\), \(L\ge1\), put
\(m_{L,j}=\psi(\xi')s^j\eta(Ls)\), \(\eta_j(v)=v^j\eta(v)\). Transforming
first in \(\xi_4\) yields
\[
 m_{L,j}^{\vee}(y',t)=L^{-j-1}\eta_j^\vee(t/L)A_t(y').
\]
For \(|t|\ge1\), the weight \(|(y',t)|^{-1}\) is at most \(|t|^{-1}\),
which cancels the growth in \eqref{eq:four-cap}. For \(|t|\le1\), \(A_t\)
decays rapidly in \(y'\) uniformly and \(|y'|^{-1}\) is integrable near
zero in three dimensions. Integrating in \(t\) gives
\begin{equation}\label{eq:four-tube}
        \int_{\R^4}|m_{L,j}^\vee(y)|\,|y|^{-1}\,\dd y\le C_j L^{-j}.
\end{equation}

Approximate \(h|_{S^3}\) uniformly by smooth functions and extend them
homogeneously of degree \(-1\) to functions \(h_\nu\). Each
\(\widehat h_\nu\) is smooth away from the origin. Indeed, the part of
\(h_\nu\) cut off near \(y=0\) is integrable with all moments, and
successive integrations by parts in the remaining part give convergent
formulas on compact subsets of \(\xi\ne0\) for every frequency derivative.
For fixed \(\nu\), \(\langle\widehat h_\nu,m_{L,j}\rangle\to0\) as
\(L\to\infty\), since the support has thickness \(O(L^{-1})\) on a
compact set. The uniform error is controlled by \eqref{eq:four-tube},
\[
 |\langle\widehat h-\widehat h_\nu,m_{L,j}\rangle|
 \le C_j L^{-j}\|h-h_\nu\|_{C^0(S^3)} .
\]
Let \(L\to\infty\), then \(\nu\to\infty\). This also proves vanishing
of the limit for \(j=0\). For large \(L\), the multiplier is supported
in the chart and agrees with \(\psi s^j\) near the graph. Its pairing
with \(\widehat h\) is then independent of \(L\), hence zero.

To pass from these tests to all tests, take a smaller graph patch and
let \(N\) be an upper bound for the distribution order on its compact
closure. Expand a compactly supported test in \(s\) to degree \(N\).
Each Taylor coefficient is a smooth test \(\psi(\xi')\) as above.
Multiplying the remainder \(s^{N+1}b(\xi',s)\) by \(\eta(Ls)\) preserves
its pairing with \(\widehat h\). Its derivatives up to order \(N\) are
\(O(L^{-1})\). This proves vanishing on the patch.

Take a finite smooth semialgebraic stratification with the frontier
property of the intersection of the algebraic cone with \(S^3\), and
extend its strata along rays. Each angular stratum has codimension at
least one and is locally contained in a smooth hypersurface on the
sphere. Coning that hypersurface gives a graph of the kind just treated.
Near an interior point of a maximal stratum no other stratum remaining
in the support occurs. Descending in dimension therefore removes the
support away from \(\xi=0\). A distribution supported at a point is a
finite sum of derivatives of the point mass, so \(h\) is a polynomial.
Its degree of homogeneity forces \(h=0\). The distribution \(u\) is
harmonic on all of \(\R^4\), hence smooth at the origin. Euler
homogeneity now gives \(u(y)=Du(0)y\).
\end{proof}

\begin{corollary}\label{cor:four-nontrans}
Let \(E\in\rc^{2,4}\) be a Landsberg energy on a four-manifold.
On any fibre where exterior multiplication by some covector is injective
on \(\mathcal W_x=\Ann(\ker\mathcal R_x)\), all curvature fields are
linear in \(y\). This holds at every \(x\) with nontransitive \(K_x\).
\end{corollary}
\begin{proof}
At a fibre with injective symbol at some covector, its rank-loss set,
with the origin included, is contained in a proper real algebraic cone.
By Lemma~\ref{lem:killing} the closed curvature forms have \(C^2\)
one-homogeneous coefficients. Their Fourier supports lie in this cone
by \eqref{eq:curvature-support}. Lemma~\ref{lem:four-support} gives
linearity. In the nontransitive case the proper-orbit argument in
Proposition~\ref{prop:tests} supplies the covector, and horizontal
transport preserves nontransitivity throughout the component.
\end{proof}

\subsection{Angular derivatives of bounded variation}\label{sec:sobolev}
Take an auxiliary Euclidean unit sphere \(S^m\subset T_xM\), \(m=n-1\),
and write \(e=E(x,\cdot)|_{S^m}\). The class \(\mathrm{BV}_k\) defined in Section~\ref{sec:intro} is
invariant under smooth coordinate changes and multiplication by smooth
functions, by the distributional chain and product rules. Changing the auxiliary inner product composes
\(e\) with a smooth radial diffeomorphism and multiplies it by a smooth
positive factor, by homogeneity.

\begin{proposition}\label{prop:sob}
Let \(m=n-1\ge3\). On a fibre with \(e\in C^4(S^m)\), both tests
of Proposition~\ref{prop:tests} follow from
\begin{equation}\label{eq:w}
                       e\in\mathrm{BV}_{m+2}(S^m).
\end{equation}
\end{proposition}
\begin{proof}
Twice differentiating \(E(y)=|y|^2e(y/|y|)\) in affine fibre coordinates
expresses \(g|_{S^m}\) as a linear differential expression of order two
in \(e\), with smooth angular coefficients. Thus each entry of \(g|_{S^m}\)
is in \(C^2\cap\mathrm{BV}_m\). We first verify the regular-level test
for \(\phi=\log\det g|_{S^m}\).

Mollify the entries in a chart. On a smaller relatively compact chart
the matrices \(g_\varepsilon\) converge uniformly to \(g\), are uniformly
positive definite, and satisfy \(\|D^mg_\varepsilon\|_1\le C\) by the
local variation bound. Derivatives of order at most \(m-1\) have bounded
\(L^1\) norms there. Applying the Sobolev inequalities successively with
cutoffs gives
\[
      \|D^jg_\varepsilon\|_{L^{m/j}}\le C,\qquad 1\le j<m,
\]
on compact subcharts. In a derivative of order \(\ell\ge1\) of
\(\log\det g_\varepsilon\), the positive derivative orders of the factors
\(D^jg_\varepsilon\) add to \(\ell\), and the undifferentiated factors
are bounded by uniform positive definiteness. H\"older's inequality
therefore gives a uniform \(L^{m/\ell}\) bound when \(\ell<m\) and
a uniform \(L^1\) bound when \(\ell=m\). At the lower orders use weak
compactness in \(L^{m/\ell}\). At the top order take a weak star limit
of the derivative measures on each compact subchart. Uniform convergence
of \(\log\det g_\varepsilon\) identifies all these limits as
distributional derivatives of \(\phi\). Hence \(\phi\in C^2\cap
\mathrm{BV}_m(S^m)\).

The Morse--Sard theorem of Bourgain, Korobkov and Kristensen
\cite[Theorem~6.13]{BKK} gives measure zero to the critical values of a
scalar function in \(\mathrm{BV}_m(\mathbb R^m)\). Apply it after
multiplication by cutoffs equal to one on a finite collection of smaller
charts covering \(S^m\). The critical points here are classical, since
\(\phi\) is \(C^2\). If \(\phi\) is nonconstant, its range contains a
nondegenerate interval, which supplies a nonempty regular level.
The radial diffeomorphism \(\omega\mapsto\omega/F(x,\omega)\) carries this
level to a regular level of \(\phi_x\) on \(\Sigma_x\), since \(g\) has
degree zero.

For the nontransitive test put \(s=1+m/2\). We claim that
\begin{equation}\label{eq:interp}
                       g|_{S^m}\in b^s .
\end{equation}
For a localized chart coefficient, the dyadic blocks satisfy
\[
        2^{mj}\|\Delta_jg\|_1=O(1),\qquad
        2^{2j}\|\Delta_jg\|_\infty=o(1).
\]
For the first estimate, express the annular multiplier using
derivatives of order \(m\) and rescaled smooth kernels with uniformly
bounded \(L^1\) norms. Convolve these kernels with the order-\(m\)
derivative measures. For the second estimate use derivatives of order
two. Each kernel has mean zero, so its convolution with a continuous
second derivative tends uniformly to zero. Now \(2s=m+2\) gives
\[
  2^{2sj}\|\Delta_j g\|_2^2
   \le\bigl(2^{mj}\|\Delta_j g\|_1\bigr)
       \bigl(2^{2j}\|\Delta_j g\|_\infty\bigr)\longrightarrow0 ,
\]
which proves \eqref{eq:interp}.

Although the formula for \(R\) contains base derivatives, the transfer
of \eqref{eq:interp} to a curvature field takes place entirely on
\(T_xM\setminus0\). Let \(Z\) be any \(C^2\) Killing field of \(g\)
there, in particular one of the fields of Lemma~\ref{lem:killing}.
In an affine frame the pair \(U=(Z,\nabla^g Z)\), restricted to \(S^m\),
satisfies a first-order linear system \(\dd U=\Theta U\).
In fact \(\nabla^g_X Z=(\nabla^g Z)X\) and the Killing identity expresses
\(\nabla^g_X(\nabla^g Z)\) as curvature applied to \(X,Z\).
The coefficients in \(\Theta\) involve only the connection and curvature
of \(g\), besides smooth chart functions. In the affine frame these are
\[
       C^\sharp=\tfrac12g^{-1}\dd g,\qquad
       R^g(u,v)=-[C^\sharp_u,C^\sharp_v].
\]
The second identity follows from
\(\dd C^\sharp(u,v)=-2[C^\sharp_u,C^\sharp_v]\).
The affine first derivatives of \(g\) on the sphere are angular first
derivatives, since its radial derivative vanishes. Consequently
\(\Theta\in b^{s-1}\cap C^1\). Here we use the Besov estimates for
products, smooth composition and differentiation
\cite[Chapter 2]{BCD}. For \(t>0\) the product and composition
estimates pass to \(b^t\cap C^0\) by smooth approximation in both
norms. Matrix inversion is smooth on the compact range under
consideration.
Starting with \(U\in C^1\subset b^1\), multiply the system at order
\(r=\min(1,s-1)\). It gives \(U\in b^{r+1}\) locally, by the inverse
derivative multipliers on dyadic annuli. Repeat up to \(r=s-1\).
Thus \(Z|_{S^m}\in b^s\). This proves the nontransitive test even at
codimension one, the largest required exponent. The argument uses only
the single-fibre regularity in \eqref{eq:w}.
\end{proof}

\begin{corollary}\label{cor:fixed}
Let \(n\ge4\). On a slit vector space \(V^\circ\) of dimension \(n\), let \(E\in C^4\)
be a positive, strongly convex, two-homogeneous energy and suppose its
angular restriction to an auxiliary sphere belongs to \(\mathrm{BV}_{n+1}\).
Suppose a positively two-homogeneous \(C^3\) map \(G\) satisfies the
single-fibre Landsberg equation \(D_aE\,D_iD_jD_kG^a=0\) and has
nonzero angular quartic. Let
\(Z(u,v)\) be an alternating bilinear family of \(C^2\), one-homogeneous
fields, tangent to the energy levels, Killing for \(g\), with
\[
           D_uZ(v,w)+D_vZ(w,u)+D_wZ(u,v)=0 .
\]
Then every \(Z(u,v)\) is linear in the affine fibre variable.
\end{corollary}
\begin{proof}
The nontransitive proof of Proposition~\ref{prop:tests} uses just the
displayed identity, tangency and the Killing equation. Proposition~\ref{prop:sob}
gives its angular bound for any such field. In the transitive case the
nonzero quartic and Proposition~\ref{prop:rank} give an isotropic point.
Proposition~\ref{lem:normal} gives curvature one. Proposition~\ref{prop:sob}
supplies the regular value used in the round-cone calculation, which again
uses only the stated properties of \(Z\).
\end{proof}

\section{Vanishing of the canonical curvature}\label{sec:flat}

Fix \(n\ge4\) and a Landsberg energy \(E\in\rc^{3,5}\). Recall that
\(\Oset=\{x:B(x,\cdot)\not\equiv0\}\). We first find a point of full
angular rank on every fibre over \(\Oset\). Under the additional
condition \(E\in\rc^{1,n+1}\), which is automatic in dimension four,
we show that the curvature fields are linear and then that they vanish.

By \eqref{eq:spray}, \(N\in C^2\), so \(R\in C^1\). The fibre
Christoffel symbols have two continuous derivatives, and \eqref{eq:gain}
gives \(B=D_y^2N\in C^1\). In particular \(D_y^3N\) is continuous
and \(\Oset\) is open.

Parallel translation along a base path identifies the whole
indicatrices by the argument in Section~\ref{sec:fibres}. We may
therefore treat transitive and nontransitive \(K_x\) one connected
component at a time.

\begin{lemma}\label{lem:flat-full}
Let \(n\ge4\) and let \(E\in\rc^{3,5}\) be Landsberg.
For each \(x\in\Oset\) the angular quartic has full insertion rank
on a nonempty open subset of \(\Sigma_x\). Neither \(E_x\) nor any
\(\ell\circ G_x\), \(0\ne\ell\in T_x^*M\), is quadratic.
\end{lemma}

\begin{proof}
Fix \(x\in\Oset\). If the maximum angular rank is deficient,
choose \(y\in\Sigma_x\) of maximum rank. Then \(C_y=0\) by
Proposition~\ref{prop:rank}. For a base curve of initial velocity \(u\),
translate \(y\) and its angular tangent space along the curve, as in
\cite[Lemmas~3.3--3.4]{open}. The angular curvature in this fixed
space stays equal to \(R_0\). On the other hand \eqref{eq:DC} gives
\[
 C(t)=t\,\B(u,\cdot,\cdot,\cdot)+o(t).
\]
Substitute into \eqref{eq:gauss}, divide by \(t^2\), and let \(t\to0\).
For \(h(\B_{uw}a,b)=\B(u,w,a,b)\) we obtain
\[
                         [\B_{uw},\B_{uz}]=0 .
\]
Polarization makes \([\,\mathcal B_{ij},\mathcal B_{kl}\,]\)
antisymmetric in its first and third labels. It is symmetric in the
first two labels. Applying these symmetries successively to the first
three labels shows that the commutator is zero. In a simultaneous
orthonormal eigenbasis, symmetry of the quartic gives
\(\mathcal B=\sum b_i(e_i^*)^4\) on the complement of its radical,
with each \(b_i\ne0\). The splitting operator of a nonzero radical
vector belongs to the centroid there. Moving that operator between two slots shows that its matrix in
this eigenbasis is real diagonal, contrary to the no-real-eigenvalue
conclusion of Proposition~\ref{prop:rank}. Thus the maximum angular rank
is full, and remains so on an open neighbourhood.

If \(E_x\) is quadratic, \(C=0\) on its whole indicatrix, and the same
variation gives commuting contractions at every point. At a point of the
full-rank set with scalar self-adjoint common commutant
(Lemma~\ref{lem:split} applies to the \(C^1\) quartic), projection onto
a common eigenline gives a contradiction. Finally, if \(\ell(G_x)\)
is quadratic, then \(\ell(B_x)=0\). On the full-rank cone the radical
of \(\mathcal B\) in \(T_xM\) is the radial line. Thus \(g_y^{-1}\ell\)
is proportional to \(y\), so the Legendre map
\(y\mapsto D_yE_x=g_y(y,\cdot)\) takes this open cone into
\(\mathbb R\ell\), although its derivative \(g_y\) is invertible.
\end{proof}

Assume now \(E\in\rc^{1,n+1}\). The restriction
of each \(E_x\) to an auxiliary sphere is \(C^{n+1}\), hence belongs to
\(\mathrm{BV}_{n+1}\). On each \(x\in\Oset\) the quartic is nonzero,
and Lemma~\ref{lem:killing} gives the tangency, Killing and cyclic
identities and the two fibre derivatives required by
Corollary~\ref{cor:fixed}. That corollary gives
\[
                         R_x(u,v)(y)=A_x(u,v)y .
\]
For fixed labels \(u,v\) and a fixed basis \((e_j)\) the columns
\(A_x(u,v)e_j=R_x(u,v)(e_j)\) are \(C^1\) in \(x\).
In the round case the trace potential \(\log\det g_x\) is
\(C^{n-1}\) on the \((n-1)\)-dimensional indicatrix, so its
regular-level test also follows from the classical Sard theorem.

\subsection{Linear norm symmetries and the curvature group}
\begin{lemma}\label{lem:flat-symmetry}
Let \(V\) have dimension at least three. Let \(E\) be a positive
two-homogeneous \(C^4\) energy on \(V\setminus0\) with positive definite
flat Hessian metric. If a nontrivial one-parameter group of linear maps
preserves \(E\), then \(E\) is quadratic.
\end{lemma}

\begin{proof}
Write \(K(y)=Jy\) for
the generator and \(D^h\) for the Levi--Civita connection of the angular
metric. The angular field \(K\) is Killing and preserves the Cartan
cubic \(C\). The endomorphisms \(C_u\), defined by
\(h(C_uv,w)=C(u,v,w)\), commute by flatness. Put \(P(u)=D^h_uK\).
Since \(P\) is skew and \(D^hC\) is fully symmetric, differentiating
\(C_K\) and using \(\mathcal L_K C=0\) gives
\[
 h((D^h_u C_K)v,w)
 =-C(u,Pv,w)-C(u,v,Pw)=h([P,C_u]v,w).
\]
For \(\eta(v)=\operatorname{tr}(C_K C_v)\), the terms containing
\(D^hC\) cancel in \(d\eta\). The remaining terms give
\(d\eta(u,v)=2\operatorname{tr}(P[C_u,C_v])=0\).
The indicatrix is diffeomorphic to a sphere of dimension at least two,
so \(\eta=df\). Its integral in the direction \(K\) is zero by the
divergence theorem, whereas \(df(K)=\operatorname{tr}(C_K^2)\ge0\).
It follows that \(C_K=0\). The radial identity for \(C\) and
homogeneity give \(C_y(Jy,\cdot,\cdot)=0\) on the entire slit space.

Differentiate
\(g_{\exp(tJ)y}(\exp(tJ)u,\exp(tJ)v)=g_y(u,v)\).
The identity just proved leaves \(g_y(Ju,v)+g_y(u,Jv)=0\).
A further derivative in any constant direction, followed by symmetry
in the three slots, gives
\[
 C_y(Ju,v,w)=-C_y(u,Jv,w)=C_y(u,v,Jw)=-C_y(Ju,v,w).
\]
Thus \(D_a g=0\) for any fixed nonzero \(a\in\operatorname{im}J\).
For \(y\notin\mathbb Ra\), zero-homogeneity gives
\(g_y=g_{y+ta}=g_{a+y/t}\to g_a\) as \(t\to+\infty\).
Continuity gives the same equality on the remaining two rays, and
\(2E(y)=g_a(y,y)\). These computations require one derivative of \(C\).
\end{proof}

\begin{lemma}\label{lem:flat-align}
Every base open subset of \(\mathcal O\) on which \(A\) is nonzero contains
a smaller open set with a \(C^1\) frame in which the connected group
generated by its curvature matrices is a fixed compact linear group.
\end{lemma}

\begin{proof}
Choose a nonnegative function \(\eta\in C_c^\infty((0,\infty))\)
positive on an interval. In the tangent chart put
\[
 b_x(v,w)=\int g_{x,y}(v,w)\eta(E(x,y))\,dy .
\]
The supports are locally in a common compact annulus. Thus \(b_x\)
is \(C^3\) in the base, since \(\partial_x^3D_y^2E\) is continuous.
Every linear norm symmetry preserves its unit ball,
has determinant of absolute value one, and therefore preserves \(b_x\).
In \(b\)-orthonormal frames the \(A(u,v)\) are skew. The vertical Bianchi
identity gives the algebraic first Bianchi identity, hence the pair
interchange symmetry of \(b(A(u,v)w,z)\).

Let \(\mathfrak l_x\) be the Lie algebra generated by the curvature
matrices. Their brackets of length at most \(1+\dim\mathfrak{so}(n)\)
span it. Indeed the successive spans stabilize as soon as their
dimensions agree in consecutive orders. Where this finite list has
maximum rank its span is a \(C^1\) Grassmannian-valued map.
Decompose the representation orthogonally into its fixed subspace and
irreducible active summands. Pair interchange first makes the curvature
zero on pairs of labels in different summands, since each curvature
matrix preserves every summand. Bianchi then makes \(A(u,v)\) supported
on a single summand when both labels belong to it. Thus the generated
algebras act independently on the active summands.

On an irreducible summand every central skew matrix \(Z\ne0\) has
\(Z^2=-c^2 I\) for some \(c>0\), by self-adjointness and irreducibility.
The product of two central skew matrices is also self-adjoint and scalar.
The centre therefore has dimension at most one, and its nonzero connected
image is a circle. The semisimple part integrates from a compact simply
connected group. Their product, and hence the full generated group, is
compact.

There are countably many conjugacy classes of compact connected subgroups
of \(O(n)\). Indeed the compact connected groups have countably many
isomorphism types, by the classification of their semisimple factors,
tori and finite central quotients. For each type there are countably
many orthogonal representations of fixed dimension, by complete
reducibility and Peter--Weyl \cite{BTD}. The quotient of the relevant
Grassmannian by \(O(n)\) is metrizable. A countable metric space has no
connected subset with two distinct points, as seen by taking distances
to one point. On a connected smaller chart the algebras thus lie in one
conjugacy orbit. The smooth local sections of the orbit map from \(O(n)\)
give the claimed \(C^1\) frame. In this frame the active summands can be
held fixed.
\end{proof}

\subsection{Elimination of nonzero curvature}\label{vthree:inputs}
We now apply the two preceding lemmas to the curvature family \(A\).
Transitivity of \(K_x\) determines the curvature of the entire
indicatrix. In the nontransitive case we use the orbit comparisons of
\cite[\S\S7--10]{open}. The comparison on a signed section is the
step that uses \(n\) fibre derivatives of the first base derivatives
of \(E\).

\begin{proposition}\label{prop:flat}
Under hypothesis \textup{(i)} or \textup{(ii)} of
Theorem~\ref{th:open}, \(R=0\) on \(\Tz|_{\Oset}\).
\end{proposition}

\begin{proof}
\emph{Transitive indicatrices.}
Fix \(x\in\Oset\). Lemma~\ref{lem:flat-full} gives a point of full
quartic rank. Proposition~\ref{prop:rank} gives isotropy there,
transitivity gives constant curvature on \(\Sigma_x\), and
Proposition~\ref{lem:normal} gives its value one. Thus the Hessian
cone is flat. If \(A_x(u,v)\ne0\), its exponential is a nontrivial
one-parameter group of linear norm symmetries. Lemma~\ref{lem:flat-symmetry}
would make \(E_x\) quadratic, contrary to Lemma~\ref{lem:flat-full}.

Now suppose \(K_x\) is nontransitive and \(A\ne0\) somewhere on
\(\mathcal O\). Take an open set with the frame of
Lemma~\ref{lem:flat-align}. We use the algebraic curvature-system
decomposition of \cite[\S7]{open}. Each active irreducible block is
either sphere-transitive or is a symmetric isotropy representation by
Simons's holonomy theorem \cite{Simons}. This classification concerns the matrices
at one base point.

\emph{A proper active block.}
Suppose \(V=U\oplus Z\), where \(U\) is an active block and \(Z\ne0\).
At a fixed base point take \(u,w\in U\) and \(0\ne v\in Z\), and extend
them as constant labels in the original tangent chart. Set \(W_v=-N_i v^i\).
The horizontal Jacobi identity is
\[
 \sum_{\rm cyc(v,u,w)}
 \bigl((\partial_v A)(u,w)y+[W_v,A(u,w)y]\bigr)=0 .
\]
The two curvature fields with mixed labels vanish at the marked point
on the entire fibre, and all three base derivative terms are linear.
Thus \([W_v,A(u,w)y]\) is linear. Translating this assertion into the
aligned frame adds a linear field to \(W_v\) and takes one derivative
of the frame. Integration over generator flows and then over the compact
group supported on \(U\) shows that \(W_v\) and its Haar average differ
by a linear field.

Along a short base curve with initial velocity \(v\), the evolving
energies and metrics in the aligned frame satisfy
\[
 \partial_t E_t+dE_t(W_t)=0,\qquad
 \partial_t g_t+\mathcal L_{W_t}g_t=0 .
\]
If \(\mathcal K\) is the group supported on \(U\), its normalized
Haar average is
\[
   \overline W_t(y)=\int_{\mathcal K} k W_t(k^{-1}y)\,dk .
\]
Each translated field satisfies both equations, which are affine in
the velocity. Their average therefore gives another comparison flow
\(\Phi_t\). In the original chart \eqref{eq:spray} gives
\(G\in C_y^{n-1}\) and \(N_i\in C_y^{n-2}\) from
\(E_x\in C_y^{n+1}\) and \(\partial_iE\in C_y^n\).
If \(P(t)\) is the aligned frame, the velocity in this frame is
\[
 W_t(y)=-P(t)^{-1}N_{\dot x(t)}(x(t),P(t)y)-P(t)^{-1}\dot P(t)y .
\]
Its fibre derivatives through order \(n-2\) are continuous in
\((t,y)\), as are those of \(\overline W_t\) by compactness of
\(\mathcal K\). The fibre variational equations for
\(\partial_t\Phi_t=\overline W_t\circ\Phi_t\) give
\(\Phi_t,\partial_t\Phi_t\in C_y^{n-2}\).
At the point \((0,z_*)\), \(z_*\ne0\), fixed by the group, \(D\Phi_t\)
induces an invertible intertwiner \(T_t\) of the quotient \(V/Z\).
By irreducibility its positive self-adjoint operator \(T_t^*T_t\)
is scalar. Put
\[
 \lambda_t=\left(\frac{\operatorname{tr}(T_t^*T_t)}{\dim U}\right)^{1/2},
 \qquad Q_t=\lambda_t^{-1}T_t .
\]
Then \(Q_t\) is its orthogonal factor. The variational equation
\(\partial_tD\Phi_t=(D\overline W_t\circ\Phi_t)D\Phi_t\) gives
\(C^1\) dependence of \(Q_t\) on \(t\).
By the signed-ray calculation of \cite[Lemma~8.2]{open}, the corrected flow \(\Psi_t=(Q_t^{-1}\oplus I_Z)\circ\Phi_t\) preserves each signed
section \(\mathbb Re\oplus Z\), \(e\in U\) unit, and preserves the
moment \(s(E_t)_s\) for \(y=se+z\). The orbit argument uses the
differential on the principal leaves and on the nonzero fixed axis.
In a symmetric block the image of a chamber in a section \(S\),
together with the \(Z\)-directions, lies in a leaf \(S'_t\oplus Z\).
Taking the quotient differential at \((0,z_*)\) along that chamber gives
\(S'_t=T_tS=Q_tS\). Thus the target sections vary \(C^1\), and the
orbit map of the compact group on sections has a smooth local section.
At a section vector \(a\) the
orbit Hessian on a restricted-root line has coefficient \(\alpha(a)\alpha(p_U)\).
Equality of the coefficients on the preserved root slots gives
\(a'\odot p'_U=a\odot p_U\) on a section. Continuity from the identity
selects the common ray, as in the cited lemma. In a sphere-transitive
block the same moment is the squared length of an infinitesimal
rotation of the active vector. Here \(p_U\) denotes the active component of the energy gradient for the
auxiliary inner product. At the initial time the correction changes the
velocity only by a linear field.

For the regularity in \cite[Lemma~8.3]{open}, put
\(L_t=\tfrac12\log((E_t)_s/s)\) on each signed section. At the fixed
axis \(E_s(0,z)=0\), by invariance and the absence of fixed vectors in
\(U\), and in a neighborhood of \(z\ne0\)
\[
 \frac{(E_t)_s(s,z)}s=\int_0^1 (E_t)_{ss}(\lambda s,z)\,d\lambda>0 .
\]
Write \(E_t(y)=E(x(t),P(t)y)\). In this \(C^1\) frame the
chain rule gives
\[
 \partial_t E_t=(\partial_{\dot x}E)(x(t),P(t)y)
                       +d_yE(x(t),P(t)y)[\dot P(t)y]\in C_y^n .
\]
The integral gives \(L_t\in C_y^{n-1}\) and
\(\partial_tL_t\in C_y^{n-2}\), including at the fixed axis.
The time-dependent linear correction preserves the fibre order of the
flow and of its time derivative. Hence for
\(\widehat L_t=L_t\circ\Psi_t\) the chain rule gives
\[
 U_t=\partial_t\widehat L_t=(\partial_tL_t)\circ\Psi_t+
 (d_yL_t)\circ\Psi_t\,\partial_t\Psi_t\in C_y^{n-2}.
\]
We compute the squared gradient of \(L_t\) in the angular metric on the
signed section, following \cite[(8.4)]{open}. Suppress \(t\) and write
\(M=sE_s/(2E)\). On either of the two regions \(s\ne0\) take
\(\xi=z/|s|\), \(f(\xi)=F(\operatorname{sgn}(s)e+\xi)\), and
\(q=\log f\). In these coordinates the indicatrix is the radial graph
\((\operatorname{sgn}(s)e+\xi)/f(\xi)\). Its angular metric is
\(h=f^{-1}D^2f=D^2q+dq\otimes dq\). From \(2E=s^2f^2\) we obtain
\[
 M=1-dq(\xi),\qquad dM=-h(\xi,\cdot)-M\,dq,\qquad
 L=q+\tfrac12\log M.
\]
Consequently \(dL=\tfrac12 dq-h(\xi,\cdot)/(2M)\). Subtracting
\(|dM|_h^2/(4M^2)\) from its squared norm gives
\(-dq(\xi)/M=(M-1)/M\). We have proved
\[
 |dL|_h^2=\frac{M-1}{M}+\frac{|dM|_h^2}{4M^2}\qquad(s\ne0).
\]
The corrected comparison preserves \(M\) and the metric of the
signed section. Thus \(|\dd\widehat L_t|^2\) in the initial metric is
independent of \(t\), also on the fixed axis by continuity. With
\(U_t=\partial_t\widehat L_t\), this gives
\[
 \langle\dd U_t,\dd\widehat L_t\rangle=0,\qquad
 \dd\widehat L_t=0\ \Longrightarrow\ \dd U_t=0 .
\]
Indeed at a zero of \(\dd\widehat L_t\) the time-independent norm
vanishes for every \(t\).

The signed indicatrix is compact and connected, of dimension
\(\dim Z\le n-2\), and \(U_t\) is \(C^{n-2}\). If \(U_t\) were
nonconstant, Sard's theorem would give a nonempty regular level.
At an extremum of \(\widehat L_t\) on that level,
\(\dd\widehat L_t\) would be proportional to \(\dd U_t\).
Orthogonality forces \(\dd\widehat L_t=0\), and the second implication
would give \(\dd U_t=0\) on a regular level.

It follows that \(\widehat L_t-L_0\) is spatially constant. Preservation
of \(s(E_t)_s=s^2\exp(2L_t)\) makes the ratio of the output to input
signed coordinate constant on each section. The quotient differential
at a fixed-axis point is scalar after the common orthogonal correction,
so this ratio is independent of \(e\). The \(U\)-component of the
averaged transport, and thus of its initial velocity, is linear. Since
the unaveraged velocity differs by a linear field, \(\ell(N_v)\) is
linear for a nonzero covector \(\ell\) supported on \(U\). Write
\(f=\ell(G_x)\) and \(\lambda=D_v f\). For \(y\notin\mathbb Rv\) and
\(t>0\), integrate along the segment from \(ty\) to \(v+ty\) to obtain
\[
 f(v+ty)=t^2 f(y)+t\lambda(y)+\tfrac12\lambda(v).
\]
Two derivatives at \(t=0\) yield \(2f(y)=D^2f(v)[y,y]\), also on the
remaining line by continuity. This contradicts Lemma~\ref{lem:flat-full}.

\emph{An irreducible action on \(V\).}
A sphere-transitive action makes its invariant energy quadratic.
Otherwise let \(S\) be a section of the symmetric isotropy
representation. Its dimension is the rank. In dimension four the
rank is at most two. Indeed, rank at least three would make the
principal orbits at most one-dimensional. The induced connected
isometry group of a compact orbit of dimension at most one is abelian.
Every bracket in the action algebra would therefore vanish on all
principal orbits, hence on a dense set. The effective group would be a
compact connected abelian group, whose real irreducible representations
have dimension at most two. This contradicts irreducibility on \(V\).
In rank two each
regular group orbit has codimension one in the indicatrix. Its
containing \(K_x\)-orbit has the same dimension, since a full-dimensional
compact orbit would be the entire indicatrix. The group orbit is thus
open and closed in the connected \(K_x\)-orbit. Consequently every
intrinsic angular Killing field is tangent to the regular group orbits
\cite[Lemma~9.1]{open}.

In rank at least three we thus have \(n\ge5\). Projection of a homogeneous angular Killing field
onto \(S\) yields an angular Killing field of the section metric
\cite[Lemma~10.1]{open}. A nonzero projection gives a quadratic section
energy by the reflection argument of \cite[Lemmas~10.2--10.3]{open},
and hence a quadratic energy on \(V\) by orbit saturation. We specify
the geometric regularity in this use of the section dichotomy. The
isotropy representations at a chamber ray are obtained from the values
and first derivatives of Killing fields. The section metric is
\(C_y^{n-1}\), hence at least \(C^4\), and its isometry group and embedded orbits have the needed
differentiability by \cite{MT}. The curvature at this ray is determined
by the Hessian Gauss equation and the reflection symmetries of the
Cartan cubic. The final volume comparison on the section uses the
Legendre change of variables, with Jacobian \(\det D^2(E|_S)\), and the
centred Santal\'o inequality. These arguments use at most the first
derivatives of the section cubic, with no base derivatives. In the
alternative in which all projections vanish, conjugation gives tangency
of every angular Killing field at every regular orbit
\cite[Corollary~10.4]{open}.

For either rank, an orbit-tangent angular Killing field is linear in
the original fibre coordinates. Here one can use the proof of
\cite[Lemma~10.5]{open} also in rank two. In orbit--section coordinates
the mixed Killing equation makes its orbit velocity independent of the
section coordinate \(s\). Its flow therefore preserves each of the
orbit metrics with coefficients
\(f_\alpha(s)=\alpha(s)\alpha(p_s)\), where \(p_s\) is the gradient of
the section energy for the auxiliary Euclidean form. For distinct
root lines, positive local proportionality would give
\(dE_s(Ds)=0\), with \(D\) a difference of positive rank-one forms on
the two root directions. On their plane \(D\) has negative determinant.
Differentiating in the direction \(Ds\) and applying Cayley--Hamilton
gives
\[
 0=g_s(Ds,Ds)-\det(D|_{\rm plane})\,dE_s(Ps),
\]
where \(P\) is the projection onto that plane. At a regular chamber
point \(dE_s(Ps)>0\) by strict convexity and the two root reflections
\cite[Lemma~10.5]{open}. The root slots are consequently separated
by the relative orbit metrics at finitely many nearby section points.
Their common eigenspaces and metric on each slot are preserved by the
flow, which therefore preserves the Euclidean orbit metric with
coefficients \(\alpha(s)^2\). It fixes the section direction and
preserves its orthogonal complement, hence is Euclidean Killing on
the regular set. By density it is Euclidean Killing on the slit space.
The Euclidean Killing equation gives zero second derivatives, and
homogeneity removes its translation part. This argument differentiates
\(dE|_S\) once and the Killing field twice.

Finally take any fixed base label \(u\) in the aligned frame. Haar
averaging its horizontal velocity over the group preserves the
evolution equations for \(g\) and \(E\). The difference is an
energy-tangent Hessian Killing field, hence linear by the preceding
paragraph. The change of frame also adds a linear field. Twice
differentiating the resulting fixed-label equivariance gives
\[
 B_{ky}(u,kv,kw)=kB_y(u,v,w)
\]
for every group element \(k\), as in \cite[Proposition~10.6]{open}.
Set \(u=ky\). The left side vanishes by homogeneity of \(G\), and the
span of the orbit of \(y\ne0\) is \(V\) by irreducibility. Thus
\(B_x=0\), again contradicting \(x\in\mathcal O\). This excludes every
open set on which \(A\ne0\) and proves the proposition.
\end{proof}

In the orbit comparisons of \cite[\S\S7--10]{open}, the base
derivatives enter through \(d_xA\) in the Jacobi identity and through
one derivative of the moving frame, \(E_t\), and \(g_t\) along a curve.
The signed-section argument uses up to \(n-2\) fibre derivatives of
\(\partial_t(L_t\circ\Psi_t)\). For an irreducible action the orbit
and reflection arguments take place on a fixed fibre, and the final
equivariance identity uses \(D_y^2N\). Thus the base regularity from
\(\rc^{3,5}\), together with \(E_x\in C_y^{n+1}\) and
\(\partial_i E\in C_y^n\) with jointly continuous fibre derivatives,
suffices throughout the comparison.

\section{The horizontal product and its angular metric}\label{sec:product}
Assume \(n\ge4\), \(E\in\rc^{3,5}\), and \(R=0\) on
\(\Tz|_{\Oset}\). In Theorem~\ref{th:open} this follows from
Proposition~\ref{prop:flat} in cases \textup{(i),(ii)} and is the
hypothesis in case \textup{(iii)}. Fix \(x_0\in\Oset\).
Lemma~\ref{lem:flat-full} gives a nonempty open set of full angular rank
on \(\Sigma_{x_0}\). Since the horizontal fields commute, we can study
its continuation on this one indicatrix.

\begin{proposition}\label{prop:product}
Near \(x_0\), horizontal translation identifies the unit indicatrices
isometrically with \(D\times(\Sigma_{x_0},h)\), where \(D\subset\Oset\)
is a coordinate box. Let \(Y(x,z)\) be the map on the cones,
\(Y(x_0,z)=z\), and pull back \(C,\B\) by this map. For \(T=\nh C\)
the regularities in the product coordinates are
\begin{equation}\label{eq:bzero}
 Y\in C^3,\qquad D_zY,\,C\in C^2,\qquad \B,\,T\in C^1.
\end{equation}
Each connected component of the full angular insertion rank set of
\(\B\) has constant angular sectional curvature.
\end{proposition}
\begin{proof}
Compose the coordinate flows of the \(\delta_i\) starting at
\(\Sigma_{x_0}\). Compactness gives a common time of existence.
Conservation of \(E\) keeps the flows on the unit levels. Positive
homogeneity extends them along each ray, and reversing the flows gives
the inverse. Commutation gives
\begin{equation}\label{eq:productPDE}
            \partial_iY^a(x,z)=-N_i^a(x,Y(x,z)).
\end{equation}
Writing \(Y_x(z)=Y(x,z)\), conservation and horizontal metricity
\eqref{eq:metric} give
\[
             E_x\circ Y_x=E_{x_0},\qquad Y_x^*g_x=g_{x_0}.
\]
Restriction to the unit levels gives the claimed isometry.

At order five, differentiate the coordinate flow in its initial
fibre variable three times. Its third variation solves a linear
equation with coefficients involving \(D_yN,D_y^2N,D_y^3N\), all
jointly continuous. Derivatives of \(Y\) of order at most three
containing a base derivative follow by differentiating
\eqref{eq:productPDE} at most twice, since \(N\in C^2\).
This gives \(Y\in C^3\) and \(P=D_zY\in C^2\). Differentiation
of the inverse identity gives the same orders for the inverse map.

To pull back a covariant tensor in the affine fibre coordinates,
compose its coefficients with \(Y\) and apply \(P\) in each slot.
For \(C=\tfrac12D_y^3E\) and \(\mathcal B=gD_y^3G\) this gives the
asserted orders. The metric on the initial indicatrix is \(C^3\).
Taking one angular covariant
derivative of \(C\) therefore gives the stated order of \(T\).
Differentiating \eqref{eq:productPDE} also gives
\(\partial_iP=-(D_yN_i)(x,Y)P\). Thus a horizontal covariant
derivative in a fixed base direction becomes ordinary differentiation
at fixed \(z\) of the pulled-back components. For a direction in a
varying angular frame its components must also be differentiated.

Let \(U=D_yC\) be the affine fibre derivative and
\(X,Y_1,Y_2,Y_3\) angular vectors at a point of the indicatrix.
The cone connection on the slit vector space is \(D+C^\sharp\). Its radial component upon restriction does
not contribute because \(C(y,\cdot,\cdot)=0\). Hence
\[
 T(X,Y_1,Y_2,Y_3)
 = U(X,Y_1,Y_2,Y_3)
   -\sum_{j=1}^{3} C(Y_1,\ldots,C_XY_j,\ldots,Y_3).
\]

At each full-rank point, Proposition~\ref{prop:rank} gives pointwise
isotropy. On a connected angular patch, Schur's lemma gives constant
curvature since \(m=n-1\ge3\). The metric \(h\) is independent of the
base variable. Hence the curvature is locally constant on the full-rank
set in the product, and constant on each connected component.
\end{proof}

Write \(H_X\) for horizontal differentiation in the base direction
represented by \(D_zY(X)\), and \(V_X\) for angular differentiation on
\(\Sigma\) at fixed base point. The radial base direction is
\(y=Y(x,z)\).

A separated spectral
projection is a smooth function of the multiplication operator
defined by \(C\), so the pure axes and primitive lines admit local
frames of class \(C^2\) by \eqref{eq:bzero}. Ratios of quartic
components with nonzero denominators are \(C^1\). The additional
derivatives of certain ratios will follow
from the angular and horizontal equations they satisfy. We treat the
components of curvature one in Section~\ref{sec:unit} and those of
nonunit curvature in Sections~\ref{sec:algebra} and~\ref{sec:endpoint}.

\section{Continuation at unit angular curvature}\label{sec:unit}

In the horizontal product \(D\times\Sigma\) of Proposition~\ref{prop:product},
let \(U\) be a connected component where the lowered Berwald quartic
\(\mathcal B\) has full angular insertion rank \(m=n-1\). Suppose that
the base-independent angular metric \(h\) has sectional curvature one
on \(U\). Along a geodesic in one indicatrix we shall use a height
function to control its gradient and a parallel cone tensor to bound
the reciprocals of the Cartan coefficients. We derive these quantities
from the local axis equations of
\cite[Proposition~6.4, Lemmas~6.5--6.7]{open}, with two derivatives
of the Cartan cubic \(C\) and one of each quartic.

Write \(T=\nabla^h C\) and \(h(C_XY,Z)=C(X,Y,Z)\). The Gauss equation \eqref{eq:gauss} gives \([C_X,C_Y]=0\) on \(U\). Simultaneous diagonalization and cubic symmetry give
\[
 C=\sum_{i=1}^s c_i(e_i^\flat)^{\otimes3},\qquad c_i\ne0,
\]
where \(s=\rank C\) is its insertion rank. On a constant-rank patch
choose one insertion with distinct nonzero eigenvalues on the active
lines. Its spectral projectors give local unit axes \(e_i\) of the same
regularity as \(C\). Write \(H_i\) for horizontal differentiation in
the base direction \(D_zY(e_i)\), and \(V_i\) for angular
differentiation along \(e_i\). In either direction the coefficients of
a moving frame must also be differentiated.

We show that \(C\) has rank \(m\) somewhere on \(U\). If its maximum
rank were zero, \eqref{eq:DC} would give \(\B=0\) on \(U\). Suppose
its maximum is \(0<s<m\). On the open set where this rank is attained,
choose a point where the contractions of \(\B\) act irreducibly
(Lemma~\ref{lem:split}). Write \(K=\ker C\),
\(a_i=1/c_i\), \(\zeta_i(w)=\B(w,e_i,e_i,e_i)/c_i\) for \(w\in K\),
and \(\alpha_{ij}=-\B(e_i,e_i,e_j,e_j)\) for \(i\ne j\).
Entries of \(\B\) with two null vectors or three distinct axes vanish,
as do those with one null vector and two distinct axes
\cite[Lemma~6.3]{open}. For \(X=\sum_i x_i e_i+w\), \(w,w'\in K\),
the same lemma gives
\[
 \B(X,e_i,e_i,w')=x_i c_i\zeta_i(w'),\qquad
 \B(X,e_i,e_i,e_j)=\alpha_{ij}a_j(c_i x_i-c_j x_j).
\]
The \(\zeta_i\) span \(K^*\), since their common kernel is in
\(\ker\B\). Each component of the graph with edges
\(\alpha_{ij}\ne0\) contains an index with \(\zeta_i\ne0\), since
otherwise its axes span a proper invariant subspace by the same
mixed-entry identities. From each index with \(\zeta_i=0\) choose a
path ending at the first index with nonzero covector.

Select a basis of \(K^*\) from the \(\zeta_i\) and a unit \(v\in K\)
annihilated by all but one of them. Follow the unit angular geodesic
with initial velocity \(v\) in this fibre. While the Cartan rank is
\(s\) in \(U\), symmetry of \(\nabla^h C\) makes \(K\) totally
geodesic, and the axes are parallel along the geodesic. In a parallel
frame, writing \(v\) also for its velocity, the transport equations
\cite[(6.5)--(6.7)]{open} give
\[
 a_i''+a_i=0,\qquad (a_i\zeta_i(v))'=0,\qquad
 (a_j\alpha_{ij})'=0\quad\text{if \(\zeta_i=0\) initially}.
\]
When \(\zeta_i(v)=0\) initially, the same equations give
\(\zeta_i'=0\). Thus before the first positive zero \(t_*\) of the
sinusoidal solutions for the \(a_i\), the selected covectors remain
independent, every initially nonzero covector stays nonzero, and the
edges of the chosen paths stay nonzero.

At a putative endpoint \(b<t_*\), the parallel frame has a limit on
the complete indicatrix, and the same nonvanishing assertions hold
there since every \(a_i(b)\ne0\). The mixed entries above pass to
the limit by continuity. For \(X\in\ker\B\) at that endpoint, the
first entry forces \(x_i=0\) whenever \(\zeta_i\ne0\), and the second
propagates these zeros backwards along the chosen paths. Thus \(X=w\),
and \(\B(w,e_i,e_i,e_i)=c_i\zeta_i(w)\) gives \(w=0\).
The quartic therefore still has rank \(m\) at \(b\), placing the
endpoint in the same component \(U\). The \(s\) nonzero coefficients
\(c_i(b)\) and maximality of \(s\) keep the Cartan rank constant
nearby, so the geodesic continues there. It follows that the interval
reaches \(t_*\), where some \(1/a_i\) becomes unbounded. This
contradicts boundedness of \(C\) on the compact indicatrix.

On a full-Cartan-rank patch put \(a_i=c_i^{-1}\), \(u=\sum_i a_i e_i\) and, for \(i\ne j\), put \(\alpha_{ij}=-\mathcal B_{iijj}\), \(\beta_{ij}=-T_{iijj}\), where repeated axis labels here specify components without summation. Set
\begin{equation}\label{eq:unit-coeff}
 \rho_i=a_i^2\mathcal B_{iiii}+\sum_{j\ne i}\alpha_{ij}a_j^2,\qquad
 \theta_i=a_i^2T_{iiii}+\sum_{j\ne i}\beta_{ij}a_j^2 .
\end{equation}
These coefficients are \(C^1\). On a dense open subset the \(\rho_i\)
are distinct, the \(\alpha_{ij}\) are nonzero, and the points
\((\rho_i,\theta_i)\) are not all collinear. The frame equations proving
this assertion involve first derivatives of the quartic components
and at most two derivatives of the axes \cite[Lemma~6.5]{open}.
On this set the algebraic triangle identities give unique
\(\tau_i\) with \(\sum_i\tau_i=0\) and
\begin{equation}\label{eq:unit-tree}
 \alpha_{ij}(\tau_i-\tau_j)=\rho_i-\rho_j,\qquad
 \beta_{ij}(\tau_i-\tau_j)=\theta_i-\theta_j .
\end{equation}
Join \(i,j\) whenever \((\alpha_{ij},\beta_{ij})\ne(0,0)\). At any
point where the graph is connected, choose a spanning tree and solve
for the differences on its edges using the nonzero coefficient there.
The same denominators work on a product neighbourhood. Summing the
differences and imposing \(\sum_i\tau_i=0\) gives \(C^1\) functions
on that neighbourhood. Any two such choices agree on their common
dense regular subset and hence on their overlap.

On the regular subset, differentiating \eqref{eq:unit-tree} once by
the frame equations gives \(D_j(\tau_i-\tau_k)=0\) for pairwise
distinct \(i,j,k\) and \(D=H,V\). The radial horizontal field \(H_0\)
also annihilates all differences. Put
\(b_i=a_iH_i(\tau_i-\tau_j)\), \(\ell_i=a_iV_i(\tau_i-\tau_j)\)
with \(j\ne i\). These definitions are independent of \(j\). Write \(d_{ij}=\tau_i-\tau_j\).
Apply \(V_i\) to the first relation in \eqref{eq:unit-tree} and \(H_i\)
to the second. On subtracting, the terms with index \(j\) cancel
because \(V_i\rho_j=H_i\theta_j\). Since
\(H_i\theta_i-V_i\rho_i=c_i\rho_i\) and
\(H_i\beta_{ij}-V_i\alpha_{ij}=c_i\alpha_{ij}\)
\cite[(6.17)--(6.18), (6.28)]{open}, we get
\[
 \alpha_{ij}V_i d_{ij}-\beta_{ij}H_i d_{ij}
       =c_i(\alpha_{ij}d_{ij}-\rho_i)=-c_i\rho_j .
\]
Multiplication by \(a_i=1/c_i\) gives
\(\alpha_{ij}\ell_i-\beta_{ij}b_i=-\rho_j\). This uses just the first
derivatives of the \(C^1\) functions \(d_{ij}\).
Substitution into \eqref{eq:unit-tree} yields, for all \(j\),
\[
 \rho_j\tau_j=(\tau_i-\ell_i)\rho_j+b_i\theta_j
                         +\rho_i\ell_i-b_i\theta_i .
\]
An affine function is determined by its values at three noncollinear
points. Thus \(b_i=b\), \(\tau_i-\ell_i\) is independent of \(i\),
and \(C_*=\rho_i\ell_i-b\theta_i\) is independent of \(i\). These
first-order identities hold on the entire tree neighbourhood by
continuity. In particular,
\begin{equation}\label{eq:unit-inc}
 \alpha_{ij}(\ell_i-\ell_j)=\rho_i-\rho_j,\qquad
 \alpha_{ij}\ell_i-\beta_{ij}b=-\rho_j .
\end{equation}

The functions \(b,\ell_i\) are so far continuous. To differentiate
them on the whole neighbourhood, fix \(i\ne j\) and choose
\(k\notin\{i,j\}\), possible since \(m\ge3\). For
\(f=\tau_i-\tau_k\) the equality \(D_jf=0\) gives
\(D_j(E_i f)=[D_j,E_i]f\) in distributions, where \(D,E\) are each
\(H\) or \(V\). Indeed the coordinate commutator identity holds for a
\(C^1\) function by local \(C^1\) approximation. For \(p=\alpha\)
when \(D=H\) and \(p=\beta\) when \(D=V\), and similarly \(q\) for
\(E\), the frame equations in \cite[\S6]{open} give
\[
 [D_j,E_i]=q_{ij}a_jD_i-p_{ij}a_iE_j,\qquad
 D_j a_i=-p_{ij}a_i a_j .
\]
Since \(E_jf=0\) too, these equations imply
\[
 D_j(a_iE_if)=a_j\{q_{ij}a_iD_if-p_{ij}a_iE_if\}.
\]
For the four choices of \(D,E\), the right-hand sides reduce by
\eqref{eq:unit-inc} to
\[
 H_j b=0,\quad V_j b=z_j,\quad V_j\ell_i=0,\quad
 H_j\ell_i=-z_j\quad(i\ne j),\qquad z_j=-a_j\rho_j .
\]
Differentiating \(\ell_i-\ell_j=\tau_i-\tau_j\) in its own directions
yields \(V_i\ell_i=c_i\ell_i\) and \(H_i\ell_i=c_i b-z_i\).
The radial brackets \([H_0,H_i]=0,\ [H_0,V_i]=-H_i\) and
\(H_0a_i=0\) give \(H_0b=0,\ H_0\ell_i=-b\).
The frame spans the product tangent space and all these distributional
derivatives are continuous. Hence \(b,\ell_i\) are \(C^1\) on the
tree neighbourhood. In the fixed product \(b\) is independent of the
base point. Its angular gradient \(z_*=\sum_i z_i e_i\) is \(C^1\)
by its formula and is also independent of the base point.

To identify the height function, work first on the dense regular
subset. The rotation equations make \(\nh z_*\) diagonal in the pure
axes. In product coordinates \(\nh z_*\) is independent of \(x\), so a
horizontal derivative of a zero off-diagonal entry acts only on the two
axes. Since \(\alpha_{ij}\ne0\), the two diagonal entries agree.
Writing their common value as \(\chi\), and commuting angular
derivatives in distributions, gives
\[
          \nh_X z_*=\chi X,\qquad \dd_\Sigma\chi=-\dd_\Sigma b .
\]
The second identity uses the unit angular curvature. To fix the
constant in \(\chi+b\), put \(J=h(u,z_*)-C_*\). The frame identities give
\(H_j C_*=a_j\rho_j^2,\ V_j C_*=a_j(\rho_j\theta_j-b),\
H_0 C_*=0\), by differentiating \(C_*=\rho_i\ell_i-b\theta_i\)
with \(i\ne j\). They imply that \(J\) is independent of \(x\)
and \(\operatorname{grad}_h J=(\chi+b)u\)
\cite[Lemma~6.6, (6.24)]{open}. If \(\chi+b\ne0\) anywhere,
it is nonzero on a neighbourhood and, like \(J\), independent of \(x\)
there. Thus \(u\) would be horizontally constant. Differentiating
\(C(u,\cdot,\cdot)=h\) horizontally would put \(u\ne0\) in the
insertion radical of \(\mathcal B\). We have proved on the dense
regular subset, and now by continuity on the tree neighbourhood, that
\begin{equation}\label{eq:unit-height}
 z_*=\operatorname{grad}_h b=-\sum_i a_i\rho_i e_i,\qquad
                         \nabla^h_X z_*=-bX .
\end{equation}

It remains to bound the reciprocals \(a_i\) along a geodesic. Set
\(w'=-\sum_i(\theta_i+\tfrac12)a_i e_i\),
\(K^*=\sum_i\ell_i e_i\otimes e_i+u\otimes u\), and
\(X\odot W=X\otimes W+W\otimes X\). These tensors are \(C^1\).
For \(D^h=\nabla^h-C^\sharp/2\), the axis equations give
\(D^h_XK^*=X\odot w'\) on the regular set
\cite[Lemma~6.6]{open}. Both sides are continuous on the whole
neighbourhood. The equation gives \(K^*\) two continuous angular
derivatives. Commuting them as in \cite[Lemma~6.7]{open} gives
\(D^h_Xw'=dX-K^*h(X,\cdot)\), where \(d\) is \(1/m\) times the trace
of \(X\mapsto D^h_Xw'+K^*h(X,\cdot)\). This defines a continuous
\(d\). Commuting the equation for \(w'\) in distributions gives
\[
 (Xd+2h(X,w'))Y=(Yd+2h(Y,w'))X .
\]
Here \(R^{D^h}=R_0\) and \(D^hh\) is symmetric. Testing independent
frame directions yields \(d_\Sigma d=-2(w')^\flat\), so \(d\) has
continuous angular derivatives. With \(y\) the radial position vector
on the fibre cone we consequently obtain \cite[Lemma~6.7, (6.30)]{open}
\begin{equation}\label{eq:unit-parallel}
 M^*=K^*-w'\odot y+d\,y\otimes y,\qquad
 (\nabla^g-\tfrac12 C^\sharp)_XM^*=0\quad (X\in T\Sigma).
\end{equation}
The connection is defined on the entire slit fibre. The cone tensor
and the height field agree on overlaps under changes of labels and
signs of the axes.

\begin{proposition}\label{prop:unit}
In the product of Proposition~\ref{prop:product}, no nonempty
component of full angular quartic rank has curvature one.
\end{proposition}
\begin{proof}
Suppose \(U\) is such a component. On a full-Cartan-rank patch
choose \((x_0,p_0)\) where the \(\rho_i\) are distinct. Then
\(z_0=z_*(x_0,p_0)\ne0\). Keep \(x_0\) fixed and start a unit-speed
angular geodesic at \(p_0\) with velocity \(v\) not parallel to \(z_0\).
By \eqref{eq:unit-height}, \(b''=-b\). With
\(b_{\rm in}=b(x_0,p_0)\) we obtain
\[
 b(t)=b_{\rm in}\cos t+h(z_0,v)\sin t,\qquad
 |z_*(t)|^2\ge |z_0|^2-h(z_0,v)^2>0
\]
as long as the geodesic stays in the locus just constructed. The inequality follows by conservation of \(b^2+|z_*|^2\).

Fix a length \(A\) and consider a first exit before \(A\).
The two connections in \eqref{eq:unit-parallel} differ by a bounded
tensor on the compact indicatrix. Hence \(|M^*|\le C_A\) by parallel
transport. Its angular projection \(K^*\) has entries
\[
 K^*_{ij}=a_i a_j\quad(i\ne j),\qquad K^*_{ii}=\ell_i+a_i^2 .
\]
Since \(a_i=c_i^{-1}\) and \(C\) is bounded, every \(|a_j|\) is bounded
below. Choosing \(j\ne i\) in the first identity bounds \(|a_i|\) above.
Thus \(|c_i|\) is bounded below, and the second identity bounds
\(|\ell_i|\). These bounds depend only on \(A\) and the initial data.

Pass to a subsequence along which the frames and bounded coefficients
have limits. The limiting pure cubic has full rank. To check the rank
of the quartic itself, take \(X=\sum_i x_i e_i\) in its radical at the
endpoint. The mixed-entry formula \cite[(6.4)]{open} gives
\[
 0=\mathcal B(X,e_i,e_i,e_j)=\alpha_{ij}a_j(c_i x_i-c_j x_j).
\]
Join \(i\) to \(j\) if \(\alpha_{ij}\ne0\). On each connected
component \(I\) of this graph the last equation gives \(c_ix_i=t_I\).
Using \(\B_{iiij}=c_i a_j\alpha_{ij}\) in \eqref{eq:unit-coeff} gives
\[
               0=\B(X,e_i,e_i,e_i)=t_Ic_i\rho_i\qquad(i\in I).
\]
If the graph is connected, \(X\ne0\) forces every \(\rho_i=0\).
If the graph is disconnected, \eqref{eq:unit-inc} makes \(\rho_i=\rho_j\)
across different components, hence for all labels. Again any nonzero
\(t_I\) makes every \(\rho_i=0\). Both alternatives contradict
\(|z_*|>0\).

The endpoint has full quartic rank. The incoming arc together with
this point is connected in the open rank set, so the endpoint belongs
to \(U\). Curvature one holds on a product neighbourhood, where the
separated Cartan axes again define a frame. If the graph of
\(\alpha\)-edges is disconnected, every \(\rho_i\) has the same value
\(\rho\ne0\) by \eqref{eq:unit-height}. Across two components the second
identity of \eqref{eq:unit-inc} gives in the limit
\[
                      \beta_{ij}b=\rho\ne0.
\]
Here \(\ell_i\) is bounded and \(b\) has a finite limit. Thus
\(\beta\)-edges join the distinct components. In either case the pairs
\((\alpha_{ij},\beta_{ij})\) contain a spanning tree at the endpoint.
Equation~\eqref{eq:unit-tree} continues the construction on a
neighbourhood of that point, excluding a first exit.

Take \(A>\operatorname{diam}_h\Sigma\). A minimizing geodesic of
length less than \(A\) joins \(p_0\) to any prescribed point. For either
excluded initial direction, approximate it by allowed directions at the
same length. The uniform lower bound on \(|c_i|\), continuous dependence
of geodesics, and compactness of the frame bundle give full Cartan rank
and curvature one also at the limiting point.

Now maximize \(\varphi=\tfrac12\log\det(g_{ij})|_\Sigma\) in fixed linear
coordinates on \(T_{x_0}M\). Radial nullity and the pure decomposition
at the maximum give
\[
                  0=\dd\varphi=\tr_h C=\sum_i c_i e_i^\flat .
\]
The \(e_i^\flat\) are independent and all \(c_i\ne0\). This excludes \(U\).
\end{proof}

\section{The augmented algebra at nonunit curvature}\label{sec:algebra}

Let \(\Omega\) be a full angular insertion component in the product of
Proposition~\ref{prop:product}, with constant angular sectional curvature
\(\kappa\ne1\). Write \(W=T_z\Sigma\) and \(T=\nabla^h C\).
We use the primitive-line equations of \cite[\S\S13--17]{open}.
The Gauss equation gives the multiplication below. On its semisimple
locus, recovering two derivatives of the spectral parameters from the
two \(C^1\) quartics allows us to construct an angular field \(\zeta\)
with \(\kappa=-|\zeta|_h^2\).

On \(A=\mathbb R e\oplus W\) introduce a unit \(e\), a symmetric pairing, and a commutative multiplication by
\begin{equation}\label{sp:algebra}
 \begin{gathered}
 L=(\kappa-1)^{-1},\qquad \langle e,e\rangle=L,\qquad
 e\perp W,\qquad \langle\,\cdot,\cdot\,\rangle|_W=h,\\
 e*U=U,\qquad X*Y=C_XY+L^{-1}h(X,Y)e,\qquad X,Y\in W .
 \end{gathered}
\end{equation}
Here \(h(C_XY,Z)=C(X,Y,Z)\). The Gauss equation gives
\[
 [C_X,C_Y]Z=-L^{-1}\{h(Y,Z)X-h(X,Z)Y\}.
\]
Inserting this identity in \eqref{sp:algebra} gives
\([L_U,L_V]=0\), where \(L_U V=U*V\). The product is therefore
associative, and cubic symmetry makes each \(L_U\) self-adjoint for
the augmented pairing. The algebra is \emph{semisimple} when it is a
product of copies of \(\R\) and \(\C\).

On a semisimple patch, complexify \(A\) and choose orthonormal generators \(f_i\) of its primitive lines for the complex bilinear pairing. A multiplication separating the characters has simple spectrum and supplies the local projectors. Write \(e=\sum_i a_if_i\), where \(a_i f_i\) are the primitive idempotents, and put
\begin{equation}\label{sp:characters}
 q_i=a_i^2,\qquad E_i=f_i-a_i e/L,\qquad
 \mu_i(X)=\langle X,f_i\rangle/a_i,\qquad
 \sum_i q_i=L,\qquad \sum_i q_i\mu_i|_W=0 .
\end{equation}
All \(a_i\ne0\). Since the \(\mu_i\) form a basis of
\(A^*_{\C}\), their last relation in \eqref{sp:characters} is the only
one on \(W=e^\perp\), up to a scalar. The eigenvalue of \(L_X\) on
the \(i\)th line is \(\mu_i(X)\). Extend \(\B,T\) by zero whenever
one slot is \(e\), and for \(i\ne j\) put
\[
       P_{ij}=(\alpha_{ij},\beta_{ij})
                    =-(\B,T)(f_i,f_i,f_j,f_j).
\]
Their expansion is \cite[Lemma~13.1]{open}
\begin{equation}\label{sp:edges}
 (\mathcal B,T)=-\sum_{i<j}q_iq_j P_{ij}(\mu_i-\mu_j)^{\otimes4}.
\end{equation}
Indeed, differentiating the diagonal augmented cubic gives zero
whenever three primitive labels are distinct. Inserting \(e\)
determines the entries with three or four equal labels. This works for
both derivatives. Writing \(X_j=\langle X,f_j\rangle\), the rotation
coefficients are \(s_{ij}(a_iX_j-a_jX_i)\), where \(s=\alpha\) for
\(D=H\) and \(s=\beta\) for \(D=V\). The operator \(H_X\) uses the
base direction \(D_zY(X)\), and \(V_X\) differentiates along the
angular fibre.

The four frame curvature equations and the rank and incidence tests
in \cite[(13.5)--(13.8), Lemma~14.1]{open} use at most one derivative
of the edge coefficients. On a dense open set all \(\alpha_{ij}\ne0\),
and distinct unordered pairs give distinct edge points. There are
pairwise distinct parameters \(t_i\) and ordinates \(r_i\in\C^2\)
satisfying
\[
 P_{ij}=(r_i-r_j)/(t_i-t_j).
\]
The three edge points of each triangle are collinear. Choose
noncollinear points in one star and set \(t_p=0,\ t_q=1,\ r_p=0\).
Where the chosen minors are nonzero the remaining data are rational
functions of the edge entries, hence \(C^1\) by \eqref{eq:bzero}.
The radial equation \(H_\circ P_{ij}=(0,-\alpha_{ij})\) shears the
ordinate plane. The sheared ordinates represent the new edges with the
same normalized times. Uniqueness therefore gives \(H_\circ t_i=0\).
Writing \(D_i=D_{E_i}\), differentiation of the triangle relations gives
\begin{equation}\label{alg:own}
 D_i t_j=A_i^D t_j+B_i^D
   -\frac{\delta_{ij}}{a_i}(G_Dt_i+K_D),\qquad
 (G_D,K_D)=\sum_i a_i(A_i^D,B_i^D).
\end{equation}
For \(j\ne i\), two of these equations determine \(A_i^D,B_i^D\)
continuously from the first derivatives of the times.

\begin{lemma}[Recovery from two differential identities]\label{lem:two-differentials}
On a local product let \(A_j,B_j,D_j\) be \(C^1\) one-forms
(\(j=3,4\)). Suppose \(A_3,A_4\) are independent horizontal forms and
\(B_3,B_4\) independent vertical forms at every point. If \(t_j\in C^1\)
and \(\lambda,\eta\in C^0\) satisfy
\[
                \dd t_j=\lambda A_j+\eta B_j+D_j,\qquad j=3,4,
\]
then \(\lambda,\eta\in C^1\) and \(t_3,t_4\in C^2\). The same assertion
holds over \(\C\) with complex linear independence.
\end{lemma}
\begin{proof}
Take the exterior derivative in distributions. For each label,
\[
 \dd\lambda\wedge A_j+\dd\eta\wedge B_j
       =-\lambda\,\dd A_j-\eta\,\dd B_j-\dd D_j .
\]
The right side is continuous. At a fixed point consider the linear map
\[
          (a,b)\longmapsto
              (a\wedge A_j+b\wedge B_j)_{j=3,4}.
\]
For a pair in its kernel, the purely horizontal and vertical parts give
\(a_H\wedge A_j=b_V\wedge B_j=0\). Independence implies
\(a_H=b_V=0\). The mixed parts give
\[
 A_3\otimes a_V=b_H\otimes B_3,\qquad
 A_4\otimes a_V=b_H\otimes B_4 .
\]
If \(a_V\ne0\), the two equations put the nonzero covector \(b_H\) in
both of the lines spanned by \(A_3,A_4\). Hence \(a_V=0\), and then
\(b_H=0\).

The matrix of the coefficient map has a nonzero minor of full column
rank. On a smaller neighbourhood this minor gives a \(C^1\) left
inverse. To apply it to a weak derivative of a continuous function
\(u\), use, for \(f\in C^1\) and a compactly supported \(C^1\) test
function \(\psi\), the formula
\[
       \langle f\,\partial_i u,\psi\rangle
        =-\int u\,\partial_i(f\psi).
\]
Multiplying once more by \(g\in C^1\) replaces \(f\) by \(gf\), so
the matrix identity still holds on these distributions. Thus all
weak first derivatives of \(\lambda,\eta\) have continuous
representatives. Local mollification, followed by integration along
coordinate segments, gives \(\lambda,\eta\in C^1\). Substitution
in the two original equations gives \(t_3,t_4\in C^2\).
\end{proof}

\begin{lemma}\label{alg:pinned}
On a semisimple full-insertion product patch let the primitive frames be
\(C^2\). Suppose the pairwise distinct functions \(t_i\) are \(C^1\),
with \(t_p=0,t_q=1\) for fixed labels, \(H_\circ t_i=0\), and satisfy
\eqref{alg:own} with continuous coefficients. Then \(G_H=0\),
\(G_V\) is locally constant, \(K_H,K_V\) are \(C^1\), and every \(t_i\)
is \(C^2\).
\end{lemma}

\begin{proof}
Write \(D=H\) or \(V\), and suppress this superscript on \(A_i,B_i,G,K\).
For \(i\ne k\) the bracket and rotation identities of
\cite[(13.4), (13.7)--(13.8)]{open} give
\[
 [D_k,D_i]=s_{ik}(a_kD_i-a_iD_k),\qquad D_ka_i=-s_{ik}a_ia_k.
\]
These equalities act on \(C^1\) functions in distributions. All products
of a weak derivative with a coefficient used below have the form
\(f\,\partial_j u\) with \(f\in C^1\) and \(u\) continuous. In a coordinate
chart their action on a compactly supported \(C^1\) test function \(\psi\)
is \(-\int u\,\partial_j(f\psi)\). Thus the product rule and multiplication
by a \(C^1\) matrix are valid throughout.

Apply the bracket to \(t_j\) for two distinct \(j\notin\{i,k\}\).
Substitution of \eqref{alg:own} gives \(U t_j+V_0=0\), where
\[
 \begin{aligned}
 U&=D_kA_i-D_iA_k-s_{ik}(a_kA_i-a_iA_k),\\
 V_0&=D_kB_i-D_iB_k+A_iB_k-A_kB_i-s_{ik}(a_kB_i-a_iB_k).
 \end{aligned}
\]
The difference of the two times has a \(C^1\) reciprocal, so \(U=V_0=0\).
On \(t_i\) the additional diagonal term is \(b_i=(Gt_i+K)/a_i\).
The same bracket now gives \(D_kb_i=(A_k+s_{ik}a_k)b_i\).
Expansion yields \(t_iD_kG+D_kK=A_kK-GB_k\) for every \(i\ne k\).
Comparing two such \(i\) proves
\[
 D_kG=0,\qquad D_kK=A_kK-GB_k .
\]
Apply \([H_\circ,V_i]=-H_i\) and \([H_\circ,H_i]=0\) to two times
\(t_j\), \(j\ne i\). Since \(H_\circ t_j=H_\circ a_i=0\), comparison
of the affine coefficients and summation with weights \(a_i\) give
\[
 H_\circ G_V=-G_H,\quad H_\circ K_V=-K_H,\qquad
 H_\circ G_H=H_\circ K_H=0 .
\]

On a product box write \(G_V=\gamma(x)\) and \(G_H=c(z)\).
Indeed the \(V_i\) span the angular directions, and the \(H_i,H_\circ\)
span the base directions. For complex primitive lines the corresponding
spans are the complexifications of these spaces. The radial equation is
\[
                 d_x\gamma\big(Y(x,z)\big)=-c(z).
\]
Testing in \(x\) gives a continuous function of \(z\) on each side,
so this distributional identity holds for each fixed \(z\).
Choose \(n\) fixed angular points \(z_j\) for which the vectors
\(Y(x_0,z_j)\) are independent. The left coefficient matrix stays
invertible for nearby \(x\), and the right sides \(-c(z_j)\) are constants.
It follows that \(d_x\gamma\) is \(C^1\). Differentiating at fixed \(z\)
and using \(\partial_vY=-N_v\) gives
\(d_x^2\gamma(v,y)=d_x\gamma(N_v)\). Homogeneity extends this identity
to an open cone. Two derivatives in affine fibre coordinates give
\(d_x\gamma(D_y^2N_v)=0\). By symmetry and full angular insertion of
\(\mathcal B\), \(g_y^{-1}d_x\gamma\) is radial throughout that cone.
A nonzero fixed covector would then confine the Legendre image of the
cone to a line, although the Legendre derivative \(g_y\) is invertible.
Applying this argument to the real and imaginary parts gives
\(d_x\gamma=0\) and \(G_H=0\).

For \(j\notin\{p,q\}\) define
\[
 \omega_j=(1-t_j)\mu_p+t_j\mu_q-\mu_j,\qquad
 \eta_j=t_j(\mu_q-\mu_j).
\]
Use \(D_zY\) to transport \(\omega_j\) to the actual angular hyperplane
and extend by zero on \(Y\). Denote the resulting base covector by
\(\widehat\omega_j\). In \eqref{alg:own} use the two constant times
to eliminate \(A_i^D,B_i^D\). Since
\(\mu_b(E_i)=\delta_{ib}/a_b-a_i/L\), evaluation on the \(E_i\) gives
\begin{equation}\label{alg:pinned-differentials}
 d_x t_j=K_H\widehat\omega_j,\qquad
 d_z t_j=K_V\omega_j+\gamma\eta_j .
\end{equation}
Relabel so that \(p=1,\ q=2\). There are at least two remaining
labels, say \(3,4\), since \(n\ge4\). The covectors
\((\mu_i-\mu_1)_{i\ne1}\) form a coframe by \eqref{sp:characters}.
In this coframe
\[
          \omega_j=t_j(\mu_2-\mu_1)-(\mu_j-\mu_1),\qquad j=3,4 .
\]
Each has coefficient \(-1\) at its own label and zero at the other.
Hence \(\omega_3,\omega_4\) are independent, as are their horizontal
lifts. Extend \(\omega_j,\eta_j\) by zero on horizontal vectors.
Equation~\eqref{alg:pinned-differentials} is the hypothesis of
Lemma~\ref{lem:two-differentials} with
\[
 (A_j,B_j,D_j)=(\widehat\omega_j,\omega_j,\gamma\eta_j),
          \qquad (\lambda,\eta)=(K_H,K_V).
\]
Here \(\gamma\) is constant by the preceding argument. All three forms
are \(C^1\), so both scales are \(C^1\). Equation~\eqref{alg:pinned-differentials}
now gives \(t_j\in C^2\) for every remaining label.
\end{proof}

\begin{proposition}\label{prop:nonunit}
Let \(\Omega\) be a connected component of full angular quartic rank
and constant curvature \(\kappa\ne1\). It contains a semisimple point.
On a dense open subset of its semisimple locus there are a real angular
field \(\zeta\) and a real self-adjoint multiplication operator \(M\)
with simple complex spectrum satisfying \eqref{sp:incidence}--\eqref{sp:height}.
There \(\kappa=-|\zeta|_h^2<0\).
\end{proposition}

\begin{componentlemma}[Existence of a semisimple point]\label{alg:semisimple-point}
Every connected full-insertion component \(\Omega\) with constant
angular curvature \(\kappa\ne1\) contains a point at which the
augmented algebra \eqref{sp:algebra} is semisimple.
\end{componentlemma}
\begin{proof}
For \(\kappa>1\), the commuting self-adjoint multiplications have a
common orthogonal eigenbasis. Their common cyclic vector \(e\) gives
a product of real lines. Suppose now that \(\delta=1-\kappa>0\) and
every algebra on \(\Omega\) is nonsemisimple. The pointwise orthogonal
decomposition gives positive real lines and one nonsemisimple local
factor of index one \cite[proof of Proposition~17.1]{open}. Its residue
field is real. Otherwise the imaginary unit lifts to \(J\) with
\(J^2=-1\) by a finite binomial correction in the nilpotent ideal.
Then \(L_J\) reverses the pairing, forcing signature \((1,1)\), and
\(1,J\) already span a field.

Let \(p\) be the maximal number of positive primitive lines on
\(\Omega\). At an idempotent \(b\), the derivative of \(b*b-b\) in
\(b\) is the involution \(2L_b-\id\). Thus, near a point attaining
\(p\), the positive idempotents persist with the regularity of \(C\).
Their products remain zero because zero is an isolated idempotent.

On this patch write the positive primitive units as \(s_if_i\), where \(s_i>0\) and \(\langle f_i,f_j\rangle=\delta_{ij}\). The trace of multiplication on the residual factor, divided by its dimension and extended by zero on the other factors, is its residue character. Its metric dual \(\eta\) satisfies
\(\langle\eta,e\rangle=1\), \(\eta*\eta=0\), and \(\langle\eta,\eta\rangle=0\). Indeed, invariance gives \(b*\eta=\chi(b)\eta\) for the residue character \(\chi\). If \(\chi(\eta)\ne0\), a multiple of \(\eta\) would be the unit of the local factor and that factor would be a field. Put
\[
 u=\eta+\delta e,\qquad U_i=f_i-s_i\eta,\qquad c_i=s_i^{-1},\qquad
 S=\{u,U_1,\ldots,U_p\}^{\perp_h}\subset W .
\]
The \(U_i\) are orthonormal, \(h(u,U_i)=0\), and \(|u|^2=\delta\). On the residual maximal ideal modulo its null socle the nilpotent multiplication operators are self-adjoint for a positive pairing, hence vanish. Substitution in \eqref{sp:algebra} gives the cubic of \cite[(17.1)]{open}, in particular
\[
 C_u X=\delta X+h(u,X)u,\qquad C_{U_i}U_i=u+c_iU_i,\qquad
 C(U_i,U_i,U_i)=c_i .
\]
This also determines the cubic when \(S=0\). With
\(\ell=h(u,\cdot)\), \(\ell_i=h(U_i,\cdot)\), its diagonal value is
\[
 C(X,X,X)=3\ell(X)|X|^2-\delta^{-1}\ell(X)^3+
                    \sum_i c_i\ell_i(X)^3 .
\]

For either of the two metric derivatives of this cubic the derivative quartic \(Q\) is symmetric. One insertion of \(u\) gives
\[
 Q(X,u,Y,Z)=-\sum_i c_i h(\nabla_Xu,U_i)\ell_i(Y)\ell_i(Z).
\]
For the horizontal derivative set
\(\lambda_i=h(\nabla^H_{U_i}u,U_i)\). Symmetry gives
\(h(\nabla^H_Xu,U_i)=\lambda_i\ell_i(X)\). Full insertion requires
at least one \(\lambda_i\ne0\). On the patch with maximal \(p\), choose
a smaller patch where the number of these active labels is maximal.

For the angular derivative set \(v=V_u\) and
\(d_i=h(\nh_{U_i}u,U_i)\). The cubic identities give
\[
 \nh_u u=\nh_u U_i=0,\qquad v s_i=d_i s_i,\qquad H_us_i=\lambda_i s_i .
\]
Write \(H_\circ\) for the horizontal derivative in the radial base
direction \(y=Y(x,z)\). The brackets on these scalars are
\[
 [H_\circ,v]=-H_u,\qquad [H_u,v]=2\delta H_u+\delta H_\circ,\qquad
 H_\circ s_i=0.
\]
The angular Riccati equation \(v d_i=-d_i^2-\kappa\delta\) and the
radial brackets give \cite[(17.5)--(17.6)]{open}
\begin{equation}\label{alg:nil-ode}
 v^2s_i+\kappa\delta s_i=0,\qquad
 v(H_us_i)=-\delta H_us_i .
\end{equation}
Indeed \(s_i\) is \(C^2\) by the idempotent equation. Differentiate
\(v^2s_i=-\kappa\delta s_i\) weakly in the \(H_\circ\) direction.
Commuting the vector fields gives
\[
 0=-H_u(vs_i)-v(H_us_i)=-2v(H_us_i)-2\delta H_us_i.
\]
One may justify the commutation by approximating \(s_i\) locally in
\(C^2\) by smooth functions and taking the distributional limit.
Both sides of the mixed identity in \eqref{alg:nil-ode} are continuous.

Fix the base point. Along the complete angular geodesic of initial
velocity \(u\), extend the \(U_i\) and a frame of \(S\) by parallel
transport. For each positive primitive label solve
\(s_i''+\kappa\delta s_i=0\) with its initial data, including the
labels with \(\lambda_i=0\). Let \(T_0\) be the first positive zero of
any of these solutions, with \(T_0=\infty\) if none has a positive zero.
A zero of an inactive label would also change the algebra at the endpoint.

Write \(F_{ij}=\mathcal B(U_i,U_i,U_j,U_j)\). On a graph component \(I\) of the nonzero \(F_{ij}\) consisting of inactive vertices and disjoint from the active vertices, set
\[
 \sigma_i(Z)=\mathcal B(U_i,U_i,U_i,Z)\ (Z\in S),\qquad
 \rho_i=c_i^{-2}\mathcal B(U_i,U_i,U_i,U_i)
       -\sum_{j\in I\setminus\{i\}}c_j^{-2}F_{ij}.
\]
By the insertion test \cite[(17.3)--(17.4)]{open}, full rank
requires some \(\sigma_i\ne0\) or \(\rho_i\ne0\) on each such \(I\).
Indeed, testing a radical vector on \(u,U_i,U_i\) first kills its
active coordinates. The slots \(U_i,U_i,S\) then kill its
\(S\)-coordinate. The mixed tests make \(c_ix_i\) constant on each
inactive component and zero on components meeting an active vertex.
The \(\sigma_i,\rho_i\) detect the remaining constants, and an active
entry \(\B(u,U_i,U_i,U_i)\) detects the \(u\)-coordinate.

For the converse, suppose \(\rho_i=\sigma_i=0\) throughout one
inactive component \(I\). Set
\[
 s_I=\sum_{i\in I}c_i^{-2},\qquad
 X=s_Iu+\sum_{i\in I}c_i^{-1}U_i .
\]
The slot identities of \cite[(17.3)]{open} show that the mixed
tests vanish. In fact the nonzero edges inside \(I\) see equal
values \(c_ix_i=1\), and all edges leaving \(I\) vanish. For the
pure test on \(U_j^3\) with \(j\in I\), the entry is
\(c_j\rho_j=0\). For \(j\notin I\) the two contributions cancel,
\[
     \B(X,U_j,U_j,U_j)=-s_Ic_j\lambda_j+s_Ic_j\lambda_j=0 .
\]
The tests involving \(S\) vanish by inactivity and \(\sigma_i=0\).
Thus \(X\ne0\) lies in the radical. Full insertion at the initial
point gives the required nonzero \(\sigma_i\) or \(\rho_i\) on each
inactive component.

For \(j\) inactive, the mixed derivative identity and the transport
equations of \cite[(17.7)--(17.8)]{open} give
\[
 vF_{ij}=-(\delta+d_i)F_{ij},\qquad
 v\sigma_i=-(\delta+d_i)\sigma_i,\qquad
 v\rho_i=(-\delta+d_i)\rho_i .
\]
The last two equations apply on an inactive component, with
\(\sigma_i\) evaluated on parallel \(S\)-vectors.
On every compact interval before \(T_0\),
\(d_i=s_i'/s_i\) is bounded. Each equation above has the form
\(w'=a(t)w\), so
\[
                 w(t)=w(0)\exp\!\left(\int_0^t a(s)\,\dd s\right).
\]
Thus zero edges stay zero, and each required nonzero edge or tensor
entry has a nonzero limit at any finite \(t<T_0\).
Equation~\eqref{alg:nil-ode} likewise preserves the active labels.

At a putative first exit \(t<T_0\), the actual quartic still has full
insertion rank, so the endpoint belongs to \(\Omega\). In the limiting
frame \(\eta=u-\delta e\) and \(f_i=U_i+s_i\eta\) satisfy
\[
        \eta^2=0,\qquad \langle e,\eta\rangle=1,\qquad
        L_{f_i}X=c_i\langle f_i,X\rangle f_i .
\]
The positive lines therefore persist. Maximality of \(p\), the idempotent
equation, and maximality of the active count give the same marked data
on a neighbourhood. Uniqueness continues the geodesic across the endpoint.

A finite \(T_0\) would make some \(c_i=1/s_i\) unbounded, although
\(c_i=C(U_i,U_i,U_i)\) is bounded on the compact unit vector bundle.
This excludes \(0<\kappa<1\), since then every nonzero solution of the
scalar harmonic equation has a positive zero. If \(\kappa\le0\) the
marked geodesic continues for all positive time. Its affine position
satisfies
\[
 y''=-C_uu-|u|^2y=-2\delta y'-\delta y .
\]
Both roots have negative real part for \(\delta\ge1\). Thus \(y(t)\to0\), contradicting \(F(x,y(t))=1\). This proves existence of a semisimple point.

\end{proof}

\begin{componentlemma}[Reconstruction on the semisimple locus]\label{alg:regular-fields}
On a dense open subset of the semisimple locus of \(\Omega\), there
are a real angular vector field \(\zeta\ne0\) and a real self-adjoint
multiplication operator \(M\) with simple complex spectrum. Both are
\(C^1\) and satisfy \eqref{sp:incidence}--\eqref{sp:height}.
\end{componentlemma}
\begin{proof}
On the semisimple locus take a patch of pairwise distinct pinned times as above.
Lemma~\ref{alg:pinned} gives \(G_H=0\), \(G_V=\gamma\) constant and
\(t_i\in C^2\). We now determine the horizontal scale \(k=K_H\).

Following \cite[Lemma~14.4]{open}, suppose first that all pinned times are constant on an open set. The angular compression \(\mathcal S\) of their diagonal operator satisfies
\[
 \nabla^H_X\mathcal S=X\odot z,\qquad
 \nabla^h_X\mathcal S=X\odot z',\qquad
 \nabla^h_Xz'=dX-\kappa\mathcal S X,\qquad Xd=-2\kappa h(z',X).
\]
Here \(U\odot V=U\otimes V^\flat+V\otimes U^\flat\), and \(z\ne0\)
by the nonzero edge equations. One also has \(H_\circ\mathcal S=0\).
The constant coefficients and the \(C^2\) primitive projections give
\(\mathcal S\in C^2\). The first angular equation yields \(z'\in C^1\)
by contraction. Commuting its derivatives on \(\mathcal S\), using
\(R^h=\kappa R_0\), gives \(\nabla_X^h z'=dX-\kappa\mathcal S X\)
with continuous trace coefficient \(d\). Commuting again, now weakly on
\(z'\), yields
\[
 (Xd+2\kappa h(z',X))\,Y=(Yd+2\kappa h(z',Y))\,X .
\]
Independent frame vectors give \(d_zd=-2\kappa(z')^\flat\). This
justifies the angular derivative of \(d\) at the stated regularity.
Regard \(\mathcal S\) as a symmetric
contravariant tensor using \(h\). In a real local development with position
\(w\), the flat ambient derivative satisfies
\(D_Xw=X\) and \(D_XY=\nabla^h_XY-\kappa h(X,Y)w\).
The latter equations include the affine chart when \(\kappa=0\).
Applied to
\(\mathcal M=\mathcal S-w\odot z'+d\,w\otimes w\),
the product rule and the last three displayed identities give
\(D_X\mathcal M=0\), so \(\mathcal M\) depends only on the base.
Let \(P_w\) project along \(w\) onto the angular tangent plane of the
fixed model and \(P_w^*\) be its dual. The identity
\(\mathcal S(x,w)=P_w\mathcal M(x)P_w^*\) recovers \(\mathcal M\)
from finitely many values of \(\mathcal S\). Indeed, if all these
projections of an ambient tensor \(B\) vanish as \(w\) varies over
the model patch, \(B(\xi,\xi)=0\) whenever \(\ker\xi\) meets its open
radial cone. Such real covectors contain an open set, so the quadratic
polynomial vanishes identically. Finite dimensionality gives a finite
set of fixed \(w\)'s with jointly injective projections. A fixed left
inverse then gives the continuous first base derivatives of
\(\mathcal M\) from those of \(\mathcal S\), including for complex
tensor coefficients. If \(\Phi_x\) sends the developed cone to the
actual cone and \(A_w=d\Phi_x|_w\), the horizontal equation now gives
\[
 P_w(\partial_v\mathcal M)P_w^*=(P_wA_w^{-1}v)\odot z(w).
\]
The restriction of \(\partial_v\mathcal M\) to covectors
annihilating \(w\) consequently has rank at most two. This holds first
on the real open cone and then for every real \(w\ne0\). Indeed
\(\xi(w)\theta-\theta(w)\xi\) spans \(\Ann(w)\) as \(\theta\) varies,
whenever \(\xi(w)\ne0\), and the Gram determinants of these covectors
are polynomial in \(w\).

If a complex symmetric member had rank at least three, its Gram
determinant on triples of covectors would be a nonzero polynomial.
By Zariski density, it would be nonzero on some three real covectors.
Since \(n\ge4\), their common kernel contains a real \(w\ne0\), in
contradiction with the restriction bound. The minors are polynomial
in \(v\) as well, so the rank bound holds on the complexified pencil.

For a fixed \(w\) with \(z(w)\ne0\), one can choose \(v\) so that
\(P_w A_w^{-1}v\) and \(z(w)\) are independent over \(\mathbb C\).
Their symmetric product has rank two, so the pencil has a member of rank
exactly two. The rank-two pencil lemma \cite[Lemmas~14.3--14.4]{open} gives a fixed image of dimension at most two or a common symmetric factor \(\ell\odot Qv\). The first possibility contradicts the fact that \(P_w A_w^{-1}v\) spans \(n-1\ge3\) dimensions.

In the common-factor case, on a smaller neighbourhood one has
\[
 z=\rho P_w\ell,\qquad P_wQv=\rho P_wA_w^{-1}v .
\]
Homogeneity gives \(Q\Phi_x(w)\in\C w\). Differentiating and
projecting determines the scalar, so that
\[
         Q\Phi_x(w)=\rho(w)w,\qquad QA_w=\rho\id+w\otimes\dd\rho .
\]
Here \(\dd\rho(w)=0\) in the radial direction, so \(QA_w\) is invertible.
The angular projection of \(A_w^{-1}\dd^2\Phi_x(X,Z)\) equals
\[
        \dd\log\rho(X)\,Z+\dd\log\rho(Z)\,X=-C_XZ ,
\]
with a local choice of logarithm. Lower the last index and use
symmetry on orthogonal angular unit vectors. It follows that
\(\dd\rho=0\), which would give \(C=0\) and \(\kappa=1\).

Suppose \(k=0\) on an open patch. By \eqref{alg:pinned-differentials}
and the pinning, \(H_it_s=H_\circ t_s=0\) for every \(i,s\).
For \(i\ne j\) the mixed bracket \cite[(13.8)]{open} therefore gives
\(H_i(V_jt_s)=-a_j\alpha_{ij}V_it_s\). For \(s\notin\{i,j\}\),
\eqref{alg:own} makes this
\[
 (H_iA_j^V+a_j\alpha_{ij}A_i^V)t_s
       +H_iB_j^V+a_j\alpha_{ij}B_i^V=0 .
\]
Since \(n\ge4\), two distinct complementary times occur, so both
coefficients vanish. Taking \(s=i\) leaves only the diagonal term
\((a_j\alpha_{ij}/a_i)(G_Vt_i+K_V)=0\). All \(\alpha_{ij}\ne0\)
on this patch, hence \(G_Vt_i+K_V=0\) for every \(i\).
The pinned values \(0,1\) give \(G_V=K_V=0\), and
\eqref{alg:pinned-differentials} gives \(\dd_z t_s=0\) for every \(s\).
The times would be constant, a case just excluded. Thus \(k\ne0\)
on a dense open subset.

After centering the times one may normalize \(\sum_i t_i^2=1\) locally on a further dense open subset. At a zero of the centered square sum its horizontal derivative is \(-2k\sum_i t_i\mu_i\ne0\) by \eqref{sp:characters}, so this restriction loses no open subset. In the new gauge set \(w_i=t_i/k,\ \nu=K_V/k,\ m_i=w_i-\nu\). Center the first scalar ordinate \(r_i^{(1)}\) by \(\sum_i q_i r_i^{(1)}=0\) and put
\[
 R_i=r_i^{(1)}/k,\qquad Mf_i=m_if_i,\qquad
 \zeta=-\sum_i a_iR_i f_i .
\]
Centering and the local square-root normalization preserve \(C^2\)
regularity of the times. The normalized scales obtained from their
first derivatives are \(C^1\), as are the centered ordinates, \(M\),
and \(\zeta\). Using \eqref{alg:own} also on the diagonal,
Appendix~\ref{mix:appendix} gives \(\nabla^H\zeta=0\) and the angular
equation \eqref{mix:preheight}. In the horizontal product, both \(\zeta\)
and the metric \(h\) are independent of the base point. Take an angular
field \(X\) independent of the base point as well. Then
\(\nabla^h_X\zeta\) depends only on the angular variable, and the only
term of \eqref{mix:preheight} that can vary horizontally is
\(-(1+\gamma)C_\zeta X\). By \eqref{eq:DC}, differentiation in a
constant base direction \(v\) gives
\[
        (1+\gamma)\B(v^\top,\zeta,\cdot,\cdot)=0 ,
\]
where \(v^\top\) is the angular part of \((D_zY)^{-1}v\).
The differences \(R_i-R_j=\alpha_{ij}(w_i-w_j)\) imply \(\zeta\ne0\).
As \(v^\top\) ranges over the angular tangent space, full insertion
gives \(\gamma=-1\). A common affine change of the
times preserves \(m_i\) and \(\zeta\), since the possible additive
term in \(m_i\) is proportional to \(1+\gamma\). Thus conjugation fixes
\(M,\zeta\), including when the normalization uses a nonreal scale.

In terms of \(m_i\), \(R_i\) and the characters \(\mu_i\), the resulting equations are
\begin{align}
 &\sum_i q_iR_i=0,\qquad R_i-R_j=\alpha_{ij}(m_i-m_j),\qquad
 \beta_{ij}=-m_i\alpha_{ij}-R_j,\label{sp:incidence}\\
 &H_Xm_i=-\mu_i(X)-h(\zeta,X),\qquad
 V_Xm_i=m_i\bigl(\mu_i(X)+h(\zeta,X)\bigr).\label{sp:derivatives}
\end{align}
Define \(U^*=\langle U,\cdot\rangle\) and
\[
 \Gamma_X=(L_X\zeta)\otimes e^*-\zeta\otimes X^*
       +\tfrac12 L_X+\tfrac12h(\zeta,X)\id .
\]
The matrix and height equations are
\begin{equation}\label{sp:height}
 \begin{gathered}
 \nabla^h_X\zeta=h(\zeta,X)\zeta+\kappa X,\qquad
 \nabla^H_XM=-(\Gamma_X+\Gamma_X^*),\\
 \nabla^h_XM=M\Gamma_X+\Gamma_X^*M,\qquad H_\circ M=\id .
 \end{gathered}
\end{equation}
The adjoint refers to the augmented pairing, and the angular
connection fixes \(e\). In the primitive frame the diagonal entries are
\eqref{sp:derivatives}. The rotation coefficients and
\eqref{sp:incidence} give the off-diagonal ones. These equations use
at most one horizontal derivative of \(k=K_H\), which is \(C^1\).
\end{proof}

\begin{componentlemma}[The sign of the angular curvature]\label{alg:curvature-sign}
For the fields of Lemma~\ref{alg:regular-fields} one has
\(\kappa=-|\zeta|_h^2<0\).
\end{componentlemma}
\begin{proof}
Write \(\chi=\langle Me,e\rangle/L\), \(u=(Me)^\top\). For a constant
actual base vector \(v=v_\circ y+A\) and a base-independent angular field
\(X\), \eqref{sp:height} gives
\[
 H_v\chi=v_\circ-3h(\zeta,A),\quad
 \nabla^H_vu=-(\id+LC_\zeta)A,\quad
 V_X\chi=2C(\zeta,u,X)+h(u,X)/L+3\chi h(\zeta,X).
\]
Both derivatives of \(\chi\) have \(C^1\) right sides because
\(M,\zeta\in C^1\) and \(D_zY\in C^2\). Thus \(H_v\) and \(V_X\)
can be commuted in the product. Substituting \(V_Xv_\circ=h(X,A)\),
\(\nabla^h_X A=C_XA-v_\circ X\) and \eqref{eq:DC}, then taking
\(A=X\) at the point, gives \cite[Proposition~16.1]{open}
\begin{equation}\label{alg:sign-first}
 \mathcal B(\zeta,u,X,X)
 =L|C_\zeta X|^2+3h(\zeta,X)^2-\kappa |X|^2 .
\end{equation}
For a second expression, use \(\mu_i(u)-\mu_j(u)=m_i-m_j\).
Equations~\eqref{sp:edges} and~\eqref{sp:incidence} give
\[
 \mathcal B(u,X,X,X)=L\langle\zeta,X*X*X\rangle+3h(\zeta,X)|X|^2.
\]
Polarize once in \(\zeta\) and substitute
\(\zeta*X=C_\zeta X+L^{-1}h(\zeta,X)e\). This gives a second value
for the same component,
\[
 \B(\zeta,u,X,X)=L|C_\zeta X|^2+3h(\zeta,X)^2+|\zeta|^2|X|^2 .
\]
Subtract \eqref{alg:sign-first}. For real \(X\ne0\) we obtain
\((\kappa+|\zeta|^2)|X|^2=0\). Since \(\zeta\ne0\), the curvature
is strictly negative.
\end{proof}

\begin{proof}[Proof of Proposition~\ref{prop:nonunit}]
Lemma~\ref{alg:semisimple-point} gives a semisimple point. Its
primitive lines persist on a neighbourhood, where
Lemma~\ref{alg:regular-fields} constructs the fields on the regular
set. The same construction applies throughout the semisimple locus.
Lemma~\ref{alg:curvature-sign} gives the asserted sign.
\end{proof}

\section{Continuation at simple spectrum}\label{sec:endpoint}

Fix a full angular insertion component of curvature \(\kappa<0\) in
\(D\times\Sigma\). For the fields \(M,\zeta\) of
Proposition~\ref{prop:nonunit}, the function \(P\) in \eqref{ep:gap}
measures gaps between root moduli and, for a conjugate pair, the
distance of its phase from \(0,\pi\). We shall show that a positive
boundary value on a fixed indicatrix allows the fields to continue.
Compactness then gives a positive interior maximum, which the
differential inequality \eqref{ep:increase} excludes.

\begin{lemma}\label{ep:simple}
Let a unit-speed angular geodesic of finite length approach an endpoint
from a domain of the canonical fields on which \(M\) is invertible.
Then \(\zeta\) and \(M\) have limits at the endpoint, and the limiting
\(M\) is invertible. If its complex eigenvalues are distinct, the
endpoint belongs to the same full-insertion component and its augmented
algebra is semisimple of the same real type.
\end{lemma}

\begin{proof}
Keep \(L=(\kappa-1)^{-1}\) fixed in \eqref{sp:algebra}. The right-hand
side defines a continuous multiplication on the augmented bundle along
the entire fibre. Use a parallel frame up to the endpoint of the geodesic segment,
with \(e\) parallel in the added line. Since
\(|\zeta|_h^2=-\kappa\), \eqref{sp:height} bounds
\(\nabla^h_{\dot c}\zeta\), so \(\zeta\) has a limit. Write
\(\Gamma=\Gamma_{\dot c}\), which is also bounded. In the parallel frame
the equation for \(M\) is solved by congruence,
\[
 P'=P\Gamma,\quad P(0)=\id,\qquad M(t)=P(t)^*M(0)P(t).
\]
Gronwall's inequality bounds \(P\) and \(P^{-1}\) on the finite
interval. Their derivatives are bounded as well, so both have limits,
inverse to one another. Thus \(M\) has an invertible limit \(M_*\).

The limiting multiplication is associative by continuity along the
incoming segment. Moreover \(M=L_{Me}\) there since \(M\) commutes with
all multiplications and \(e\) is the unit. Consequently
\(M_*=L_{M_*e}\) at the endpoint. If the roots \(\lambda_i\) of \(M_*\)
are distinct, its spectral projections are
\[
       \Pi_i=\prod_{j\ne i}
          \frac{M_*-\lambda_j\operatorname{Id}}{\lambda_i-\lambda_j}.
\]
Associativity identifies \(\Pi_i\) with multiplication by \(\Pi_i e\).
Their images are one-dimensional complex ideals. Complex conjugation
acts on these ideals with the incoming real type, since a conjugate
pair could reach the real axis only at a repeated root.

Extend \(M_*e\) locally as a section of the augmented bundle and take
the separated spectral projections of multiplication by this section.
On the incoming set in this neighbourhood their lines are primitive, and the spectral
frame gives limits for \(a_i,\mu_i,\alpha_{ij},\beta_{ij}\) in
\eqref{sp:characters}--\eqref{sp:incidence}. The coefficients \(R_i\)
of \(\zeta\) have limits in the same frame. They cannot all equal a
number \(R\), for then \(0=\sum_iq_iR_i=LR\) would give \(\zeta=0\).
Any two labels with distinct \(R_i,R_j\) satisfy \(\alpha_{ij}\ne0\)
by \eqref{sp:incidence}. The graph of the nonzero \(\alpha\)-edges at
the endpoint is therefore connected.

Suppose \(X\) has zero insertion in the actual angular quartic
\(\mathcal B\) at the endpoint. Insert \(X\) twice in \eqref{sp:edges}
and take the incoming limit. The squares of the covectors
\(\mu_i-\mu_j\), \(i<j\), form a basis of the complex quadratic forms
on the angular tangent space. Indeed, fixing \(p\) gives a coframe
\(\mu_i-\mu_p\), \(i\ne p\), by \eqref{sp:characters}, and the
remaining squares determine its pairwise products. Since \(q_iq_j\ne0\),
comparison in this basis gives
\[
       \alpha_{ij}\bigl((\mu_i-\mu_j)(X)\bigr)^2=0
       \qquad(i<j).
\]
Connectivity implies that all \(\mu_i(X)\) are equal. The coframe then
gives \(X=0\). Full insertion is open, so the incoming segment and its
endpoint lie in one full-insertion component. Its curvature is the same
constant \(\kappa\) on a product neighbourhood of the endpoint by
Proposition~\ref{prop:product}. There the Gauss equation gives
associativity. The spectral projections just constructed are consequently
the primitive projections of the actual algebra on this neighbourhood.
\end{proof}

\begin{lemma}\label{ep:recover}
At a simple-spectrum endpoint as in Lemma~\ref{ep:simple}, the incoming
\(M,\zeta\) extend uniquely as canonical fields of class
\(C^1\) on a product neighbourhood.
\end{lemma}

\begin{proof}
Choose \(p,q\) with \(R_p\ne R_q\) at the endpoint. In the primitive
frame set \(P_{ij}=(\alpha_{ij},\beta_{ij})\). The primitive projectors and the local normalized primitive
vectors are \(C^2\), and the pairs \(P_{ij}\) are \(C^1\) by
Proposition~\ref{prop:product}. At the endpoint \(\alpha_{pq}\ne0\) and \(m_p\ne m_q\).
For \(k\ne p,q\), the identities
\(\beta_{pk}=-m_k\alpha_{pk}-R_p\) and
\(\beta_{qk}=-m_k\alpha_{qk}-R_q\) give \(P_{pk}\ne P_{qk}\).
Choose a nonzero coordinate \(c(k)\) of this difference. On a common
product neighbourhood define \(t_p=0,\ t_q=1\) and
\begin{equation}\label{ep:times}
       t_k=\frac{(P_{pq}-P_{qk})_{c(k)}}
                  {(P_{pk}-P_{qk})_{c(k)}} \qquad(k\ne p,q).
\end{equation}
At regular points put \(Y_i=(R_i,-m_iR_i)\).
By \eqref{sp:incidence}, \(Y_i-Y_j=(m_i-m_j)P_{ij}\).
Writing \(Y_k-Y_p=(Y_k-Y_q)+(Y_q-Y_p)\) shows that
\((m_q-m_p)t_k=m_k-m_p\). In particular the quotient is an identity
on the incoming open set near the endpoint.

Choose one \(k\ne p,q\). The horizontal equation in
\eqref{sp:derivatives} applied to the quotient gives
\begin{equation}\label{ep:scale}
      (m_q-m_p)H_Xt_k
       =-(\mu_k-\mu_p)(X)+t_k(\mu_q-\mu_p)(X).
\end{equation}
At the endpoint the covector on the right is nonzero. Its coefficients
in the \(\mu_i\) sum to zero and the coefficient of \(\mu_k\) is \(-1\),
whereas the unique relation in \eqref{sp:characters} has coefficient
sum \(L\ne0\). Choose a real \(X\) detecting this covector and extend it
in a local frame of the product. Formula \eqref{ep:times} defines
\(H_Xt_k\) throughout the neighbourhood. Since \eqref{ep:scale} holds
on the incoming total-space open set and \(m_q-m_p\) has a finite
nonzero limit, \(H_Xt_k\ne0\) at the endpoint. Division in
\eqref{ep:scale} defines a continuous nowhere-zero function \(\Delta\)
on a smaller neighbourhood. Put \(v_p=0\), \(v_j=\alpha_{pj}t_j\)
for \(j\ne p\), and define there
\begin{align}
 R_j&=\Delta\left(v_j-L^{-1}\sum_i q_i v_i\right),&
 m_p&=-\frac{\beta_{pq}+R_q}{\alpha_{pq}},&
 m_j&=m_p+\Delta t_j. \label{ep:fields}
\end{align}
By \eqref{sp:incidence} and \eqref{ep:scale}, these continuous
quantities have their prescribed values on the dense open regular set
of Proposition~\ref{prop:nonunit}.

To recover their first derivatives, take two different labels
\(j\notin\{p,q\}\). There are at least two since \(n\ge4\).
Write
\[
 A_j^0=-(\mu_j-\mu_p)+t_j(\mu_q-\mu_p),\qquad
 D_j^0=t_j(\mu_j-\mu_q).
\]
Let \(A_j\) be the horizontal lift of \(A_j^0\), using \(D_zY\)
to identify angular directions with the angular part of the base
tangent space and assigning zero to the radial direction.
Write \(B_j,D_j\) for the vertical lifts of \(A_j^0,D_j^0\).
All three forms are \(C^1\). On the dense regular set differentiate
\(t_j=(m_j-m_p)/\Delta\) using \eqref{sp:derivatives}. The terms in
\(\zeta\) cancel and \(H_\circ m_i=1\) supplies the radial equation.
With
\[
             \lambda=1/\Delta,\qquad \eta=-m_p/\Delta
\]
the resulting identity is
\begin{equation}\label{ep:scale-forms}
                    \dd t_j=\lambda A_j+\eta B_j+D_j .
\end{equation}
This identity extends to the neighbourhood by continuity.
The two \(A_j^0\) are independent, since each has
coefficient \(-1\) on its own \(\mu_j-\mu_p\) and zero on the other
in the coframe \((\mu_i-\mu_p)_{i\ne p}\). Thus the two horizontal
lifts are independent, as are the two vertical lifts.
Lemma~\ref{lem:two-differentials} gives \(\lambda,\eta\in C^1\),
also for conjugate primitive lines. Since \(\lambda\ne0\),
\(\Delta=1/\lambda\) and \(m_p=-\eta/\lambda\) are \(C^1\). Now
\eqref{ep:fields} recovers \(C^1\) fields
\(M=\sum_j m_j\Pi_j,\ \zeta=-\sum_j a_jR_j f_j\).
Their first-order equations hold throughout by continuity from the
dense regular set. On it the construction gives the canonical
tensors, proving reality, agreement with the incoming fields and
uniqueness on overlaps.
\end{proof}

\subsection{An extremum of the spectral gaps}
\begin{proposition}\label{ep:negative}
A full-insertion component of negative angular curvature in a horizontal
product contains no semisimple point.
\end{proposition}

\begin{proof}
If such a point exists, choose a nearby regular point on this component
where the \(m_i\) are distinct. Along a short radial horizontal segment,
\eqref{sp:height} replaces \(M\) by \(M+t\operatorname{Id}\) in a
parallel frame. Represent each real factor by its root and a complex
factor by its upper half-plane root. For representatives
\(\lambda_a,\lambda_b\) of distinct factors, the affine function
\[
 |\lambda_a+t|^2-|\lambda_b+t|^2
   =|\lambda_a|^2-|\lambda_b|^2
       +2t\operatorname{Re}(\lambda_a-\lambda_b)
\]
cannot vanish identically, since that would make the roots equal or
conjugate. A small \(t\) makes all roots nonzero and the moduli of the
representatives distinct. Fix the resulting base point.

In its compact indicatrix \(\Sigma\), let \(U\) be the connected domain
reached from this point by continuation on product neighbourhoods with
nonzero roots, fixed algebra type, and distinct representative moduli.
The canonical tensors agree on overlaps by Lemma~\ref{ep:recover}
or, on regular neighbourhoods, by \eqref{sp:incidence}--\eqref{sp:derivatives}
and the same reconstruction. On \(U\) write \(u_a=\log|\lambda_a|\)
for each representative. The augmented pairing has index one, so there
is at most one complex factor. In that case let
\(\theta=\arg\lambda_+\in(0,\pi)\). The function
\begin{equation}\label{ep:gap}
   P=\chi\prod_{a<b}\tanh^2(u_a-u_b),\qquad
   \chi=\begin{cases}
         1 &\text{if all roots are real},\\
         \sin^2\theta &\text{if a complex pair occurs},
        \end{cases}
\end{equation}
is independent of the labelling and satisfies \(0<P\le1\).

Fix a reference factor \(p\), taking the complex factor when present.
The differentials of \(u_a-u_p\), \(a\ne p\), together with \(d\theta\)
in the complex case, are a real coframe. Indeed,
\eqref{sp:derivatives} gives \(dm_i/m_i=\mu_i+\zeta^\flat\) on
angular vectors. In the real case the differences have coefficients
\(\mu_i-\mu_p\). In the complex case the covectors are
\[
 \mu_j-\tfrac12(\mu_++\mu_-)\quad(j\ {\rm real}),\qquad
 (\mu_+-\mu_-)/(2\mathrm i).
\]
In either case their coefficient vectors are independent with
coefficient sum zero, so \eqref{sp:characters} gives independence on
the angular space. Choose the real vector \(X\) with
\(d(u_a-u_p)(X)=u_a-u_p\) for all \(a\ne p\) and, when applicable,
\(d\theta(X)=0\). Then
\begin{equation}\label{ep:increase}
     d\log P(X)=\sum_{a<b}
          \frac{4(u_a-u_b)}{\sinh(2(u_a-u_b))}>0 .
\end{equation}
There are at least two representatives since \(n\ge4\).

The angular gradient of \(P\) is uniformly bounded on \(U\). In fact
the operators \(L_X\) from \eqref{sp:algebra} for \(h\)-unit \(X\) on
the entire compact fibre have bounded operator norms in an auxiliary
positive metric. Their eigenvalues \(\mu_i(X)\) on \(U\) have the same
bound. This bounds the differentials of all the gaps and of the phase.
The factors in \eqref{ep:gap} and their first derivatives as functions
of their arguments are bounded.

If \(U\ne\Sigma\), join any \(y\in U\) to a nearest point of
\(\Sigma\setminus U\) by a minimizing angular geodesic. Its interior
lies in \(U\), where the gradient bound gives a limit for \(P\).
If the limit were positive, all its factors would stay bounded below.
By Lemma~\ref{ep:simple} the limiting \(M\) is invertible. Its roots
therefore tend, as an unordered multiset, to finite nonzero values. The
gap factors separate the moduli of different factors, and the phase
factor keeps conjugate roots distinct. The limiting spectrum is simple.
Lemmas~\ref{ep:simple} and~\ref{ep:recover} extend the canonical fields
over this endpoint with all the strict inequalities defining \(U\),
contrary to its choice.

It follows that, if \(U\ne\Sigma\),
\[
       0<P(y)\le \sup_U|\dd P|_h\,d_h(y,\Sigma\setminus U).
\]
Extension by zero is continuous, so \(P\) attains a positive maximum
inside \(U\). When \(U=\Sigma\), compactness gives the same maximum
directly. Its differential vanishes, contradicting \eqref{ep:increase}.
\end{proof}

\begin{proof}[Proof of Theorem~\ref{th:open}]
Suppose \(\Oset\ne\varnothing\). In cases \textup{(i),(ii)},
Proposition~\ref{prop:flat} gives \(R=0\) on \(\Tz|_{\Oset}\). In
case \textup{(iii)} this is the hypothesis. In all three cases
Lemma~\ref{lem:flat-full} supplies a point of full angular quartic rank.
In the horizontal product the component through it has constant
curvature \(\kappa\) by Proposition~\ref{prop:product}.

If \(\kappa=1\), Proposition~\ref{prop:unit} excludes the component.
If \(\kappa\ne1\), Proposition~\ref{prop:nonunit} gives \(\kappa<0\)
and a semisimple point there, contrary to Proposition~\ref{ep:negative}.
Thus \(\Oset=\varnothing\). On each connected slit fibre the Hessian
of \(G\) is constant, and Euler's identity gives
\[
        2G^a(x,y)=D_iD_jG^a(x,y_0)y^iy^j
        \qquad (0\ne y_0\in T_xM).
\]
This is the Berwald condition \eqref{eq:quadintro}.
\end{proof}

\section{Geodesic transport and integration on the base}\label{sec:closedproof}

When the curvature is linear in the velocity, its second fibre
derivatives vanish. The two transport equations below then make the
Berwald quartic constant and the fibre derivative of the Cartan cubic
affine along each geodesic. This yields the closed-base argument.
For a curvature measure, we integrate a scalar consequence of the
same equations.

\subsection{Transport along a geodesic}\label{sec:end}

First assume \(E\in\rc^{2,4}\). In a frame from the base, set
\[
     U=D_y C,\qquad S=y^i\partial_i-2G^aD_a,\qquad \nabla_0=y^i\HH_i .
\]
The tensors \(U,\B\) are continuous and the geodesic field \(S\) is
\(C^1\). With \(B\) denoting the Berwald tensor before lowering its
output index, the transport equations are
\begin{equation}\label{eq:transport}
 \nabla_0 U=-\B,\qquad
 (\nabla_0 B)^a{}_{ikl}=y^jD_lD_kR^a{}_{ij}.
\end{equation}

Both identities hold as distributions. By radial insertion in \eqref{eq:DC}, \(\nabla_0 C=0\). For a covariant tensor \(H\), the product rule and \([D_l,S]=\partial_l-2N_l^aD_a\) give
\[
 D_l(\nabla_0H)=(\nabla_0D_yH)_{l\,\cdot}+\HH_lH.
\]
Applying this identity to \(C\) proves the first equation in \eqref{eq:transport}.

For the second, differentiate \eqref{eq:dR} once more in \(y\). Commutation with the horizontal directions contributes
\(-\Gamma^b_{jl}B^a{}_{ikb}+\Gamma^b_{il}B^a{}_{jkb}\).
Differentiating the two products in \eqref{eq:dR} gives the remaining connection terms, so that
\begin{equation}\label{eq:DR}
 D_lD_kR^a{}_{ij}=(\HH_j B)^a{}_{ikl}-(\HH_i B)^a{}_{jkl}.
\end{equation}
Contract with \(y^j\). Since \(\HH_i y=0\) and
\(y^j B^a{}_{jkl}=0\), the last term drops out, giving
\eqref{eq:transport}. Lemma~\ref{lem:gain} makes \(D_y\Gamma\)
continuous. Thus the weak derivatives of \(B\) in \eqref{eq:DR}
have \(C^1\) multipliers, and the remaining products \(\Gamma B\)
are continuous. This also justifies the contraction in distributions.

\begin{lemma}\label{cor:iff}
Let \(M\) be closed of dimension \(n\ge2\) and let \(E\in\rc^{2,4}\) be
Landsberg. If \(y^jD_lD_kR^a{}_{ij}=0\) in \(\mathcal D'(\Tz)\) for all
\(a,i,k,l\), then \(E\) is Berwald.
\end{lemma}
\begin{proof}
For a \(C^1\) vector field \(X\) and continuous functions \(u,f\), the
distributional equation \(Xu=f\) integrates along every integral curve.
Indeed, the commutator \(X(u*\rho_\epsilon)-(Xu)*\rho_\epsilon\) is
bounded on compact subsets by \(C\|DX\|_\infty\) times the modulus of
continuity of \(u\) at \(\epsilon\). Integration by parts gives a kernel
of bounded \(L^1\) norm that annihilates constants. Integrating the
regularized equation along the curve and passing to the limit gives
the assertion.

Use this observation in \eqref{eq:transport}, moving the
continuous connection terms to the right. In a parallel orthonormal
frame along a unit geodesic the two equations integrate to
\[
        \B(t)=\B(0),\qquad U(t)=U(0)-t\,\B(0).
\]
This is the affine growth argument of \cite{Cr,LLv}. The unit bundle
is compact, hence its geodesic flow is complete and
\(K=\sup_{\{F=1\}}|U|_g<\infty\). Parallel translation preserves \(g\),
so for every \(t>0\),
\[
           t\,|\B(0)|_g=|U(0)-U(t)|_g\le 2K .
\]
Letting \(t\to\infty\) gives \(\B=0\) at every unit velocity.
Homogeneity gives \(D_y^3G=0\) on each connected slit fibre, and the
two-homogeneous spray is quadratic.
\end{proof}

\subsection{Two tests on a round fibre}

For a strongly convex energy on an \(n\)-dimensional vector space \(V\),
let \(D=\{2E\le1\}\) and let \(D^\circ\subset V^*\) be its polar
about the origin. With dual Lebesgue measures, \(|D|\,|D^\circ|\) is
independent of the choice of volume coordinates. The following identity
applies to the whole fibre the Legendre volume comparison of Li, Mao and Zhou on a
section of an isotropy representation \cite[Lemma~10.3]{open}.

\begin{proposition}\label{vfive:vol}
Let \(n\ge3\) and let \(E\in C^4(V\setminus0)\) be a positive,
strongly convex, positively two-homogeneous energy. If its entire
indicatrix has sectional curvature one, then
\begin{equation}\label{vfive:product-ineq}
                         |D|\,|D^\circ|\ge\omega_n^2 .
\end{equation}
Equality holds precisely when \(E\) is a positive definite quadratic
form.
\end{proposition}
\begin{proof}
In linear volume coordinates put \(J=\det D^2E\). The Legendre map
\(y\mapsto D_yE\) identifies the punctured interiors of \(D\) and
\(D^\circ\), with Jacobian \(J\). Indeed the tangent support plane
to \(\{2E=1\}\) at \(y\) has supporting covector \(D_yE\), normalized by
\(D_yE(y)=1\). Strict convexity gives the inverse on the two boundaries
and homogeneity extends the identification radially. The angular metric
\(h\) on \(\Sigma=\partial D\) is the unit round metric up to isometry,
by completeness, simple connectivity and constant sectional curvature.
In the coordinate \(r=\sqrt{2E}\) the Hessian cone metric is
\(\dd r^2+r^2h\). Integration in the radial coordinate and change of
variables by the Legendre map give, respectively,
\[
 \int_D\sqrt{J}\,\dd y=\frac{\operatorname{vol}_h(\Sigma)}{n}=\omega_n,
 \qquad \int_D J\,\dd y=|D^\circ|.
\]
Subtracting the mean of \(\sqrt J\) on \(D\) therefore gives
\begin{equation}\label{eq:volume-variance}
 |D|\,|D^\circ|-\omega_n^2
   =|D|\int_D\left(\sqrt J-\frac{\omega_n}{|D|}\right)^2\dd y .
\end{equation}
Equality in \eqref{vfive:product-ineq} is equivalent to \(J\)
being constant on \(D\setminus0\), by \eqref{eq:volume-variance} and
continuity. Since \(J\) has degree zero, it is then constant on
\(V^\circ\). On \(\Sigma\), \eqref{eq:normalize} at \(\kappa=1\) gives
\[
          \tr_h C=\tfrac12\dd_\Sigma\log J=0,\qquad
          |C|_h^2=|\tr_h C|_h^2=0 .
\]
Radial nullity and homogeneity give \(D^3E=0\) on \(V^\circ\), so
\(E\) is quadratic. Conversely the ball of a positive quadratic form
is a linear image of the Euclidean ball. Its polar transforms by the
inverse transpose, giving volume product \(\omega_n^2\).
\end{proof}

\begin{proposition}\label{opt:hyperplane}
Let \(E\in C^4(V^\circ)\) be positive, strongly convex and
two-homogeneous, with \(\dim V\ge4\). If its whole indicatrix has
curvature one and \(E\) is quadratic on a linear hyperplane, then
\(E\) is quadratic on \(V\).
\end{proposition}
\begin{proof}
The Hessian metric \(g=(\dd F)^2+F^2h\), where \(F=\sqrt{2E}\), is
flat since \(h\) has sectional curvature one. On the simply connected
space \(V^\circ\) take a global parallel \(g\)-orthonormal coframe.
In fixed affine coordinates its matrix \(P\) satisfies
\(\partial_iP=P\gamma_i\), where \(\gamma_i=(\gamma^a_{ib})_{a,b}\)
is the Levi--Civita matrix of \(g\). These matrices are \(C^1\),
so \(P\) is \(C^2\). The homogeneity of \(g\) and the symmetry of its
first derivative give \(\gamma_i(y)y=0\). Thus
\(\Phi(y)=P(y)y\) satisfies \(D\Phi=P\) and \(D\Phi(y)y=\Phi(y)\).
In particular \(\Phi\) is positively one-homogeneous. Orthonormality
and Euler's identity give
\begin{equation}\label{opt:hyperplane-develop}
    (D\Phi)^{\mathsf T}D\Phi=D^2E,\qquad |\Phi|^2=2E .
\end{equation}

Choose a Euclidean inner product on \(V\) extending \(D^2(E|_H)\)
and put \(k=n-1\). The restriction \(f=\Phi|_{H\setminus\{0\}}\)
is an isometric immersion into \(\R^{k+1}\). Extend it by
\(f(0)=0\). Homogeneity gives \(|Df|\le C\) and
\(|D^2f(y)|\le C/|y|\). Thus
\[
    \int_{B^k}|D^2f|^2\,\dd y\le C'\int_0^1 r^{k-3}\,\dd r<\infty
                         \qquad(k=n-1\ge3).
\]
Integration by parts off \(|y|\le\varepsilon\) gives boundary terms
of order \(O(\varepsilon^{k-1})\) for the second derivatives. Hence
\(f\in W^{2,2}(B^k;\R^{k+1})\) and \((Df)^{\mathsf T}Df=I_k\)
almost everywhere. By the codimension-one isometric immersion theorem of Liu and Pakzad
\cite[Theorem~1.4]{LP}, \(f\in C^{1,1/2}_{\mathrm{loc}}\). In
particular it is differentiable at zero, where homogeneity gives
\[
               f(y)=\lim_{t\downarrow0}\frac{f(ty)-f(0)}t
                    =Df(0)y\qquad(y\in H).
\]

Write \(S\) for the auxiliary unit sphere. Taking the Euclidean
trace in \eqref{opt:hyperplane-develop} and using homogeneity gives
\[
   \Delta_S E+2nE=|\nabla_S\Phi|^2+|\Phi|^2 .
\]
Integrating and using \(2E=|\Phi|^2\) gives Brickell's identity
\cite[Lemmas~3 and~5]{Brickell},
\[
   \int_S\bigl(|\nabla_S\Phi|^2-(n-1)|\Phi|^2\bigr)\,\dd\omega=0 .
\]
Extend \(f\) linearly to \(L:V\to\R^n\) and put \(w=\Phi-L\).
Each component of \(L|_S\) is a first spherical harmonic, so integration
by parts gives the same integral identity for \(w\). Write \(S_\pm\)
for the two hemispheres bounded by \(S\cap H\). Since \(w=0\) on their
common equator and \(\lambda_1(S_\pm)=n-1\),
\[
 \int_{S_\pm}\bigl(|\nabla_S w^a|^2-(n-1)|w^a|^2\bigr)\,\dd\omega
 \ \ge\ 0
\]
for each component \(w^a\). Their sum over signs and components is
zero, so every integral vanishes. Choose coordinates with \(H=\{y_n=0\}\).
The first Dirichlet eigenspace on each hemisphere is spanned by the
normal coordinate. Hence \(w^a(\omega)=b_\pm^a\,\omega_n\) on
\(S_\pm\). Continuity of the normal derivative across the equator gives
\(b_+^a=b_-^a\). Homogeneity makes \(\Phi\) linear on \(V^\circ\), and
\eqref{opt:hyperplane-develop} gives \(2E=|\Phi|^2\).
\end{proof}

\subsection{Proof of the fibre criteria and the closed-base cases}\label{vthree:volume-sec}

\begin{proof}[Proof of Theorem~\ref{th:closed}]
Work on one connected component \(M_0\) and suppose \(\B\) is nonzero
somewhere on it. We first prove \textup{(iii)} and \textup{(iv)} under
\(E\in\rc^{1,4}\).

Suppose \(K_x\) is transitive and choose a fibre where the angular
quartic is nonzero. Lemma~\ref{lem:gain} gives its continuity.
For \(n=3\), transitivity makes the Gaussian curvature constant. For
\(n\ge4\), take a point of maximum insertion rank. At full rank
Proposition~\ref{prop:rank} gives pointwise isotropy. At deficient
rank it gives \(C=0\), so \eqref{eq:gauss} gives curvature one there.
Transitivity again makes the sectional curvature constant on the whole
indicatrix. Its value is one by Proposition~\ref{lem:normal}.
Horizontal translation at order \(\rc^{1,4}\) preserves angular curvature
by Section~\ref{sec:fibres}. Thus every indicatrix of \(M_0\) has
curvature one.

In \textup{(iii)}, \eqref{vfive:product-ineq} forces equality on the
specified dense set, and Proposition~\ref{vfive:vol} makes \(E_x\)
quadratic there. In \textup{(iv)} the same conclusion follows from
Proposition~\ref{opt:hyperplane}. Extend each \(E_x\) by \(E_x(0)=0\).
For fixed coordinate vectors \(v,w\), the parallelogram identity
\[
          E_x(v+w)+E_x(v-w)=2E_x(v)+2E_x(w)
\]
passes to every \(x\) by continuity. Polarization gives
\(2E(x,y)=a_{ij}(x)y^iy^j\), with \(C^1\) coefficients by evaluation
at fixed vectors. Formula~\eqref{eq:spray} gives a quadratic spray,
contrary to the choice of \(M_0\). In the transitive reversible case
of \textup{(i)} the unit balls are centrally symmetric,
so the Blaschke--Santal\'o inequality gives the upper bound in
\textup{(iii)}.

For the remaining cases of \textup{(i)} and for \textup{(ii)}, assume
\(E\in\rc^{2,4}\) and \(M_0\) closed.
In dimension three the coefficients of each curvature field lie in
\(C^2(S^2)\subset H^2(S^2)\) by Lemma~\ref{lem:killing}.
This suffices for the Fourier estimate in Proposition~\ref{th:fourier}.
The \(C^2\) function \(\phi_x\) on the angular surface has a nonempty
regular level whenever it is nonconstant, by Morse--Sard. Thus both
cases of Proposition~\ref{prop:tests} give linearity. In dimension
four with nontransitive \(K_x\), Corollary~\ref{cor:four-nontrans}
gives linearity directly.

In \textup{(ii)}, consider the two sets in \eqref{eq:angularMain}.
At a fibre with \(q_x\le n-2\), apply Proposition~\ref{vthree:rank}.
At a fibre with \(E_x|_{S_x}\in\mathrm{BV}_{n+1}\), use
Proposition~\ref{prop:sob}. For a proper orbit it supplies the angular
estimate in Proposition~\ref{prop:tests}. On a transitive component
each indicatrix has curvature one by the argument above, and the
regular-level test applies.
Thus the fields are linear on the dense union. For a fixed coordinate
basis the assertion reads
\[
           R^a{}_{ij}(x,y)=\sum_p y^pR^a{}_{ij}(x,e_p).
\]
Both sides are continuous in \(x\), so the equality holds on every fibre.
In each of these cases \(D_lD_kR^a{}_{ij}=0\) distributionally, by
testing in \(y\) and integrating in \(x\). Lemma~\ref{cor:iff} gives
\(\B=0\), a contradiction.
\end{proof}

\begin{remark}[Proof in the forward complete case]
\hypertarget{forward-volume-proof}{In parts \textup{(i)} and
\textup{(ii)}}, closedness was used to bound \(|U|_g\) in
Lemma~\ref{cor:iff}. When the curvature fields are linear,
\eqref{eq:transport} gives \(\B(t)=\B(0)\) and
\(U(t)=U(0)-t\B(0)\) in a parallel frame along every unit geodesic.
Let \(\phi_t\) be the geodesic flow on the unit tangent bundle \(SM_0\),
defined for all \(t\ge0\) by forward completeness.
On the open set where \(\B\ne0\), the continuous function
\[
     s=-\frac{\langle U,\B\rangle_g}{|\B|_g^2}
     \qquad\text{satisfies}\qquad s(\phi_t v)=s(v)+t .
\]
If this set is nonempty, choose a relatively compact nonempty open
subset \(V\) on which \(s\) has oscillation less than one. Its images
\(\phi_j V\), \(j=0,1,\ldots\), are pairwise disjoint. They have the
same positive measure for the normalized contact measure \(\mu\).
Indeed, the Legendre map identifies the \(C^1\) unit geodesic flow
with the Reeb flow on the unit cosphere bundle, and integration on the
fibres gives \(\pi_*\mu=\operatorname{Vol}_{\mathrm{HT}}\) for the
bundle projection \(\pi\)
\cite[\S4]{LLv}. Choose \(r_0>\sup_{v\in V}d_F(o,\pi v)\). Unit speed
puts the first \(N\) images over \(B_F^+(o,r_0+N)\), hence
\[
    \operatorname{Vol}_{\mathrm{HT}}(B_F^+(o,r_0+N))\ge N\mu(V).
\]
Taking \(N=\lfloor r-r_0\rfloor\) contradicts the volume hypothesis
as \(r\to\infty\). Thus \(\B=0\).
\end{remark}

\subsection{Measure-valued second base derivatives}\label{sec:measure}

Fix a base chart \(U\) with measure data as in \eqref{hyp:measure}.
For each \(y\ne0\), the identity
\(\partial_i\partial_jE(\cdot,y)=H_{ij}(\cdot,y)\mu\) means that
\begin{equation}\label{eq:measuredef}
   \int E(x,y)\partial_i\partial_j\psi(x)\,\dd x
      =\int\psi(x)H_{ij}(x,y)\,\dd\mu(x)
      \qquad(\psi\in C^\infty_c(U)).
\end{equation}
The densities \(H_{ij}\) are measurable, are \(C^4\) in \(y\) for
\(\mu\)-almost every \(x\), and have \(C^4\) norms on compact fibre
annuli locally integrable with respect to \(\mu\). In particular
\eqref{eq:measuredef} can be differentiated four times in \(y\).

For \(0\le\eta\in C_c^\infty((0,\infty))\) positive near \(1/2\), put
\(\dd\lambda_\eta=\eta(E)\det(g_{ij})|\dd x\,\dd y|\).
This density is invariant under tangent coordinate changes. The
flux condition requires such an \(\eta\) and functions
\(\chi_j\in C^\infty_c(M)\), with \(0\le\chi_j\le1\) and
\(\chi_j\to1\) pointwise, such that
\begin{equation}\label{vthree:flux}
       \lim_{j\to\infty}\int_{\Tz}
               |\dd\chi_j(x)(y)|\,\dd\lambda_\eta=0 .
\end{equation}

For closed \(M\), take \(\chi_j=1\).

To check \eqref{hyp:measure} under a change of tangent coordinates,
test \eqref{eq:measuredef} with \(\varphi(\cdot,y)\) for each fixed
\(y\), where \(\varphi\) is a smooth compactly supported function on
the slit tangent chart. Integration in \(y\) and Fubini's theorem give
\[
 \iint E(x,y)\,\partial_i\partial_j\varphi(x,y)\,\dd x\,\dd y
   =\int_U\!\left(\int H_{ij}(x,y)\varphi(x,y)\,\dd y\right)\dd\mu(x).
\]
Write \(x=\phi(\tilde x)\), \(y=A(\tilde x)\tilde y\).
In the distributional chain rule for the new base Hessian, the terms
from the old base Hessian have densities
\(H_{ij}(\phi(\tilde x),A(\tilde x)\tilde y)\) with smooth base
factors relative to \((\phi^{-1})_*\mu\,\dd\tilde y\).
The remaining terms involve \(\partial_x E,D_yE,D_y\partial_x E,D_y^2E\)
with smooth coefficients and Lebesgue density. Relative to
\(\tilde\mu=(\phi^{-1})_*\mu+\dd\tilde x\), both groups have locally
integrable \(C^4\) norms on compact fibre annuli by \eqref{hyp:measure}.
After pairing with a fixed base test function, both sides are therefore
continuous in \(\tilde y\). Their distributional equality gives
\eqref{eq:measuredef} at every \(\tilde y\ne0\) in the new coordinates.

The curvature transforms tensorially in the base indices and linearly
in the fibre coordinates. Passing to a larger dominating measure
multiplies all curvature densities by the same Radon--Nikodym derivative.
Where it is positive their span has the same dimension, and where it
is zero the densities vanish.

\begin{proof}[Proof of Theorem~\ref{th:measure}]
\emph{The curvature density.}
In a base chart put \(\dd x=\theta\,\dd\mu\), \(0\le\theta\le1\), and
write \eqref{eq:spray} as
\[
       W_b=y^kD_b\partial_k E-\partial_bE,\qquad 2G^a=g^{ab}W_b .
\]
For fixed \(y\) the base derivatives of \(W_b\) are measures. The product
rule gives
\begin{equation}\label{eq:weakG}
 2\,\frac{\partial_jG^a}{\mu}
 =\theta(\partial_jg^{ab})W_b+g^{ab}(y^kD_b H_{jk}-H_{jb}),
\end{equation}
where the quotient denotes the Radon--Nikodym density.
Here \(g^{ab}\) is \(C^1\), and in the base \(W_b\) is continuous and
locally of bounded variation. Three fibre derivatives on the right
use at most \(D_y^6 E\), \(D_y^5\partial_i E\), and \(D_y^4H_{ij}\).
Hence for \(\mu\)-almost every \(x\) the density is \(C^3\) in \(y\)
with locally integrable \(C^3\) bounds on compact annuli.
In particular \(\partial_jB\) has a fibrewise continuous density.
The \(C^2\) density of the curvature measure is
\begin{equation}\label{vthree:curvature-density}
 \widehat R^a{}_{ij}=
 D_i(\partial_jG^a/\mu)-D_j(\partial_iG^a/\mu)
 +\theta\bigl(N_i^bD_bN_j^a-N_j^bD_bN_i^a\bigr).
\end{equation}

To determine these fields on each fibre, commute the two distributional base derivatives of \(g\) in \(\partial_i g=\mathcal L_{N_i}g\). In the original affine fibre coordinates this gives
\begin{align*}
 0&=\mathcal L_{\partial_iN_j-\partial_jN_i}g
       +\mathcal L_{N_j}\mathcal L_{N_i}g-\mathcal L_{N_i}\mathcal L_{N_j}g
      =-\mathcal L_{R_{ij}}g .
\end{align*}
The measure coefficients in the first term, and their fibre
derivatives, multiply continuous coefficients of \(g,D_y g\).
Applying the same commutation to \(\partial_i E=N_iE\) gives
\(R_{ij}(E)=0\). Symmetry of \(\Gamma\) gives the cyclic identity
in \eqref{eq:dR}. Take densities at a countable dense set of velocities,
discard the union of the exceptional null sets in the base, and use
continuity in \(y\). Thus for \(\mu\)-almost every \(x\), simultaneously
for all \(y\ne0\),
\[
 \mathcal L_{\widehat R_{ij}}g=0,\qquad
 \widehat R_{ij}(E)=0,\qquad \sum_{\mathrm{cyc}(i,j,k)}D_k\widehat R^a{}_{ij}=0.
\]
Differentiation in \(y\) through the orders appearing in \eqref{eq:dR} and \eqref{eq:DR} is justified by \eqref{eq:weakG} and the integrable bounds. Thus \eqref{eq:DR} also holds as an equality of base measures with continuous fibre densities relative to \(\mu\).

\emph{Linearity on fibres over \(\Oset\).}
The set \(\Oset=\{x:\B(x,\cdot)\not\equiv0\}\) is open by continuity.
The spray is \(C^4\) on each fibre. Thus symmetry \eqref{eq:sym}
and radial nullity give a nonzero angular quartic on each fibre over
\(\Oset\). The densities are positively one-homogeneous by
\eqref{eq:weakG}. For \(n\ge4\), apply
Corollary~\ref{cor:fixed} on the fibres with the angular variation
bound. On the fibres with the span bound the single-fibre proof of
Proposition~\ref{vthree:rank} applies to the densities. It uses their
homogeneity, the exterior equation and the dimension of their span.

In dimension three the proper-orbit argument in
Proposition~\ref{prop:tests} uses only the properties of this family
on a single fibre. Its \(C^2\) coefficients on the auxiliary \(S^2\)
are in \(H^2\), the largest order required by the Fourier argument.
For a transitive action the angular surface has constant Gaussian
curvature, equal to one by Proposition~\ref{lem:normal}. Its \(C^2\) trace
potential has a nonempty regular level whenever it is nonconstant,
by Sard's theorem. The round-fibre argument of
Proposition~\ref{prop:tests} now applies. Thus the curvature densities
are linear in \(y\) for \(\mu\)-almost every \(x\in\mathcal O\).
Equation~\eqref{eq:DR}, contraction with \(y^j\) and horizontal
metricity give
\begin{equation}\label{eq:onO}
 D_lD_k R^a{}_{ij}=0,\qquad \nabla_0\B=0
                       \quad\text{as measures over }\mathcal O .
\end{equation}

\emph{The integral identity.}
Put
\[
          U=D_yC,\qquad P=|\B|_g^2\B,\qquad u=\langle U,P\rangle_g .
\]
The entries of \(\B\) are continuous and their base derivatives are
locally finite measures. For continuous functions of locally bounded
variation, \(\dd(fg)=f\,\dd g+g\,\dd f\). Indeed, their mollifications
converge locally uniformly, while the derivatives converge weakly with
locally bounded total variation. The annular bounds justify integration
in \(y\) as well. Apply the product rule using \(\nabla_0g=0\) to get
\begin{equation}\label{eq:cubiccut}
 \nabla_0P=|\B|_g^2\nabla_0\B+
                2\langle\B,\nabla_0\B\rangle_g\,\B=0 .
\end{equation}
Over \(\Oset\) this vanishes by \eqref{eq:onO}. Over its complement
\(\B(x,\cdot)=0\), so both continuous multipliers of the derivative
measure vanish, including on its singular part. The cubic power is
what permits the identity to hold across the boundary of \(\Oset\).

By the derivative bounds above, \(U\) is \(C^1\). The first equation
in \eqref{eq:transport} uses only one base derivative of \(E\) and
therefore still gives \(\nabla_0 U=-\B\). Differentiating the pairing
\(u=\langle U,P\rangle_g\) now gives
\begin{equation}\label{eq:sign}
                      S u=-|\B|_g^4
\end{equation}
as a distribution with continuous right side. Only vertical differentiation of \(G\) occurs in the \(G\)-dependent term of \(S u\).

Let \(J=\det(g_{ij})\). The trace of \(\nabla_0g=0\), in the
same coordinates, gives
\[
 S\log J=2N^i_i,\qquad \operatorname{div}S=-2N^i_i,\qquad
                    \operatorname{div}\bigl(\eta(E)JS\bigr)=0 .
\]
The last equality uses \(SE=0\), and the divergence differentiates
\(G\) only in \(y\). The scalar \(u\) is continuous and locally of
bounded variation. Its chain rule and \eqref{eq:sign} give
\[
 S(\arctan u)=-\frac{|\B|_g^4}{1+u^2}.
\]
Indeed \((\arctan)'(u_\epsilon)\) converges locally uniformly,
and the derivatives of \(u_\epsilon\) converge weakly with locally
bounded variation. Integrate against \(\chi_j\,\dd\lambda_\eta\).
The energy shell over \(\operatorname{supp}\chi_j\) is compact in
\(\Tz\), so one may insert a smooth compactly supported cutoff equal
to one on this shell. Integration by parts gives
\[
 0\le \int_{\Tz}\chi_j\frac{|\B|_g^4}{1+u^2}\,\dd\lambda_\eta
    =\int_{\Tz}(\arctan u)\,\dd\chi_j(x)(y)\,\dd\lambda_\eta
    \le\frac{\pi}{2}\int_{\Tz}|\dd\chi_j(x)(y)|\,\dd\lambda_\eta .
\]

The right side tends to zero by \eqref{vthree:flux}. Fatou's
lemma now gives \(\B=0\) almost everywhere for \(\lambda_\eta\).
The density is positive near \(F=1\), so continuity gives vanishing on
the entire unit bundle. Homogeneity gives \(D_y^3G=0\) on \(\Tz\).
Hence \(E\) is Berwald.
\end{proof}

\section{Analytic tangent norms}\label{sec:analytic}

\begin{proof}[Proof of Theorem~\ref{th:analytic}]
Work on a connected component, put \(m=n-1\ge3\), and suppose
\(B=D_y^3G\) is nonzero somewhere on it. By Lemma~\ref{lem:gain}, \(B\)
is continuous. Lower its output index and restrict to the indicatrix of
that fibre. Radial nullity gives a nonzero angular quartic \(Q\).
On the open set where it has maximum rank, Proposition~\ref{prop:rank}
gives either \(C=0\) at deficient rank or pointwise isotropy at full
rank. In the first case \eqref{eq:gauss} gives curvature one. Thus in
both cases
\[
       \mathcal I_h:=R^h-\frac{\operatorname{Scal}_h}{m(m-1)}R_0=0
\]
on a nonempty open subset of the indicatrix.

The \(C^3\) isometries given by horizontal translation in
Section~\ref{sec:fibres} preserve \(\mathcal I_h\). They carry this
open set of zeros to each fibre of the component.

On an analytic fibre, \(\mathcal I_h\) is analytic on the connected
indicatrix, so vanishing on the open set implies vanishing everywhere.
Schur's lemma gives constant sectional curvature, and
Proposition~\ref{lem:normal} makes it one. The cone metric
\((\dd F)^2+F^2h\) is flat. Analytic Laugwitz rigidity
\cite[Theorem~1.2]{LL} therefore makes \(E_x\) quadratic on this fibre.

If the analytic fibres are dense, \(C=\tfrac12D_y^3E\) vanishes on
all of them, hence everywhere by continuity. Thus
\[
          2E(x,y)=a_{ij}(x)y^iy^j,\qquad
          a_{ij}(x)=g_{ij}(x,y_0)
\]
for any fixed nonzero coordinate vector \(y_0\). The \(a_{ij}\) are
\(C^1\), and \eqref{eq:spray} gives a quadratic spray. If instead the
component contains a nonquadratic analytic \(E_x\), the preceding
paragraph already gives a contradiction. In either case \(B\) must
vanish identically.

The spray is now quadratic by homogeneity, so the lift equation is
linear in \(y\). Its linear isomorphisms preserve \(E\). On a connected
base they carry real analyticity from the given nonquadratic analytic
fibre to every other fibre.
\end{proof}

\appendix

\section{Mixed derivatives of the spectral parameters}\label{mix:appendix}

On the dense regular part of the semisimple full-insertion locus, choose a primitive
frame \(f_1,\ldots,f_n\) for the augmented algebra. Write its unit as
\(e=\sum_i a_i f_i\), and put \(q_i=a_i^2\),
\(L=\langle e,e\rangle=\sum_iq_i=(\kappa-1)^{-1}\) and \(\sigma=L^{-1}\).
Let \(H_i,V_i\) denote horizontal and angular differentiation along
\(E_i=f_i-a_i e/L\), and let \(H_\circ\) denote radial horizontal
differentiation. In particular, \(\sum_i a_iH_i=\sum_i a_iV_i=0\).
Starting with the frame equations of \cite[Lemma 13.1 and Sect.~14]{open},
we compute the mixed derivatives \eqref{mix:vk} and \eqref{mix:hl} on the normalized regular set of Section~\ref{sec:algebra}.
They give the evolution equations used there.

The pairwise distinct parameters \(t_i\) are normalized by
\(\sum_i t_i=0,\ \sum_i t_i^2=1\). The first divided differences are
\(\alpha_{ij}=(r_i-r_j)/(t_i-t_j)\), with the ordinates centered by
\(\sum_iq_ir_i=0\). Let \(k\ne0,l\) be the horizontal and vertical scales
of \cite[(15.2)]{open}, respectively, and let \(\gamma\) be the constant
there. Write \(h_i=\gamma t_i+l\). For complex labels all pairings are extended
bilinearly. The normalization gives
\begin{equation}
 H_i t_j=\frac{k}{a_i}(t_it_j+1/n-\delta_{ij}),\qquad
 V_i t_j=\frac{h_i}{a_i}(t_it_j+1/n-\delta_{ij}).
 \label{mix:time}
\end{equation}
Here \(r_i\) denotes the first scalar ordinate of Section~\ref{sec:algebra}. The brackets of derivatives of the same type give
\(H_i k=k^2t_i/a_i\) and \(V_i l=h_i(lt_i-\gamma/n)/a_i\).

Fix \(i\ne j\), and put \(t=t_i,\ s=t_j,\ z=t_p\) for \(p\ne i,j\).
Write \(c_n=1/n,\ K=k/a_i,\ J=h_j/a_j\). The mixed bracket is
\[
[H_i,V_j]=a_i(\beta_{ij}-\sigma)H_j
 -a_j\alpha_{ij}V_i-\sigma a_jH_i-\sigma a_i a_jH_\circ .
\]
Applying it to \(z\) and using \(H_\circ z=0\) and \eqref{mix:time}, we obtain
\[
 A(sz+c_n)-D(tz+c_n)+JKc_n(s-t)=0,
\]
where
\[
 A=H_iJ-\frac{a_i k}{a_j}(\beta_{ij}-\sigma),\qquad
 D=V_jK-\frac{a_j}{a_i}(\alpha_{ij}h_i+k\sigma).
\]
Since \(n\ge4\), there are two choices of \(p\ne i,j\), with
distinct \(z=t_p\). Equating the coefficient of \(z\) and the constant
term gives
\[
            As=Dt,\qquad A-D=-JK(s-t),\qquad
            A=JKt,\quad D=JKs .
\]
Insert \(H_i a_j=-\alpha_{ij}a_i a_j\) and
\(V_j a_i=-\beta_{ij}a_i a_j\) in the definitions of \(A,D\). We obtain
\begin{align}
 V_j k&=a_j(\alpha_{ij}h_i-k\beta_{ij}+k\sigma)
             +\frac{k h_jt_j}{a_j},\label{mix:vk}\\
 H_i l&=-a_i(\alpha_{ij}h_j-k\beta_{ij}+k\sigma)
             +\frac{k(lt_i-\gamma/n)}{a_i}.\label{mix:hl}
\end{align}
The last terms use \(j\) and \(i\), respectively.

By \eqref{mix:vk}, \(U_j=\alpha_{ij}h_i-k\beta_{ij}\) is independent of \(i\).
The divided differences give \(U_i-U_j=\gamma(r_j-r_i)\), so \(U_j=P-\gamma r_j\).
Multiplying \eqref{mix:vk} by \(a_j\) and summing yields
\(0=LP+k+k\sum_j h_jt_j=LP+k+k\gamma\).
With \(w_i=t_i/k,\ R_i=r_i/k,\ \nu=l/k,\ c=(1+\gamma)\sigma\), this becomes
\begin{equation}
 \beta_{ij}=\nu\alpha_{ij}+\gamma w_i\alpha_{ij}+\gamma R_j+c .
 \label{mix:inc}
\end{equation}
If \(\gamma=0\), all edge points \((\alpha_{ij},\beta_{ij})\) lie on a line,
contrary to the choice of regular open set.

Write \(b_{ij}=\beta_{ij}-\nu\alpha_{ij}\),
\(s_i=\gamma w_i,\ v_i=\gamma R_i+c,\ W_p=V_p-\nu H_p\).
For distinct \(i,j,p\), quotient differentiation in
\eqref{mix:time}--\eqref{mix:hl} gives
\begin{align*}
 H_p\nu&=\gamma\{a_p(R_p+\sigma)-(na_p)^{-1}\},&
 H_pw_i&=(na_p)^{-1},\\
 W_p\nu&=-\gamma^2w_p/(na_p),&
 W_pw_i&=\gamma a_p(R_p+\sigma)w_i+\gamma w_p/(na_p).
\end{align*}
In particular \(a_p\sigma+H_p\nu+H_ps_i=a_pv_p\) and
\(a_ps_i\sigma+W_p\nu+W_ps_i=a_ps_iv_p\).
Insert \(b_{ij}=s_i\alpha_{ij}+v_j\) in the four rows of \cite[(13.5)]{open}.
Subtracting \(s_iH_p\alpha_{ij}\) from \(H_pb_{ij}\), and
\(s_i W_p\alpha_{ij}\) from \(W_pb_{ij}\), yields after these two cancellations
\[
 H_pv_j=a_p\alpha_{jp}(v_j-v_p),\qquad
 W_pv_j=a_p\{b_{jp}(v_j-v_p)+v_pv_j-\kappa\sigma\}.
\]
Consequently
\begin{align}
 H_pR_j&=a_p\alpha_{jp}(R_j-R_p),\notag\\
 W_pR_j&=a_p\left\{b_{jp}(R_j-R_p)+(\gamma R_p+c)R_j
                    +cR_p+\frac{c^2-\kappa\sigma}{\gamma}\right\}.
 \label{mix:R}
\end{align}
These are the evolution equations of \cite[(15.12)]{open}. To compute the
derivatives of \(\zeta=-\sum_j a_jR_jf_j\), fix \(p\).
For \(j\ne p\), the horizontal rotation
coefficients and \(H_pa_j=-a_pa_j\alpha_{jp}\) give
\[
 \langle\nabla^H_{E_p}\zeta,f_j\rangle
 =-H_p(a_jR_j)-a_pa_j\alpha_{jp}R_p=0 .
\]
Since \(e\) is parallel, \(\langle e,\zeta\rangle=0\) gives
\(a_p\langle\nabla^H_{E_p}\zeta,f_p\rangle=0\), and \(a_p\ne0\).
Radially the primitive frame is parallel and \(H_\circ \alpha_{ij}
=H_\circ t_i=0\), so the divided differences and the weighted center
give \(H_\circ r_i=0\). Also \([H_\circ,H_i]=0\) in \eqref{mix:time}
gives \(H_\circ k=0\). Thus \(\nabla^H_\circ\zeta=0\), and together
the angular and radial directions give \(\nabla^H\zeta=0\).

For the angular derivative, insert \(V_p=W_p+\nu H_p\) in
\eqref{mix:R} and use the vertical rotation coefficients. For \(j\ne p\)
this gives
\[
 \langle\nabla^h_{E_p}\zeta,f_j\rangle
 =-a_pa_j\left\{\gamma R_pR_j+c(R_p+R_j)
                   +\frac{c^2-\kappa\sigma}{\gamma}\right\}.
\]
Here \(h(\zeta,E_p)=-a_pR_p\), and \eqref{sp:algebra} gives
\(\langle C_\zeta E_p,f_j\rangle=\sigma a_pa_j(R_p+R_j)\).
Both sides of the resulting vector identity are orthogonal to \(e\),
so these components suffice. As the \(E_p\) span the angular space,
we obtain the angular equation of \cite[(15.13)]{open},
\begin{equation}\label{mix:preheight}
 \nabla^h_X\zeta=-\gamma h(\zeta,X)\zeta-(1+\gamma)C_\zeta X
             +\frac{(1+\gamma)^2/L-\kappa}{\gamma}\,X .
\end{equation}

\section{Orders of differentiation}\label{app:orders}
For \(E\in\rc^{3,5}\) the spray equation \eqref{eq:spray} gives
\(N\in C^2\), hence \(R\in C^1\) by the curvature bracket.
Differentiating \eqref{eq:gain} once gives \(D_y^2N=B\in C^1\),
so the third pure fibre derivative of \(N\) is continuous.
Lemma~\ref{lem:killing} also gives \(R_x\in C^2\) on each slit fibre.

Suppose now that \(R=0\) over \(\Oset\), and write \(Y(x,z)\) for the
horizontal product map of Proposition~\ref{prop:product}. In dimension
\(n\ge4\), with \(T=\nabla^h C\), one has
\[
 Y\in C^3,\qquad D_zY,\,C\in C^2,\qquad \B,\,T\in C^1.
\]
At order five the third pure fibre variation of \(Y\) uses the third
fibre derivative of \(N\) in the flow equation. For a third
derivative of \(Y\) with a base index one differentiates
\eqref{eq:productPDE} twice, using \(N\in C^2\).
In the semisimple case the ratios of quartic entries are \(C^1\)
where defined. Fixing two labels leaves \(n-2\ge2\), so the two
independent differential identities of Lemma~\ref{lem:two-differentials}
give \(C^2\) pinned times on the regular patches.
Lemma~\ref{ep:recover} recovers \(C^1\) fields \(M,\zeta\) at
simple-spectrum endpoints. These are the orders used after \(R=0\).

The additional orders in \(\rc^{1,n+1}\) enter when
Proposition~\ref{prop:flat} proves curvature vanishing from the
hypotheses on \(E\). The pure fibre bound \(E_x\in C_y^{n+1}\)
gives a trace potential \(\log\det g_x\) of class \(C^{n-1}\)
on the \((n-1)\)-dimensional indicatrix. In the comparison on a
proper factor, variation along a base curve gives
\(\partial_tE_t\in C_y^n\). The scalar \(U_t\) on the signed
section then has \(n-2\) continuous derivatives in dimension at
most \(n-2\). These are the two applications of the classical
Morse--Sard theorem in the curvature argument. In dimension four
\(\rc^{3,5}\) already gives both bounds.
For reference, the dimension-dependent hypotheses of
Theorems~\ref{th:open} and~\ref{th:closed} include the following cases.
\begin{center}
\small
\renewcommand{\arraystretch}{1.12}
\begin{tabular}{@{}llp{0.51\linewidth}@{}}
\toprule
Base & Energy class & Further hypothesis\\
\midrule
Arbitrary, \(n=4\) & \(\rc^{3,5}\) & None\\
Arbitrary, \(n\ge5\) & \(\rc^{3,5}\) & \(E\in\rc^{1,n+1}\)\\
Arbitrary, \(n\ge4\) & \(\rc^{3,5}\) &
  \(R=0\) on the slit bundle over \(\Oset\)\\
\addlinespace[.25em]
Closed, \(n=3\) & \(\rc^{2,4}\) & None\\
Closed, \(n=4\) & \(\rc^{2,4}\) &
  Reversible energy or nontransitive \(K_x\) on the component\\
Arbitrary, \(n\ge3\) & \(\rc^{1,4}\) &
  Transitive \(K_x\), with the volume-product hypothesis of
  Theorem~\ref{th:closed}\textup{(iii)}\\
Arbitrary, \(n\ge4\) & \(\rc^{1,4}\) &
  Transitive \(K_x\), with the hyperplane hypothesis of
  Theorem~\ref{th:closed}\textup{(iv)}\\
\bottomrule
\end{tabular}
\end{center}
\par\medskip
\begin{samepage}
\noindent\textbf{Acknowledgments:} This study was funded by the National Key R \& D Program of China (Grant No. 2024YFA1013203),  the Special Project of Chongqing Municipal Science and Technology Bureau (Grant No. 2025CCZ015) and the Science and Technology Research Program of Chongqing Municipal Education Commission (Grant No. KJZD-K202301110). The authors used ChatGPT 6 Astra to draft and revise text, to develop and check proofs, and to compare the paper's statements about the cited literature with the sources. The authors reviewed and verified all such output and take full responsibility for the content of this paper.
\par\end{samepage}


\begin{thebibliography}{99}

\bibitem{BCD} H. Bahouri, J.-Y. Chemin and R. Danchin,
\emph{Fourier Analysis and Nonlinear Partial Differential Equations},
Grundlehren der mathematischen Wissenschaften \textbf{343}, Springer, 2011.

\bibitem{BKK} J. Bourgain, M. V. Korobkov and J. Kristensen,
On the Morse--Sard property and level sets of \(W^{n,1}\) Sobolev functions
on \(\mathbb R^n\), \emph{J. Reine Angew. Math.} \textbf{700} (2015), 93--112.
\href{https://doi.org/10.1515/crelle-2013-0002}{doi:10.1515/crelle-2013-0002}.

\bibitem{Brickell} F. Brickell, A theorem on homogeneous functions,
\emph{J. London Math. Soc.} \textbf{42} (1967), 325--329.
\href{https://doi.org/10.1112/jlms/s1-42.1.325}{doi:10.1112/jlms/s1-42.1.325}.

\bibitem{BTD} T. Br\"ocker and T. tom Dieck,
\emph{Representations of Compact Lie Groups}, Graduate Texts in Mathematics
\textbf{98}, Springer, 1985.

\bibitem{Cr} M. Crampin, On Landsberg spaces and the Landsberg--Berwald
problem, \emph{Houston J. Math.} \textbf{37} (2011), 1103--1124.

\bibitem{Horm} L. H\"ormander, \emph{The Analysis of Linear Partial
Differential Operators I}, 2nd ed., Springer, 1990.

\bibitem{LL} M. Li and K. Liu, Fibrewise real-analytic Landsberg metrics
in dimension at least four are Berwald, preprint (2026), \arx{2611.05067v1}.

\bibitem{LLv} M. Li and K. Liu, The angular Berwald quartic and volume
growth on Landsberg manifolds, preprint (2026), \arx{2612.02969v1}.

\bibitem{closed} Z. Li, J. Mao and L. Zhou, Rigidity of closed Landsberg
manifolds in higher dimensions, preprint (2026), \arx{2611.35968v1}.

\bibitem{open} Z. Li, J. Mao and L. Zhou, The Landsberg--Berwald problem
on open manifolds, preprint (2026), \arx{2612.05320v1}.

\bibitem{LP} Z. Liu and M. R. Pakzad, Rigidity and regularity of
co-dimension one Sobolev isometric immersions,
\emph{Ann. Sc. Norm. Super. Pisa Cl. Sci.} (5) \textbf{14}
(2015), 767--817.
\href{https://doi.org/10.2422/2036-2145.201302_001}{doi:10.2422/2036-2145.201302\_001}.

\bibitem{MZ} J. Mao and L. Zhou, The rigidity of the closed three
dimensional regular Landsberg metrics, preprint (2026), \arx{2609.11718v1}.

\bibitem{MT} V. S. Matveev and M. Troyanov, The Myers--Steenrod theorem for
Finsler manifolds of low regularity, \emph{Proc. Amer. Math. Soc.}
\textbf{145} (2017), 2699--2712.

\bibitem{Simons} J. Simons, On the transitivity of holonomy systems,
\emph{Ann. of Math.} (2) \textbf{76} (1962), 213--234.
\end{thebibliography}
\end{document}